\documentclass[11pt,letterpaper]{amsart}

\usepackage{amsfonts,amsmath,latexsym,verbatim,amscd,mathrsfs,color,array}
\usepackage{booktabs}
\usepackage[colorlinks=true,linkcolor=black,citecolor=black,urlcolor=blue]{hyperref}
\usepackage{amssymb,amsthm}
\usepackage[hmargin=2.5cm, vmargin=2.5cm]{geometry}

\newcommand{\ass}{\quad\mbox{as}\quad}

\newcommand{\Sph}{\mathbb S^2}

\newcommand{\dd}{\,d}

\newcommand{\EE}{{\mathcal E}  }

\newcommand{\inn}{{\quad\hbox{in } }}
\newcommand{\onn}{{\quad\hbox{on } }}

\newcommand{\TT}{{\mathcal T}  }
\newcommand{\LLL}{{\mathcal L}  }

\newcommand{\pp}{ {\partial} }

\newcommand{\A}{\alpha }
\newcommand{\B}{\beta }

\newcommand{\vp}{\varphi}

\newcommand{\rR}{{\mathcal R}}
\newcommand{\OO}{{\mathcal O}}

\newcommand{\UU}{ {\mathcal U}}

\newcommand{\FF}{ {\mathcal F}}

\newcommand{\R} {\mathbb R}

\newcommand{\cuad}{{\sqcap\kern-.68em\sqcup}}

\newcommand{\DD}{{\mathcal D}}

\newcommand{\bb }{{\mathcal B}}

\newcommand{\wt}{\widetilde}

\newcommand{\dist}{{\rm dist}\, }

\newcommand{\ve}{\varepsilon}
\newcommand{\kk}{\kappa}

\newcommand{\be}{\begin{equation}}
	\newcommand{\ee}{\end{equation}}
\newcommand{\Lam}{\Lambda}
\newcommand{\la}{\lambda}

\newcommand{\equ}[1]{\eqref{#1}}

\newcommand{\norm}[1]{\left\|#1\right\|}

\newtheorem{lemma}{Lemma}[section]
\newtheorem{proposition}{Proposition}[section]
\newtheorem{theorem}{Theorem}
\newtheorem{corollary}{Corollary}[section]
\newtheorem{remark}{Remark}[section]
\newcommand{\bremark}{\begin{remark} \em}
	\newcommand{\eremark}{\end{remark} }

\numberwithin{equation}{section}

\begin{document}
	
	\title[Broken radial profiles and polygonal solutions]{Broken radial profiles and polygonal solutions for the fractional Yamabe equation}
	
	\author[M.~del Pino]{Manuel del Pino}
	\address{\noindent M.dP.:  Department of Mathematical Sciences, University of Bath,
		Bath BA2 7AY, United Kingdom.}
	\email{mdp59@bath.ac.uk}
	
	\author[M.~Musso]{Monica Musso}
	\address{\noindent M.M.:  Department of Mathematical Sciences, University of Bath,
		Bath BA2 7AY, United Kingdom.}
	\email{mm2683@bath.ac.uk}
	
	\begin{abstract}
		We construct sign-changing finite-energy solutions of the fractional Yamabe equation in \( \R^{2} \)
		with \( k \) negative peaks near the vertices of a regular polygon inscribed in the unit circle \( \Gamma \). The limiting contribution of the polygon as
		\( k \to \infty \) depends on \( s \). For \( 0 < s \leq 1/2 \) the solutions converge to
		the standard bubble \( U \) away from \( \Gamma \). For \( 1/2 < s \leq 1/2 + 3/2000 \)
		the negative bubbles contribute a circle potential \( B_{a_{s}} \) in the limit. The
		limiting radial solution \( v_{s} = w_{s} - B_{a_{s}} \) is positive on both sides of
		\( \Gamma \) and vanishes on \( \Gamma \) with a cusp of order \( 2 s - 1 \). We
		establish its nondegeneracy in the symmetry class of the polygon and determine the scale
		\( \mu_{k} \) of the peaks. We treat the higher-dimensional case as well, \( n \geq 3 \), for \( 0 < s \leq 1/2 \).
	\end{abstract}
	
	\maketitle
	
	\section{Introduction}
	
	In the plane the critical fractional Yamabe equation takes the form
	\be \label{equation}
	(-\Delta)^{s} u = \gamma \lvert u \rvert^{p - 1} u \inn \R^{2}, \qquad
	p = \frac{1 + s}{1 - s}, \qquad
	\gamma = \frac{\Gamma(1 + s)}{\Gamma(1 - s)},
	\ee
	where \( 0 < s < 1 \). Write \( F(t) = \lvert t \rvert^{p - 1} t \). All positive finite-energy
	solutions of~\equ{equation} are given by the bubbles~\cite{CLO}
	\be \label{bubble}
	U(x) = \left(\frac{2}{1 + \lvert x \rvert^{2}} \right)^{1 - s}, \quad
	U_{\mu, \xi}(x) = \mu^{s - 1} U((x - \xi)/\mu)
	= \left(\frac{2\, \mu}{\mu^{2} + \lvert x - \xi \rvert^{2}} \right)^{1 - s}.
	\ee
	Here \( \mu > 0 \) and \( \xi \in \R^{2} \). It is well known (see \cite{Lieb}) that these functions belong to \( \dot{H}^{s}(\R^{2}) \)
	and are the extremals for the fractional Sobolev inequality. They are non degenerate, in the sense described in \cite{DDS}. Problem \eqref{equation} can be formulated on the sphere, see ~\cite{Beckner,CG}, as well as expressed as he extension problem for the fractional Laplacian \cite{CS}.

	We seek sign-changing solutions of~\equ{equation} with large energy, whose shape consists of a large number \( k \) of negative
	bubbles superposed on a positive radial function. The centers of the negative bubbles are the vertices of a regular polygon which is to the unit circle. The problem is to determine the positive radial function and the common scale \( \mu_{k} \) of the bubbles.
	
	For the classical Yamabe equation in \( \R^{n} \), \( n \geq 3 \), one can take the standard
	bubble as the radial function. In the solutions constructed by del Pino, Musso, Pacard and
	Pistoia~\cite{DMPP} the common scale \( \mu_{k} \) is of order \( k^{-2} \) for \( n \geq 4 \).
	Dimension three is borderline, and the scale contains a logarithmic correction. Further sign-changing solutions of the classical equation are constructed in \cite{Ding, DMPP2, lisun1, lisun2, MedinaMusso, MedinaMussoWei}. For \( n \geq 3 \), Garrido and
	Musso~\cite{GM} constructed polygonal solutions of the fractional problem for \( 1/2 < s < 1 \). Also in this case the  order of \( \mu_{k} \) is \( k^{-2} \).
	
	\medskip
	For \eqref{equation} in the plane, we see that the sum of negative bubbles is proportional to $\sum_{j=1}^k j^{2(s-1)}$, hence summable when $s<\frac12$. For \( 0 < s < 1/2 \) one can choose the standard bubble \( U \) as the central positive radial profile, with \( \mu_{k} \)
	of order \( k^{-2} \). At \( s = 1/2 \) the logarithmic correction appears in \( \mu_{k} \), in analogy to what happens  in dimension three
	for the classical problem. This case has been considered in \cite{CFG} in
	the study of stationary solutions of the surface quasi-geostrophic equation. In both cases the polygon contributes a vanishing term away from the unit circle as \( k \to \infty \).
	
	\medskip
	Our main interest is in \( s > 1/2 \). The sum of the \( k \) bubbles has a nonzero limit even
	at the origin. At a fixed vertex, the sum with the bubble at that vertex omitted is, to leading order, the value of a potential carried by the circle. The radial positive function must now agree with this potential on the circle, and their difference has a cusp there. The standard bubble $U$ can not be taken here.
	
	\medskip
	For a positive integer \( k \) take the vertices
	\be \label{centres}
	\xi_{j, k} = \sqrt{1 - \mu_{k}^{2}}
	\left(\cos \frac{2 \pi(j - 1)}{k}, \sin \frac{2 \pi(j - 1)}{k} \right),
	\qquad 1 \leq j \leq k,
	\ee
	where \( 0 < \mu_{k} < 1 \). With the notation of~\equ{bubble}, set
	\[
	B_{k} (x) = \sum_{j = 1}^{k} U_{\mu_{k}, \xi_{j, k}} (x) = 2^{1 - s} \mu_{k}^{1 - s}
	\sum_{j = 1}^{k} (\mu_{k}^{2} + \lvert x - \xi_{j, k} \rvert^{2})^{s - 1}.
	\]
	This choice of radius ensures that each \( U_{\mu_{k}, \xi_{j, k}} \) is invariant under
	Kelvin inversion, that is, it satisfies
	\be \label{kelvin}
	u(x) \, =\, \lvert x \rvert^{2 s - 2} u(x/ \lvert x \rvert^{2}).
	\ee
	
	\medskip
	Let \( D = \{x \in \R^{2}: \lvert x \rvert < 1\} \), \( \Gamma = \pp D \) and let
	\( \sigma_{\Gamma} \) denote arclength measure on \( \Gamma \). Suppose that
	\( 1/2 < s < 1 \) and \( \mu_{k} \to 0 \) as \( k \to \infty \). On any compact set
	\( K \subset \R^{2} \setminus \Gamma \) we have
	\[
	\sup_{\substack{x \in K\\ 1 \leq j \leq k}}
	\left\lvert
	(\mu_{k}^{2} + \lvert x - \xi_{j, k} \rvert^{2})^{s - 1}
	- \lvert x - \xi_{j} \rvert^{2 s - 2}
	\right\rvert
	\lesssim \mu_{k}^{2}, \quad \xi_{j} = \left(\cos \frac{2 \pi(j - 1)}{k}, \sin \frac{2 \pi(j
		- 1)}{k} \right).
	\]
	The associated Riemann sums converge uniformly for \( x \in K \),
	\[
	\frac{1}{k} \sum_{j = 1}^{k}\, \lvert x - \xi_{j} \rvert^{2 s - 2}
	\to
	\frac{1}{2 \pi} \int_{0}^{2 \pi}
	\lvert x - (\cos \theta, \sin \theta) \rvert^{2 s - 2} \dd \theta
	=
	\frac{1}{2 \pi} \int_{\Gamma}
	\lvert x - \xi \rvert^{2 s - 2} \dd \sigma_{\Gamma}(\xi) \ass k \to \infty,
	\]
	and the integral is finite even for \( x \in \Gamma \), since \( 2 s - 2 > -1 \). Assume also that
	\[
	k \mu_{k}^{1 - s} \, \to\, a \in (0, \infty) \ass k \to \infty.
	\]
	Then \( B_{k} \to B_{a} \) locally uniformly in \( \R^{2} \setminus \Gamma \), where
	\be \label{circleplane}
	B_{a}(x) \, =\, \frac{2^{1 - s} a}{2 \pi}
	\int_{\Gamma}\, \lvert x - \xi \rvert^{2 s - 2} \dd \sigma_{\Gamma}(\xi).
	\ee
	There is also convergence in \( L^{1}_{\mathrm{loc}}(\R^{2}) \).
	
	\medskip
	Denote the positive radial function by \( w \). Off \( \Gamma \) we have local uniform
	convergence of \( w - B_{k} \) to \( v = w - B_{a} \). Now at \( \xi_{j, k} \) the bubble \( U_{\mu_{k}, \xi_{j, k}} \) itself solves \equ{equation}. This suggests that the contribution \( w - \sum_{i \neq j} U_{\mu_{k}, \xi_{i, k}} \) of all the other terms should tend to zero there.
	We thus expect the limiting profile \( v \) to satisfy \( v = 0 \) on \( \Gamma \).
	
	\medskip
	This motivates the search for a radial function \( v \in \dot{H}^{s}(\R^{2}) \cap C(\R^{2}) \), positive in
	\( D \), satisfying
	\be \label{brokenproblem}
	\begin{aligned}
		(-\Delta)^{s} v &= \gamma v^{p} \quad \text{in }D, \quad
		v = 0 \quad \text{on }\Gamma, \\
		v(x) &= \lvert x \rvert^{2 s - 2} v(x/ \lvert x \rvert^{2}) \quad \text{for } \lvert x \rvert > 1.
	\end{aligned}
	\ee
	We refer to \equ{brokenproblem} as the broken elliptic problem.  To evaluate \( (-\Delta)^s v \) in
	\( D \), we use the values in \( D \) together with their Kelvin continuation
	outside the disk, that is the two sides of the circle remain coupled
	through the nonlocal operator. Kelvin invariance gives
	positivity outside the closed disk and \( v(x) = O( \lvert x \rvert^{2 s - 2}) \) at
	infinity. Since \( s > 1/2 \), the trace on \( \Gamma \) is well defined for functions in
	\( \dot{H}^{s}(\R^{2}) \). Lemma~\ref{brokenweakequivalence} gives an equivalent
	formulation in terms of the energy. For every \( \eta \in \dot{H}^{s}(\R^{2}) \) with
	zero trace on \( \Gamma \) we require
	\be \label{brokenweak}
	\int_{\R^{2}} (-\Delta)^{s/2} v\, (-\Delta)^{s/2} \eta \dd x
	\, =\, \gamma \int_{\R^{2}} v^{p} \eta \dd x.
	\ee
	
	\medskip
	The solution \( v_{s} \) of~\equ{brokenproblem} that we construct has a cusp in the
	direction normal to \( \Gamma \). More precisely,
	\be \label{cuspintro}
	0 \, <\, \lim_{\lvert x \rvert \to 1}
	\frac{v_{s}(x)}{\bigl\lvert \lvert x \rvert - 1 \bigr\rvert^{2 s - 1}} \, <\, \infty.
	\ee
	On the whole plane the equation reads
	\be \label{limitequation}
	(-\Delta)^{s} v \, =\, \gamma v^{p} - \la \sigma_{\Gamma}
	\inn \R^{2},
	\ee
	where the profile determines the constant \( \la > 0 \).
	
	\medskip
	To construct the approximation \( w - B_{k} \), we must therefore find \( w \) and
	\( a > 0 \) simultaneously. They satisfy
	\[
	(-\Delta)^{s} w \, =\, \gamma \lvert w - B_{a} \rvert^{p - 1} (w - B_{a}), \qquad
	w - B_{a} \, =\, 0 \quad \hbox{on }\Gamma.
	\]
	Thus \( w \) is the regular function from which we subtract the individual bubbles,
	whereas \( v = w - B_{a} \) is the profile observed away from \( \Gamma \).
	
	We can now state our main result.
	
	\begin{theorem}[The broken elliptic profile and polygonal solutions]\label{main}
		For each fixed \( s \) with
		\be \label{range}
		\frac{1}{2} \, <\, s \, \leq\, \frac{1}{2} + \frac{3}{2000},
		\ee
		there exist a positive radial function \( w_{s} \) and a number \( a_{s} > 0 \) such that
		\( v_{s} = w_{s} - B_{a_{s}} \) belongs to \( \dot{H}^{s}(\R^{2}) \cap C(\R^{2}) \) and
		solves~\equ{brokenproblem}. It satisfies~\equ{limitequation} with \( \la = \la_{s} \),
		where
		\be \label{limitmass}
		\la_{s} \, =\, \frac{2^{s} a_{s} \Gamma(s)}{\Gamma(1 - s)}.
		\ee
		This profile is nondegenerate in the sense specified below.
		
		For every sufficiently large integer \( k \), equation
		\equ{equation} has a nonradial sign-changing solution
		\be \label{solution}
		u_{k} \, =\, w_{s} - \sum_{j = 1}^{k} U_{\mu_{k}, \xi_{j, k}} + \phi_{k},
		\ee
		where
		\be \label{scale}
		\mu_{k} = \left(\frac{a_{s}}{k} \right)^{1/(1 - s)}
		(1 + O_{s}(k^{1 - 2 s})) \ass k \to \infty, \quad
		\sup_{x \in \R^{2}} \frac{\lvert \phi_{k}(x) \rvert}{U(x)}
		+ \norm{\phi_{k}}_{\dot{H}^{s}(\R^{2})}
		\leq C_{s}\, k^{1 - 2 s}.
		\ee
		The solutions are invariant under rotation by \( 2 \pi/k \), reflection in the
		\( x_{1} \) axis, and the Kelvin transform \equ{kelvin}. For each \( k \) the energy is
		finite, and \( \norm{u_{k}}_{\dot{H}^{s}}^{2} \to \infty \) as \( k \to \infty \).
		
		As \( k \to \infty \), \( u_{k} \) converges to \( v_{s} \) locally uniformly outside
		\( \Gamma \) and in \( L^{1}_{\mathrm{loc}}(\R^{2}) \). In the sense of measures,
		\be \label{nonlinearitylimit}
		\gamma \lvert u_{k} \rvert^{p - 1} u_{k} \dd x
		\, \rightharpoonup\, \gamma v_{s}^{p} \dd x - \la_{s} \sigma_{\Gamma} \ass k \to \infty.
		\ee
		As \( s \downarrow 1/2 \),
		\[
		a_{s} = \frac{\pi}{\sqrt2}(2 s - 1)(1 + O(2 s - 1)), \qquad
		\sup_{x} \frac{\lvert w_{s}(x) - U(x) \rvert}{U(x)} = O(2 s - 1).
		\]
	\end{theorem}
	
	\medskip
	Neither \( u_{k} \to w_{s} - B_{a_{s}} \) nor \( B_{k} \to B_{a_{s}} \) holds in energy.
	Write \( U_{j} = U_{\mu_{k}, \xi_{j, k}} \). Then
	\( \norm{U_{j}}_{\dot{H}^{s}} = \norm{U}_{\dot{H}^{s}} \), and
	\[
	\norm{B_{k}}_{\dot{H}^{s}}^{2}
	= \sum_{j}\, \norm{U_{j}}_{\dot{H}^{s}}^{2}
	+ \gamma \sum_{i \neq j} \int_{\R^{2}} U_{i} U_{j}^{p} \dd x
	\geq k \norm{U}_{\dot{H}^{s}}^{2}.
	\]
	On the other hand, \( B_{a_{s}} \) has finite energy, as
	\[
	(-\Delta)^{s} B_{a_{s}} = \la_{s} \sigma_{\Gamma}, \qquad
	\norm{B_{a_{s}}}_{\dot{H}^{s}}^{2}
	= \la_{s} \int_{\Gamma} B_{a_{s}} \dd \sigma_{\Gamma}
	= 2 \pi \la_{s} B_{a_{s}}(1) < \infty.
	\]
	Indeed, the kernel is integrable on the circle since \( 2 - 2 s < 1 \). At infinity,
	however, the decay is too slow for \( B_{a} \) to belong to \( L^{2}(\R^{2}) \).
	
	\medskip
	We expect the broken radial profile to exist throughout the range \( 1/2 < s < 1 \). Our
	proof uses a linearization about \( U \) and requires \( s \) to be close to \( 1/2 \).
	
	The nondegeneracy assertion in Theorem~\ref{main} has the following meaning. Let
	\( k \geq 2 \) and let \( \vp \in \dot{H}^{s}(\R^{2}) \) be invariant under rotation by
	\( 2 \pi/k \) and reflection in the \( x_{1} \)-axis. If \( \vp \) solves
	\begin{align*}
		(-\Delta)^{s} \vp &= p\, \gamma v_{s}^{p - 1} \vp  \quad \text{in }D, \quad 
		\vp = 0 \quad \text{on }\Gamma, \\
		\vp(x) &= \lvert x \rvert^{2 s - 2} \vp(x/ \lvert x \rvert^{2}) \quad \text{for } \lvert x \rvert > 1.
	\end{align*}
	then \( \vp = 0 \). We prove this in Proposition~\ref{perturbativebrokennondegeneracy}.
	
	\medskip
	We next state the corresponding results for \( 0 < s \leq 1/2 \).
	
	\begin{theorem}[Below one half]\label{mainlow}
		Let \( 0 < s < 1/2 \). Here \( (2 - 2 s) > 1 \) and
		\( \zeta(2 - 2 s) = \sum_{l = 1}^{\infty} l^{2 s - 2} \). Define
		\be \label{lowconstants}
		d_{s} = \left[2^{s} \pi^{2 s - 2} \zeta(2 - 2 s) \right]^{-1/(1 - s)},
		\qquad \theta_{s} = \frac{1}{4} \min \{s, 1 - 2 s\} > 0.
		\ee
		For every sufficiently large integer \( k \), equation \equ{equation} has a bounded,
		finite-energy, nonradial sign-changing solution
		\[
		u_{k} \, =\, U - B_{k} + \phi_{k}, \qquad
		\mu_{k} \, =\, d_{s} k^{-2}(1 + o(1)), \quad o(1) \to 0 \ass k \to \infty.
		\]
		It is invariant under rotation by \( 2 \pi/k \), reflection in the \( x_{1} \) axis,
		and Kelvin transform~\equ{kelvin}. Its remainder satisfies
		\be \label{lowremainder}
		\lvert \phi_{k}(x) \rvert \leq C_{s}\{k^{-\theta_{s}} U(x) + k^{-2 s} B_{k}(x)\}, \qquad
		\norm{\phi_{k}}_{\dot{H}^{s}} \leq C_{s}\, k^{-\theta_{s}}.
		\ee
		The solutions converge to \( U \) locally uniformly outside the unit circle $\Gamma$ as \( k \to \infty \), and
		\( \norm{u_{k}}_{\dot{H}^{s}}^{2} \geq C_{s}^{-1} k \) for large \( k \). The nonlinear
		term $\gamma F(u_k)$ converges to \( \gamma U^{p} \) as signed measure on compact subsets of the plane.
	\end{theorem}
	
	For  \( s = 1/2 \) we obtain:
	
	\begin{theorem}[The half-order family, cf.~\cite{CFG}]
		\label{mainhalf}
		Let \( s = 1/2 \). For every sufficiently large integer \( k \), equation \equ{equation}
		has a bounded smooth finite-energy nonradial sign-changing solution
		\be \label{halfsolution}
		u_{k} \, =\, U - B_{k} + \phi_{k}, \qquad
		\mu_{k} \, =\, \frac{\pi^{2}}{2(k \log k)^{2}}
		(1 + O(( \log k)^{-1})) \ass k \to \infty.
		\ee
		It has the rotation, reflection and Kelvin symmetries stated above, and its remainder
		satisfies
		\be \label{halfremainder}
		\lvert \phi_{k} \rvert \leq C\{( \log k)^{-1} U + k^{-1} B_{k}\}, \qquad
		\norm{\phi_{k}}_{\dot{H}^{1/2}} \leq C( \log k)^{-1}.
		\ee
		The solutions converge to \( U \) locally uniformly off \( \Gamma \) as \( k \to \infty \), their energy
		satisfies \( \norm{u_{k}}_{\dot{H}^{1/2}}^{2} \geq C^{-1} k \), and
		\( \gamma u_{k}^{3} \dd x \rightharpoonup \gamma U^{3} \dd x \) as signed measures on
		compact subsets of the plane.
	\end{theorem}
	
	The energy estimate in~\equ{halfremainder} is due to Castro, Fern\'andez and
	Garc\'ia~\cite[(3.55)]{CFG}. In Section~\ref{sechalf} we also obtain the weighted
	\( L^{\infty} \) estimate for \( \phi_{k} \).
	
	Table~\ref{tablescales} compares the scales and the limiting profiles in
	Theorems~\ref{main}--\ref{mainhalf} with those in higher dimensions.
	
	\begin{table}[htbp]
		\centering
		\small
		\setlength{\tabcolsep}{5pt}
		\begin{tabular}{@{}cccc@{}}
			\toprule
			Dimension & Order & Width \( \mu_{k} \) & Limiting profile\\
			\midrule
			\( 2 \) & \( 0 < s < 1/2 \) & \( \approx k^{-2} \) & Standard bubble \( U \)\\[3pt]
			\( 2 \) & \( s = 1/2 \) & \( \displaystyle \sim \frac{\pi^{2}}{2(k \log k)^{2}} \)
			& Standard bubble \( U \)\\[6pt]
			\( 2 \) & \( 1/2 < s \leq \frac{1}{2} + \frac{3}{2000} \)
			& \( \displaystyle \sim (a_{s}/k)^{1/(1 - s)} \) & Broken profile \( v_{s} \)\\[4pt]
			\( n \geq 3 \) & \( 0 < s < 1 \) & \( \approx k^{-2} \) & Standard bubble \( U \)\\
			\bottomrule
		\end{tabular}
		\caption{Bubble widths and limits away from the circle as \( k \to \infty \)
			for fixed \( s \) and dimension. The comparison constants may depend on both.
			The last row combines Section~\ref{secdimensions} with~\cite{GM}.
			Here \( U \) denotes the standard bubble in the corresponding dimension.}
		\label{tablescales}
	\end{table}
	
	\medskip
	\medskip\noindent
	{\it Scheme of the paper.} \ \ Consider the interaction at the first vertex. In the sum of the other \( k - 1 \) bubbles
	the contribution of the \( l \)th neighbour on either side involves the power
	\( l^{2 s - 2} \). For \( s < 1/2 \) one may first sum over a fixed number of neighbours
	and then let this number tend to infinity. The balance with \( U \) gives
	\( \mu_{k} \sim d_{s} k^{-2} \) as \( k \to \infty \). At \( s = 1/2 \) the sum grows like \( \log k \),
	accounting for the extra factor in~\equ{halfsolution}. In either case the sum of all the
	bubbles tends to zero locally uniformly outside \( \Gamma \).
	
	When \( s > 1/2 \) we must take account, already to first order, of all the vertices. What
	changes is that for \( x \in \Gamma \) the singularity of \( \xi \mapsto \lvert x - \xi \rvert^{2 s - 2} \) is integrable on \( \Gamma \). The condition at the first vertex now reads
	\[
	w = B_{a} \onn \Gamma.
	\]
	On passing by stereographic projection to $\Sph$ we can write this condition simply as $ W|_{E} = \tau$, with $E$ the equator and $\tau$ a real number. To find the pair \( W \), \( \tau \) we
	perturb in Section~\ref{secpreliminaries} the constant solution \( 1 \). It is the behaviour of
	the potential at \( E \) that accounts for the cusp in \( v_{s} \).
	
	In replacing the circle by the polygon we leave a small mismatch \( W_{g}|_{E} - \tau_{g} = g \). For a given \( g \) we solve the outer equation, determining \( \eta \) at the same time. We
	then solve the inner equation modulo the dilation mode. Symmetry rules out the translation modes. To find the leading term we must therefore go one
	order further in the sum at a vertex. The term containing \( d_{s} \) in~\equ{singularsum}
	determines, to leading order, the value \( g_{k} \) for which \( c_{k}(g_{k}) = 0 \). We do this
	in Section~\ref{secconstruction}.
	
	For the regular profile \( U \) we can work directly with the scale, as we do for \( s < 1/2 \)
	in Section~\ref{seclow}. In Section~\ref{sechalf} we use smaller cutoff balls and change the
	weight to account for the logarithmic growth of the inner potential. The case of dimensions \( n \geq3 \) is considered in Section~\ref{secdimensions}.
	
	\medskip
	\noindent
	We write \( A \approx_{s} B \) if
	\( C_{s}^{-1} B \leq A \leq C_{s} B \)
	for some constant \( C_{s} \geq 1 \), independent of \( k \),
	which may depend on \( s \) and on the fixed parameters of the construction.
	
	\section{The limiting profile and the linear estimates}
	\label{secpreliminaries}
	
	For \( s \) in~\equ{range}, our first task is to find the regular radial function \( w \) and the strength \( a \) of the circle potential. Suppose \( k \mu_{k}^{1 - s} \to a > 0 \). The Riemann sum argument giving~\equ{circleplane} yields
	\[
	B_{k} \to B_{a}, \qquad
	w - \sum_{j} U_{\mu_{k}, \xi_{j, k}} \to v := w - B_{a} \quad \text{as }k \to \infty
	\]
	locally uniformly off \( \Gamma \) and in \( L^{1}_{\mathrm{loc}}(\R^{2}) \). Requiring that \( v = 0 \) on \( \Gamma \) ties the choice of \( w \) to that of \( a \).
	
	We begin with the conformal identities and the corresponding energy space on the sphere. Having
	constructed \( w \) and \( a \), we prove that \( v \) is positive off the circle and find its
	expansion at \( \Gamma \). We then turn to the linearized equation. 
	
	\subsection{Conformal formulation, energy and traces}
	
	We denote by \( \dot{H}^{s}(\R^{2}) \) the completion of \( C_{c}^{\infty}(\R^{2}) \)
	under the norm
	\[
	\norm{u}_{\dot{H}^{s}}^{2}
	= \int_{\R^{2}} \lvert (-\Delta)^{s/2}u \rvert^{2}\dd x.
	\]
	This norm is equivalent to the Gagliardo seminorm; the two squared norms differ
	by a positive factor depending only on \( s \). We use the above normalization
	throughout, including in the conformal energy identities below.
	The standard Sobolev and dual potential estimates are
	\be \label{sobolevdual}
	\norm{u}_{L^{p + 1}(\R^{2})} \leq C_{s}\, \norm{u}_{\dot{H}^{s}}, \qquad
	\norm{(-\Delta)^{-s} f} _{\dot{H}^{s}}
	\leq C_{s}\, \norm{f}_{L^{\frac{2}{1 + s}}(\R^{2})}.
	\ee
	
	Both~\equ{equation} and the norm are invariant under the change of scale and centre \( u(x) \mapsto \mu^{s - 1} u((x - \xi)/\mu) \). The corresponding invariance under Kelvin inversion
	follows from \( (2 - 2 s)p = 2 + 2 s \) and
	\[
	(-\Delta)^{s}[ \lvert x \rvert^{2 s - 2} u(x/ \lvert x \rvert^{2})]
	= \lvert x \rvert^{-2 s - 2}[(-\Delta)^{s} u](x/ \lvert x \rvert^{2}).
	\]
	Checking the identities on smooth functions is enough, since the finite-energy case follows
	by density.
	
	On the unit sphere \( \Sph = \{z \in \R^{3}: \lvert z \rvert = 1\} \) we denote surface measure
	by \( dA \). Our convention for stereographic projection is
	\[
	\Pi(x) = \left(\frac{2 x}{1 + \lvert x \rvert^{2}}, \frac{1 - \lvert x \rvert^{2}}{1 +
		\lvert x \rvert^{2}} \right)
	\in \Sph,
	\qquad E = \{z \in \Sph:z_{3} = 0\}.
	\]
	Thus \( \Pi \) maps \( \R^{2} \) onto \( \Sph \setminus \{(0, 0, -1)\} \), with Jacobian given by
	\[
	\dd A(\Pi(x))
	\, =\, \left(\frac{2}{1 + \lvert x \rvert^{2}} \right)^{2} \dd x
	\, =\, U(x)^{p + 1} \dd x.
	\]
	To \( f \) on \( \Sph \) we associate by conformal transformation the following function on \( \R^{2} \),
	\be \label{Tdef}
	(Tf)(x) \, =\, U(x)f(\Pi(x)).
	\ee
	
	In terms of \( T \), radial functions correspond to functions invariant under rotations about
	the \( z_{3} \)-axis. Kelvin invariant functions correspond to those even in \( z_{3} \). We denote by
	\( Q_{\theta} \) the rotation through an angle \( \theta \) about the vertical axis and
	by \( \rho \) the reflection across the equator \( E \).
	
	\medskip
	With \( \dd \omega = \dd A/(4 \pi) \) the change of variables gives
	\[
	\norm{Tf}_{L^{p + 1}(\R^{2}, \dd x)}
	\, =\, (4 \pi)^{1/(p + 1)}\, \norm{f}_{L^{p + 1}(\Sph, \dd \omega)}.
	\]
	The conformal fractional operator \( P = P_{s} \) on \( \Sph \) is defined as
	\be \label{covariance}
	(-\Delta)^{s}[T(f)] \, =\, U^{p}[(Pf) \circ \Pi].
	\ee
	On the spherical harmonics of degree \( l \), \( P \) has eigenvalue
	\be \label{spectrum}
	\nu_{l} \, =\, \frac{\Gamma(l + 1 + s)}{\Gamma(l + 1 - s)}.
	\ee
	In particular, \( \nu_{1} = p \gamma \) and \( P1 = \gamma \). The inverse is given by
	\be \label{sphereriesz}
	P_{s}^{-1} f(z) = \frac{c_{s}}{4 \pi} \int_{\Sph}\, \lvert z - y \rvert^{2 s - 2} f(y) \dd A(y),
	\qquad c_{s} = \frac{\Gamma(1 - s)}{2^{2 s - 2} \Gamma(s)}.
	\ee
	Multiplying~\equ{covariance} by \( Tf \) and integrating, we find
	\[
	\norm{Tf}_{\dot{H}^{s}(\R^{2})}^{2}
	\, =\, \int_{\Sph} fPf \dd A
	\, =\, \norm{f}_{H^{s}(P)}^{2}.
	\]
	The energy norm is equivalent to the usual \( H^{s}(\Sph) \)-norm. For \( s > 1/2 \),
	\( T \) becomes an isometry from the equatorially even functions with zero trace on
	\( E \) onto the Kelvin invariant functions with zero trace on \( \Gamma \).
	
	\medskip
	For \( f \in H^{s}(\Sph) \) we transport the Euclidean quadratic form by \( T \) and use
	\( P1 = \gamma \) to obtain
	\[
	\norm{{Tf}}_{\dot{H}^{s}(\R^{2})}^{2}
	= \int_{\Sph} fPf \dd A
	= \gamma \int_{\Sph} f^{2} \dd A
	+ \frac{C_{s}}{2} \iint_{\Sph \times \Sph}
	\frac{\lvert f(z) - f(y) \rvert^{2}}{\lvert z - y \rvert^{2 + 2 s}} \dd A(z) \dd A(y).
	\]
	Here \( C_{s} = \frac{4^{s} s \gamma}{\pi} \). In particular, we have
	\be \label{energycoercivity}
	\int_{\Sph} fPf \dd A \, \geq\, \gamma \int_{\Sph} f^{2} \dd A.
	\ee
	Since \( T(f^{-}) = (Tf)^{-} \), we also have
	\( f^{-} = \max \{-f, 0\} \in H^{s}(\Sph) \) and
	\be \label{negativepartform}
	\int_{\Sph} fPf^{-} \dd A \, \leq\, -\int_{\Sph} f^{-} Pf^{-} \dd A.
	\ee
	Now, for \( s > 1/2 \), the trace map
	\( \operatorname{Tr}_{E} \colon H^{s}(\Sph) \to H^{s - 1/2}(E) \) is continuous. In
	particular,
	\( \langle \sigma_{E}, f \rangle = \int_{E}\operatorname{Tr}_{E} f \dd \sigma_{E} \)
	vanishes whenever \( f \) has zero trace on \( E \).
	
	\medskip
	\begin{lemma}\label{brokenweakequivalence}
		Let \( 1/2 < s < 1 \). Assume that the function
		\( v \in \dot{H}^{s}(\R^{2}) \cap C(\R^{2}) \) is radial, Kelvin invariant, positive in
		\( D \), and has zero trace on \( \Gamma \). Write \( V = T^{-1} v \) and set
		\[
		X_{0} \, =\, \{\phi \in H^{s}(\Sph):\operatorname{Tr}_{E} \phi \, =\, 0\}.
		\]
		The following assertions are equivalent.
		\begin{enumerate}
			\item[(i)] With the prescribed continuation by Kelvin inversion, \( v \)
			solves~\equ{brokenproblem} in the sense of distributions in \( D \). \item[(ii)] \( v \) is a
			weak solution in the sense of~\equ{brokenweak}, or, in terms of functions on the sphere,
			\[
			\langle PV, \phi \rangle
			= \gamma \int_{\Sph} V^{p} \phi \dd A
			\qquad \text{for every }\phi \in X_{0}.
			\]
			\item[(iii)] There exists \( \la_{v} \in \R \) such that
			\[
			PV - \gamma V^{p} \, =\, \la_{v}\, \sigma_{E}
			\inn \DD'(\Sph),
			\]
			or, equivalently,
			\[
			(-\Delta)^{s} v - \gamma v^{p} \, =\, \la_{v}\, \sigma_{\Gamma}
			\]
			in the distributional sense in \( \R^{2} \).
		\end{enumerate}
		For the equation linearized at this profile one still has equivalence of the classical and weak
		formulations if \( w \in \dot{H}^{s}(\R^{2}) \) is Kelvin invariant and vanishes in the sense of
		traces on \( \Gamma \). No radiality assumption on \( w \) is needed here.
	\end{lemma}
	
	\begin{proof}
		For brevity write \( R = PV - \gamma V^{p} \). Note that \( R \in H^{-s}(\Sph) \) by the Sobolev
		embedding. By the energy isometry for \( T \), taking into account the change of measure \( \dd A(\Pi(x)) = U^{p + 1} \dd x \), we find
		\[
		\int_{\Sph} R\, \phi \dd A
		= \int_{\R^{2}} [(-\Delta)^{s} v - \gamma v^{p}]\, T \phi \dd x
		\qquad \text{for every }\phi \in H^{s}(\Sph).
		\]
		Note that \( Q_{\theta} \) as well as reflection in \( E \) commutes with \( P \). In
		particular \( R \) enjoys the same symmetries as \( V \). To see the effect on a test function
		\( \phi \in X_{0} \) consider
		\[
		\phi_{\mathrm{sym}}
		= \frac{1}{2 \pi} \int_{0}^{2 \pi}
		\left(\frac{\phi + \phi \circ \rho}{2} \right) \circ Q_{\theta}
		\dd \theta.
		\]
		The reflection \( \rho \) keeps the equator \( E \) fixed, while \( Q_{\theta}(E) = E \). Thus the average is in \( X_{0} \), is axially symmetric, is even and satisfies
		\[
		\int_{\Sph} R\, \phi \dd A
		\, =\, \int_{\Sph} R\, \phi_{\mathrm{sym}} \dd A.
		\]
		
		\smallskip
		\noindent\emph{Equivalence of (i) and (ii).}
		Suppose (i) holds. Changing variables yields \( \int_{\Sph} R \phi \dd A = 0 \) for \( \phi \)  with support in the open northern hemisphere. Reflecting across \( E \) gives the identical assertion for test functions in the southern hemisphere. Hence the identity holds for all \( \phi \in C_{c}^{\infty}(\Sph \setminus E) \).
		
		Let us check that \( C_{c}^{\infty}(\Sph \setminus E) \) is dense in \( X_{0} \).
		We approximate a function belonging to \( X_{0} \) in \( H^{s} \) by smooth functions and we subtract extensions of their traces. The trace map that sends smooth data on \( E \) to smooth functions on \( \Sph \) has a bounded right inverse, which we use for the above. The traces converge to zero in
		\( H^{s-1/2}(E) \), and consequently the terms subtracted converge to zero in \( H^{s} \).
		We have thus produced  smooth approximations with zero trace.
		For these smooth functions \( g \), we have \( g=O(\dist(\cdot,E)) \).
		A cutoff in an \( \ve \)-neighbourhood of \( E \) therefore modifies its
		\( H^{1} \)-norm by at most \( O_g(\ve^{1/2}) \), and its \( H^{s} \)-norm
		by a quantity tending to zero. Taking a diagonal sequence proves that \( C_{c}^{\infty}(\Sph \setminus E) \) is dense in \( X_{0} \) and hence (ii).
		
		Conversely, assuming (ii), take \( \eta \in C_{c}^{\infty}(D) \). Then \( T^{-1} \eta \) is smooth with support in the northern hemisphere, hence belongs to \( X_{0} \). Taking
		\( T^{-1} \eta \) for test function in (ii) we get (i), with test function \( \eta \) in the
		disk.
		
		\smallskip
		\noindent\emph{Equivalence of (ii) and (iii).}
		To deduce (iii) from (ii), for \( \phi \in C^{\infty}(\Sph) \) write
		\[
		\bar{\phi}(x) = \frac{\int_{0}^{2 \pi} \phi(Q_{\theta} x) \dd \theta}{2 \pi}
		-\frac{\int_{E} \phi \dd \sigma_{E}}{2 \pi}.
		\]
		Then \( \bar{\phi} \in X_{0} \). By rotational invariance and (ii),
		\[
		\int_{\Sph} R\, \phi \dd A
		= \int_{\Sph} R\, \frac{\int_{0}^{2 \pi} \phi (Q_{\theta} x)\, d \theta}{2 \pi} \dd A =
		\frac{\int_{\Sph} R \dd A}{2 \pi} \int_{E} \phi \dd \sigma_{E}.
		\]
		This is (iii), with \( \la_{v} = \frac{\int_{\Sph} R \dd A}{2 \pi} \). In the equation in \( \R^{2} \) we get the same coefficient occurs, as \( U = 1 \) on \( \Gamma \) and \( \Pi|_{\Gamma} \) preserves length. On the other hand, by the trace theorem \( \langle \sigma_{E}, \phi \rangle = \int_{E}\operatorname{Tr}_{E} \phi\,
		\dd \sigma_{E} \) for \( \phi \in H^{s}(\Sph) \). Since this vanishes on \( X_{0} \), (ii)
		follows from (iii).
		
		\smallskip
		\noindent\emph{Linearized equation.}
		In the linearized problem write \( w = TW \) and \( R_{W} = PW - p \gamma V^{p - 1} W \). The Kelvin symmetry makes \( W \) even in \( z_{3} \). Also \( V \) is bounded on the closed northern hemisphere by continuity, and hence on the sphere by reflection. In particular \( R_{W} \in H^{-s}(\Sph) \) is even in \( z_{3} \). If the linearized equation holds in \( D \), we can test \( R_{W} \) against functions
		supported in the northern hemisphere and get zero. We get zero also for tests supported in the
		southern hemisphere, by reflection, and hence on all of \( X_{0} \) by the same density
		argument. Conversely, for \( \eta \in C_{c}^{\infty}(D) \) take the even part of \( T^{-1} \eta \), which belongs to \( X_{0} \). The linearized identity in the energy space gives precisely
		the equation in the disk against \( \eta \).
	\end{proof}
	
	We use two regularity estimates for \( P^{-1} \). Recall that its kernel is
	singular of order \( \lvert z - y \rvert^{2 s - 2} \). For \( s \geq 1/2 \) in a fixed small interval we obtain from
	Theorem~2.2 in Section~4.2 of \cite[p.~155]{Mizuta}
	\[
	\norm{P^{-1} f}_{C^{1/2}} \, \leq\, C\, \norm{f}_{4}.
	\]
	For bounded \( f \) and fixed \( s > 1/2 \), Proposition~2.9 of~\cite{Silvestre} gives
	\[
	\norm{P^{-1} f}_{C^{1, \B}} \, \leq\, C_{s, \B}\, \norm{f}_{\infty},
	\qquad 0 \, <\, \B < 2 s - 1.
	\]
	Here H\"older norms are measured in smooth local charts.
	
	\medskip
	\begin{proposition}[Existence of the broken profile]\label{secbackground}
		For any \( \frac{1}{2} < s \leq \frac{1}{2} + \frac{3}{2000} \), there are \( a_{s} > 0 \)
		and a positive radial, Kelvin invariant function
		\( w_{s} \in \dot{H}^{s}(\R^{2}) \cap C(\R^{2}) \) with the following properties. Let
		\( B_{a_{s}} \) be the circle potential in~\equ{circleplane} and set
		\( v_{s} = w_{s} - B_{a_{s}} \). Then
		\[
		(-\Delta)^{s} w_{s} = \gamma v_{s}^{p} \inn \R^{2},
		\qquad
		v_{s} = 0 \onn \Gamma,
		\qquad
		v_{s} > 0 \inn \R^{2} \setminus \Gamma.
		\]
		The profile \( v_{s} \) belongs to \( \dot{H}^{s}(\R^{2}) \cap C(\R^{2}) \), is radial
		and Kelvin invariant, and satisfies~\equ{limitequation}
		\[
		(-\Delta)^{s} v_{s}
		= \gamma v_{s}^{p}
		-\frac{2^{s} \Gamma(s)}{\Gamma(1 - s)}\, a_{s}\, \sigma_{\Gamma}
		\qquad \text{in }\DD'(\R^{2}).
		\]
		In particular, \( v_{s} \) solves~\equ{brokenproblem} and \equ{brokenweak}. As
		\( s \downarrow 1/2 \),
		\be \label{massleading}
		a_{s} = \frac{\pi}{\sqrt{2}}\, (2 s - 1)\, \bigl(1 + O(2 s - 1) \bigr),
		\qquad
		\left\|\frac{w_{s}}{U} - 1 \right\|_{L^{\infty}(\R^{2})} = O(2 s -1).
		\ee
	\end{proposition}
	
	\begin{proof}
		Write \( \delta = 2 s - 1 \). For \( s \) in the range
		\( \frac{1}{2} < s \leq \frac{1}{2} + \frac{3}{2000} \), we check that
		\be \label{gammabounds}
		\frac{397}{800} < \gamma < \frac{1}{2}, \qquad
		3 < p < \frac{151}{50}, \qquad
		\frac{3}{2} < p\, \gamma < \frac{151}{100}.
		\ee
		
		We use \( Tf = U(f \circ \Pi) \) from~\equ{Tdef} to write the problem on \( \Sph \). Let
		\( w_{s} = TW_{s} \) and \( v_{s} = TV_{s} \), with \( W_{s} \) and \( V_{s} \) invariant
		under rotations about the vertical axis and even across the equator \( E \). Define
		\be \label{circlesphere}
		K_{s}(z) = \frac{1}{2 \pi} \int_{E}\, \lvert z - y \rvert^{2 s - 2} \dd \sigma_{E}(y),
		\qquad H_{s} = K_{s}|_{E}, \qquad b = \frac{K_{s}}{H_{s}}.
		\ee
		Then \( b|_{E} = 1 \), and the Riesz kernel formula~\equ{sphereriesz} gives
		\be \label{circlesource}
		Pb \, =\, \kk \sigma_{E}, \qquad
		\kk \, =\, \frac{2^{2 s - 1} \Gamma(s)}{H_{s} \Gamma(1 - s)}.
		\ee
		Since \( \sigma_{E} \in H^{-s}(\Sph) \), we have \( b \in H^{s}(\Sph) \). Moreover,
		\( B_{a} = T(\tau b) \) for \( \tau = 2^{1 - s} H_{s} a \). We thus seek \( W \) and
		\( \tau > 0 \) satisfying
		\be \label{backgroundsphere}
		PW \, =\, \gamma F(W - \tau b), \qquad W|_{E} \, =\, \tau,
		\qquad F(u) = \lvert u \rvert^{p - 1} u.
		\ee
		Indeed, the first equation gives the equation for \( w \) by conformal covariance, and
		the second gives the zero trace of \( V = W - \tau b \).
		
		We look for \( W = 1 + \eta \) in~\equ{backgroundsphere}, with \( \eta \) axially
		symmetric and even in \( z_{3} \). Its trace \( \eta_{E} \) on \( E \) is constant. We
		satisfy the trace condition by setting
		\[
		\tau \, =\, 1 + \eta_{E}.
		\]
		Since \( P1 = \gamma \), the equation \( PW = \gamma F(W - \tau b) \)
		in~\equ{backgroundsphere} is equivalent to
		\be \label{backgroundfixed}
		\eta = \mathcal{A}_{s}(\eta)
		:= -p\, \gamma\, (1 + \eta_{E}) \LLL_{s}^{-1} b
		+ \gamma \LLL_{s}^{-1} R(\eta - \tau b),
		\ee
		where
		\[
		\LLL_{s} \, =\, P - p\, \gamma, \quad
		R(h) \, =\, F(1 + h) - 1 - ph
		\]
		We solve~\equ{backgroundfixed} by contraction. Consider the space
		\[
		X =
		\left\{
		\eta \in C^{0}(\Sph):
		\eta \circ Q_{\theta} = \eta\ \text{for every }\theta, \quad
		\eta(z_{1}, z_{2}, -z_{3}) = \eta(z_{1}, z_{2}, z_{3})
		\right\},
		\]
		equipped with the supremum norm, and let
		\[
		B_{r} \, =\, \{\eta \in X:\norm{\eta}_{\infty} \, \leq\, r\}, \quad r = 18\, \delta.
		\]
		We claim that
		\be \label{explicitT}
		\norm{(\LLL_{s} )^{-1} f}_{\infty} \, \leq\, 4 \norm{f}_{4}
		\ee
		for every \( f\in L^{4}(\Sph) \) whose projection onto the first spherical
		harmonics vanishes. In particular it applies to the axially symmetric, even
		functions used here. We also use
		\be \label{bsmall}
		0 \, <\, b \, \leq\, 1, \qquad \norm{b}_{L^{q}(\Sph)} \leq C_{q} (2 s - 1)
		\quad {\mbox {for}} \quad 1 \leq q < \infty,
		\ee
		and
		\be \label{uno}
		\norm{b}_{4} \leq 4\, (2 s - 1), \qquad \norm{b}_{8} \leq 5\, (2 s - 1), \qquad p\, \gamma\,
		\norm{\LLL_{s}^{-1} b}_{\infty} < 7\, (2 s - 1),
		\ee
		where the norms use \( \dd \omega = \dd A/(4 \pi) \). We defer the proofs of these
		estimates until after the construction.
		
		\medskip
		Assume~\equ{explicitT}, \equ{bsmall} and~\equ{uno} for the moment. For
		\( \eta \in B_{r} \) we have \( 1 - r \leq \tau \leq 1 + r \) and
		\( -2 r \leq 1 + \eta - \tau b \leq 1 + r \), since \( 0 < b \leq 1 \)
		(see~\equ{bsmall}). On this interval and on the segment joining \( 1 + \eta - \tau b \)
		to \( 1 \), the bounds for \( p \) in~\equ{gammabounds} give
		\( \lvert F'' (w) \rvert \leq p (p - 1)(1+r)^{p-2} < \frac{13}{2} \).
		Hence
		\[
		\lvert R(\eta - \tau b) \rvert \, \leq\, \frac{13}{4}\, \lvert \eta - \tau b \rvert^{2}.
		\]
		Using~\equ{uno}, we compute
		\[
		\norm{\eta - \tau b}_{8} \, \leq\, r + 5\, \delta(1 + r).
		\]
		Here and below we integrate with respect to \( d \omega \). Using \( \gamma \leq 1/2 \)
		in~\equ{backgroundfixed}, \equ{uno} and~\equ{explicitT}, we obtain
		\[
		\norm{\mathcal{A}_{s}(\eta)}_{\infty} \leq \norm{p\, \gamma\, (1 + \eta_{E}) \LLL_{s}^{-1} b}_{\infty}
		+ 4\, \gamma \norm{R(\eta - \tau b)}_{4}
		\leq 7\, \delta(1 + r)
		+ \frac{13}{2} \bigl[r + 5\, \delta(1 + r) \bigr]^{2}
		< 18\, \delta.
		\]
		For two functions \( \eta_{1} \), \( \eta_{2} \) in the ball,
		\[
		\lvert \eta_{1} - \tau_{1} b - \eta_{2} + \tau_{2} b \rvert
		\leq (1 + b)\, \norm{\eta_{1} - \eta_{2}}_{\infty}, \qquad
		\lvert \eta_{i} - \tau_{i} b \rvert \leq r + (1 + r)b,
		\]
		where \( \tau_{i} = 1 + (\eta_{i})_{E}. \) Since
		\( \lvert R'(h) \rvert \leq (13/2) \lvert h \rvert \) on the above segments, similar
		estimates give
		\[
		\begin{aligned}
			\norm{\mathcal{A}_{s}(\eta_{1}) - \mathcal{A}_{s}(\eta_{2})}_{\infty}
			&\leq
			\Bigl\{7\, \delta +
			13 \bigl[r(1 + 4\, \delta) + (1 + r)(4\, \delta + 25\, \delta^{2}) \bigr]\Bigr\} \norm{\eta_{1} - \eta_{2}}_{\infty}
			\\[-2pt]
			&\quad
			\leq \frac{9}{10}\, \norm{\eta_{1} - \eta_{2}}_{\infty}.
		\end{aligned}
		\]
		Here we used \( \norm{b^{2}}_{4} = \norm{b}_{8}^{2} \leq 25 \delta^{2} \). Once we
		substitute \( r = 18 \delta \), the bounds for
		\( \norm{\mathcal{A}_{s}(\eta)}_{\infty}/\delta \) and for the Lipschitz constant
		increase with \( \delta \). It therefore suffices to evaluate them at
		\( \delta = 3/1000 \).
		
		The fixed point \( \eta_{s} \) therefore gives a solution of \equ{backgroundsphere} with
		\[ 
		W_{s} \, =\, 1 + \eta_{s}, \qquad
		\tau_{s} \, =\, 1 + (\eta_{s})_{E}, \qquad V_{s} = W_{s} - \tau_{s} b.
		\]
		In particular, \( \norm{W_{s} - 1}_{\infty} \leq 18 \delta \), \( \tau_{s} > 0 \), and
		\( V_{s}|_{E} = 0 \). Both functions are continuous. Since \( PW_{s} \) is bounded and
		\( b \in H^{s}(\Sph) \), both also belong to \( H^{s}(\Sph) \). By~\equ{circlesource},
		$
		PV_{s} \, =\, \gamma F(V_{s}) - \kk \tau_{s} \sigma_{E}.
		$
		For positivity, note that
		$
		V_{s} \, =\, 1 - b + \eta_{s} - b(\eta_{s})_{E} \, \geq\, - 2 r.
		$
		We may test the equation against \( V_{s}^{-} \) since its trace on \( E \) vanishes.
		By~\equ{energycoercivity} and~\equ{negativepartform},
		\[
		\gamma \norm{V_{s}^{-}}_{L^{2}(\dd A)}^{2}
		\leq \langle PV_{s}^{-}, V_{s}^{-} \rangle
		\leq -\langle PV_{s}, V_{s}^{-} \rangle
		= \gamma \int_{\Sph} (V_{s}^{-})^{p + 1} \dd A
		\leq \gamma(2 r)^{p - 1}\, \norm{V_{s}^{-}}_{L^{2}(\dd A)}^{2}.
		\]
		Since \( 2 r \leq 27/250 < 1 \), this forces \( V_{s}^{-} = 0 \). On the other hand \( V_{s} \)
		cannot be identically zero, as \( \kk \tau_{s} > 0 \). Applying the strong maximum principle to
		the equation \( PV_{s} = \gamma V_{s}^{p} \) away from \( E \), we find that \( V_{s} > 0 \) on
		\( \Sph \setminus E \).
		
		Finally, set
		\[
		a_{s} = \frac{\tau_{s}}{2^{1 - s} H_{s}}, \qquad
		w_{s} = TW_{s} = U + T \eta_{s}, \qquad v_{s} = TV_{s} = w_{s} - B_{a_{s}}.
		\]
		By the energy isometry, \( w_{s}, v_{s} \in \dot{H}^{s}(\R^{2}) \). Under \( T \) the two
		symmetries on the sphere become radial symmetry and Kelvin invariance. Since \( U > 0 \), the
		function \( v_{s} \) vanishes on \( \Gamma \) and is positive away from \( \Gamma \). We also
		have \( w_{s} > 0 \) because \( W_{s} = V_{s} + \tau_{s} b > 0 \). By conformal covariance, \( (-\Delta)^{s} w_{s} = \gamma v_{s}^{p} \). On \( \Gamma \) we have \( U = 1 \), and the
		restriction of \( \Pi \) preserves arclength. Thus the coefficient of the circle source
		in~\equ{limitequation} is
		\[
		\kk \tau_{s}
		\, =\, \frac{2^{s} \Gamma(s)}{\Gamma(1 - s)}\, a_{s}
		\]
		in the plane. This proves~\equ{limitequation}, and Lemma~\ref{brokenweakequivalence}
		gives the disk and energy formulations.
		
		As \( s \downarrow 1/2 \), the fixed point bound gives
		\( \lvert \tau_{s} - 1 \rvert \leq 18 \delta \). Using~\equ{hm} in the definition of
		\( a_{s} \), we conclude that
		\[
		a_{s} = \frac{\pi}{\sqrt2}\, \delta \bigl(1 + O(\delta) \bigr),
		\qquad
		\left\|\frac{w_{s}}{U} - 1 \right\|_{\infty}
		= \norm{\eta_{s}}_{\infty} \leq 18\, \delta.
		\]
		This proves~\equ{massleading}.
		
		\medskip
		\noindent
		\emph{Proof of~\equ{explicitT}.} Write
		\( f = \overline{f} + \sum_{\ell \geq 2} f_{\ell} \), where
		\( \overline{f} = \int_{\Sph} f \dd \omega \) and \( f_{\ell} \) is the projection onto
		the spherical harmonics of degree \( \ell \). By assumption the projection of \( f \) onto
		the first harmonics vanishes. For the constant part we have
		\[
		P^{-1} \bar{f} = \gamma^{-1} \bar{f}, \quad \LLL_{s}^{-1} \bar{f} = (\gamma - p \gamma)^{-1} \bar{f},
		\quad \text{where} \quad \LLL_{s} = P - p\, \gamma.
		\]
		Separating this part in the resolvent identity gives
		\[
		\LLL_{s}^{-1} f = (P^{-1} f - d_{0} \overline{f}) + p\, \gamma P^{-1} \left( (P - p\, \gamma)^{-1} (f
		- \bar{f}) \right), \quad d_{0} = \frac{p}{\gamma(p - 1)}.
		\]
		We use~\equ{sphereriesz} to write
		\begin{align*}
			P_{s}^{-1} f(z) - d_{0} \bar{f} = \frac{1}{4 \pi} \int_{\Sph} \left( \frac{\hat{c}_{s}}{\lvert z
				- y \rvert^{2 - 2 s}} -d_{0} \right) f(y) \dd A(y),
			\qquad \hat{c}_{s} = \frac{\Gamma(1 - s)}{2^{2 s - 2} \Gamma(s)}.
		\end{align*}
		H\"older's inequality with respect to \( \dd\omega = \dd A/(4\pi) \) gives
		\[
		\norm{P_{s}^{-1} f - d_{0} \bar{f}}_{\infty} \leq N_{s}\norm{f}_{4},
		\qquad
		N_{s} := \norm{\frac{\hat{c}_{s}}{\lvert z - \cdot \rvert^{2 - 2 s}} - d_{0}}_{4/3}.
		\]
		By rotation invariance \( N_{s} \) is independent of \( z \).
		Since \( d_{0} = \frac{(1 + s)\Gamma(1 - s)}{2s^{2}\Gamma(s)} \),
		\[
		N_{s} =
		\frac{\Gamma(1 - s)}{\Gamma(s)}
		\, \norm{\frac{2^{2 - 2 s}}{\lvert z - \cdot \rvert^{2 - 2 s}} - \frac{1 + s}{2 s^{2}}}_{4/3}.
		\]
		In the variable \( r = \lvert z - y \rvert \) the image of the measure \( \dd\omega(y) \) is \( r\dd r/2 \) on \( [0,2] \). Making the further change of variable \( t = 2/r \), we obtain
		\[
		\frac{1}{2} \int_{0}^{2} \left|2^{2 - 2 s} r^{2 s - 2} - \frac{1 + s}{2 s^{2}}\right|^{4/3} r\dd r
		= 2 \int_{1}^{\infty} \left|t^{2 - 2 s} - \frac{1 + s}{2 s^{2}}\right|^{4/3} t^{-3}\dd t.
		\]
		Thus
		\[
		N_{s} = \frac{\Gamma(1 - s)}{\Gamma(s)}
		\left(2 \int_{1}^{\infty} \left|t^{2 - 2 s} - \frac{1 + s}{2 s^{2}}\right|^{4/3}
		t^{-3}\dd t \right)^{3/4}.
		\]
		At \( s = 1/2 \) the integral splits at \( t = 3 \), and we obtain
		\begin{align*}
			\int_{1}^{\infty} |t - 3|^{4/3} t^{-3}\dd t
			&= \int_{1}^{3}(3-t)^{4/3}t^{-3}\dd t + \int_{3}^{\infty}(t-3)^{4/3}t^{-3}\dd t\\
			&= \frac{1}{3^{2/3}}\left[
			\int_{0}^{2}\frac{u^{4/3}}{(1 + u)^{1/3}}\dd u
			+ B\left(\frac{2}{3},\frac{7}{3}\right)\right].
		\end{align*}
		Indeed, putting \( u = 3/t - 1 \) in the first integral we get
		\[
		\int_{1}^{3}(3-t)^{4/3}t^{-3}\dd t
		= 3^{-2/3}\int_{0}^{2}\frac{u^{4/3}}{(1 + u)^{1/3}}\dd u,
		\]
		while \( x = 1 - 3/t \) in the second gives
		\[
		\int_{3}^{\infty}(t-3)^{4/3} t^{-3}\dd t
		= 3^{-2/3}\int_{0}^{1}x^{4/3}(1-x)^{-1/3}\dd x
		= 3^{-2/3} B\left(\frac{2}{3},\frac{7}{3}\right).
		\]
		We also have
		\[
		\begin{aligned}
			\int_{0}^{2} \frac{u^{4/3}}{(1 + u)^{1/3}} \dd u
			&=
			\int_{0}^{2} u
			\left(\frac{u}{1 + u} \right)^{1/3} \dd u \leq
			2^{-1/3} \int_{0}^{1} u \dd u +
			\left(\frac{2}{3} \right)^{1/3} \int_{1}^{2} u \dd u\\
			&=
			\frac{1}{2^{4/3}} + \frac{3}{2} \left(\frac{2}{3} \right)^{1/3}.
		\end{aligned}
		\]
		Using the identity
		\[
		B \left(\frac{2}{3}, \frac{7}{3} \right)
		=
		\frac{\Gamma(2/3) \Gamma(7/3)}{\Gamma(3)}
		=
		\frac{4 \pi}{9 \sqrt3}
		\]
		we conclude
		\[
		\begin{aligned}
			N_{1/2}
			&\leq
			\left[
			\frac{2}{3^{2/3}}
			\left(
			\frac{4 \pi}{9 \sqrt3} + \frac{1}{2^{4/3}} + \frac{3}{2} \left(\frac{2}{3} \right)^{1/3}
			\right)
			\right]^{3/4} < \frac{97}{50}.
		\end{aligned}
		\]
		For \( t \geq 1 \) we have
		\[
		0 \, \leq\, t - t^{2 - 2 s}
		\, =\, t(1 - e^{-(2 s - 1)\, \log t})
		\leq (2 s - 1) t \log t
		\]
		and
		\[
		\begin{aligned}
			2 \int_{1}^{\infty}
			t^{-5/3}( \log t)^{4/3} \dd t =
			2 \int_{0}^{\infty}
			e^{-2 x/3} x^{4/3} \dd x =
			2 \left(\frac{3}{2} \right)^{7/3}
			\Gamma \left(\frac{7}{3} \right).
		\end{aligned}
		\]
		Since \( \Gamma(7/3) < 2 \), it follows that
		\[
		\left(2\int_{1}^{\infty} \lvert t^{2-2s} - t \rvert^{4/3}
		t^{-3}\dd t\right)^{3/4} \leq 6\delta.
		\]
		We have, by~\equ{range} and~\equ{gammabounds},
		\[
		\frac{\Gamma(1-s)}{\Gamma(s)} = \frac{s}{\gamma} < \frac{1011}{1000},
		\qquad 3 - \frac{1+s}{2s^{2}} = \frac{3s+1}{2s^{2}}\,\delta \leq 5\delta.
		\]
		Since \( 2\int_{1}^{\infty}t^{-3}\dd t = 1 \), Minkowski's inequality gives
		\[
		\begin{aligned}
			N_{s} &\leq \frac{\Gamma(1-s)}{\Gamma(s)}
			\left[N_{1/2}
			+ \left(2\int_{1}^{\infty} |t^{2-2s}-t|^{4/3}t^{-3}\dd t\right)^{3/4}
			+ \left|3-\frac{1+s}{2s^{2}}\right|\right]\\
			&\leq \frac{1011}{1000}\left(\frac{97}{50}+11\delta\right)<2.
		\end{aligned}
		\]
		This proves
		\be \label{tre}
		\norm{P_{s}^{-1} f - d_{0} \overline{f}}_{\infty}
		\, \leq\, 2 \norm{f}_{4}.
		\ee
		
		\medskip
		The second term in the resolvent identity involves only harmonics of degree
		\( l \geq 2 \), on which \( P^{-1}(P - p\gamma)^{-1} \) has multiplier
		\( [\nu_{l}(\nu_{l} - p\gamma)]^{-1} \).
		The sum of the squares of the elements of a real orthonormal basis of the harmonics
		of degree \( l \) is constant by rotation invariance. Its integral with respect to
		\( \dd\omega \) is \( 2l+1 \), hence so is its value at each point.
		The Cauchy--Schwarz inequality gives
		\be \label{due}
		\norm{P^{-1}(P - p\gamma)^{-1}(f - \bar{f})}_{\infty}
		\leq D\norm{f}_{2},\qquad
		D^{2} = \sum_{l \geq 2}\frac{2l + 1}{\nu_{l}^{2}(\nu_{l} - p\gamma)^{2}}.
		\ee
		By~\equ{spectrum}, \( \nu_{l+1} - \nu_{l} = 2s\nu_{l}/(l+1-s) \).
		Starting with \( \nu_{1} = p\gamma > 3/2 \), we obtain by induction
		\( \nu_{l} \geq l+1/2 \) and \( \nu_{l}-\nu_{1} \geq l-1 \) for \( l\geq 1 \).
		Thus the term with \( l=2 \) is at most \( 4/5 \), and for \( l\geq 3 \)
		\[
		\frac{2l+1}{\nu_{l}^{2}(\nu_{l}-p\gamma)^{2}}
		\leq \frac{2}{(l+1/2)(l-1)^{2}} \leq \frac{21}{4l^{3}}.
		\]
		Since \( \sum_{l\geq 3}l^{-3}\leq 5/54 \), we get
		\( D^{2}\leq 4/5+35/72 < (23/20)^{2} \).
		Finally, by~\equ{tre}, \equ{due} and~\equ{gammabounds},
		\[
		\norm{\LLL_{s}^{-1}f}_{\infty}
		\leq 2\norm{f}_{4}+p\gamma D\norm{f}_{2}
		\leq \left(2+\frac{151}{100}\,\frac{23}{20}\right)\norm{f}_{4}
		\leq 4\norm{f}_{4},
		\]
		which proves~\equ{explicitT}.
		
		\medskip
		\noindent
		{\it Proof of~\equ{bsmall}.} For \( z = (z_{1}, z_{2}, z_{3}) \in \Sph \), the function
		\( K_{s}(z) \) defined in \equ{circlesphere} depends only on \( z_{3}^{2} \). Indeed,
		\be \label{potentialintegral}
		K_{s}(z) = \frac{1}{2 \pi} \int_{0}^{2 \pi}
		[2(1 - \rho \cos \theta)]^{s - 1} \dd \theta, \quad \rho = \sqrt{z_{1}^{2} + z_{2}^{2}} = \sqrt{1
			- z_{3}^{2}}.
		\ee
		We first compute \( H_{s} = K_{s}|_{E} \). We claim that
		\be \label{hm}
		H_{s} \, =\, \frac{2^{2 s - 2} \Gamma(s - \tfrac{1}{2})}{\sqrt{\pi}\, \Gamma(s)}.
		\ee
		Indeed by rotational symmetry, \( K_{s} \) is constant on \( E \), so we compute its
		value at \( z = (1, 0, 0) \) and get
		\begin{align*}
			H_{s} &= \frac{1}{2 \pi} \int_{0}^{2 \pi}
			[2(1 - \cos \theta)]^{s - 1} \dd \theta = \frac{2^{2 s - 2}}{2 \pi}
			\int_{0}^{2 \pi}\, \sin^{2 s - 2}(\theta/2) \dd \theta = \frac{2^{2 s - 2}}{\pi}
			\int_{0}^{\pi}\, \sin^{2 s - 2} t \dd t,
		\end{align*}
		where we used \( 2(1 - \cos \theta) = 4 \sin^{2} (\frac{\theta}{2}) \). For
		\( s > \tfrac{1}{2} \), the beta integral yields
		\[
		\int_{0}^{\pi}\, \sin^{2 s - 2} t \dd t
		= B\!\left(s - \tfrac{1}{2}, \tfrac{1}{2} \right)
		= \frac{\Gamma(s - \tfrac{1}{2}) \Gamma(\tfrac{1}{2})}{\Gamma(s)}
		= \frac{\sqrt{\pi}\, \Gamma(s - \tfrac{1}{2})}{\Gamma(s)}.
		\]
		This proves~\equ{hm}. The following bounds will be used for \( H_{s} \),
		\be \label{quattro}
		\begin{aligned}
			H_{s} &\geq 1/(\pi (2 s - 1)) \quad \forall s > \frac{1}{2}; \quad \\\pi(2 s - 1)H_{s}
			&= 1 + 4( \log 2) \left(s - \tfrac{1}{2} \right) + O\!\left(\left(s - \tfrac{1}{2} \right)^{2} \right)
			\qquad \text{as }s \downarrow \tfrac{1}{2}.
		\end{aligned}
		\ee
		The first inequality uses~\equ{hm} and
		\( \left(s - \tfrac{1}{2} \right) \Gamma\!\left(s - \tfrac{1}{2} \right)
		= \Gamma\!\left(s + \tfrac{1}{2} \right), \)
		to obtain
		\[
		\pi(2 s - 1)H_{s}
		= 2^{2 s - 1} \sqrt{\pi}\,
		\frac{\Gamma(s + \tfrac{1}{2})}{\Gamma(s)}
		= \frac{2^{2 s - 1} \pi}{B(s, \tfrac{1}{2})}.
		\]
		For \( s > \tfrac{1}{2} \) and \( 0 < t < 1 \), we have \( t^{s - 1} < t^{-1/2} \).
		Therefore,
		\[
		B\!\left(s, \tfrac{1}{2} \right)
		= \int_{0}^{1} t^{s - 1}(1 - t)^{-1/2} \dd t
		<
		\int_{0}^{1} \frac{dt}{\sqrt{t(1 - t)}}
		= \pi,
		\]
		which proves the first formula in~\equ{quattro}. For the second formula in~\equ{quattro}, we
		set \( \ve = s - \frac{1}{2} > 0 \) so that
		\( \pi(2 s - 1)H_{s}
		= 2^{2 \ve} \sqrt{\pi}\,
		\frac{\Gamma(1 + \ve)}{\Gamma(\tfrac{1}{2} + \ve)}. \)
		Let \( \psi = \Gamma'/\Gamma \). Since
		\[
		\psi(1) - \psi(\tfrac{1}{2}) \, =\, 2 \log 2,
		\qquad
		\psi'(1) - \psi'(\tfrac{1}{2}) \, =\, -\frac{\pi^{2}}{3},
		\]
		Taylor expansion gives
		\[
		\log \frac{\Gamma(1 + \ve)}{\Gamma(\tfrac{1}{2} + \ve)}
		= -\frac{1}{2}\, \log \pi
		+ 2( \log 2) \ve
		-\frac{\pi^{2}}{6} \ve^{2}
		+ O(\ve^{3}).
		\]
		Taking the exponential, we obtain
		\[
		\frac{\Gamma(1 + \ve)}{\Gamma(\tfrac{1}{2} + \ve)}
		= \frac{1}{\sqrt{\pi}}
		\left[
		1 + 2( \log 2) \ve
		+ \left(2( \log 2)^{2} - \frac{\pi^{2}}{6} \right) \ve^{2}
		+ O(\ve^{3})
		\right].
		\]
		Combining this with
		\[
		2^{2 \ve}
		\, =\, 1 + 2( \log 2) \ve
		+ 2( \log 2)^{2} \ve^{2}
		+ O(\ve^{3}),
		\]
		we obtain the expansion in~\equ{quattro}.
		
		\medskip
		\noindent
		Returning to~\equ{potentialintegral}, we expand \( (1 - \rho \cos \theta)^{s - 1} \) in
		powers of \( \rho \) and integrate in \( \theta \). Only even powers of \( \rho \)
		remain, all with positive coefficients. Hence \( K_{s}(z) \leq H_{s} \) and
		\( 0 < b \leq 1 \). Near \( z_{3} = \theta = 0 \) the squared distance
		in~\equ{potentialintegral} is comparable to \( z_{3}^{2} + \theta^{2} \), so
		\[
		K_{s}(z) \, \leq\, C \bigl(1 + \log (1/ \lvert z_{3} \rvert) \bigr), \qquad 0 \, <\, \lvert z_{3} \rvert \leq 1,
		\]
		uniformly for \( s \) near \( 1/2 \). Since \( 1 + \log (1/ \lvert z_{3} \rvert) \)
		belongs to \( L^{q}(-1, 1) \) for every finite \( q \), we obtain
		\[
		\norm{b}_{L^{q}(\Sph)} \, \leq\, C_{q} (2 s - 1)
		\quad {\mbox {for}} \quad 1 \, \leq\, q < \infty.
		\]
		This proves~\equ{bsmall}.
		
		\medskip
		\noindent
		{\it Proof of~\equ{uno}.} For the first two estimates in~\equ{uno} we need a more precise
		bound on \( K_{s} \). At \( s = 1/2 \) the potential is infinite on the equator. Away
		from it we have
		\be \label{A1majorant}
		K_{1/2}(t) \, \leq\, \frac{1}{\sqrt2} + \frac{1}{\pi}\, \log \frac{1}{t},
		\qquad 0 \, <\, t \leq 1.
		\ee
		To obtain the constant, expand~\equ{potentialintegral} using the Gauss hypergeometric
		function \( {}_{2} F_{1} \), \cite{GrRy} Section 9.10 (or NIST Digital Library of
		Mathematical Functions, formulas 15.6.1 and 15.8.13). This gives
		\(
		K_{1/2}(t) \, =\, \frac{1}{\sqrt2}
		{}_{2} F_{1}(1/4, 3/4;1;1 - t^{2}).
		\)
		Differentiation and Euler's transformation give
		\[
		-tK_{1/2}'(t) \, =\, \frac{3}{8 \sqrt2}{}_{2} F_{1}(1/4, 3/4;2;1 - t^{2})
		\, \leq\, \frac{1}{\pi}.
		\]
		The coefficients are positive, and the value at argument one is \( 16/(3 \pi \sqrt2) \)
		by the beta integral. Integrating the bound for \( K_{1/2}' \) from \( t \) to \( 1 \)
		gives~\equ{A1majorant}. By comparison of the kernels,
		\( K_{s} \leq 2^{\delta} K_{1/2} \) for \( s > \frac{1}{2} \).
		Since \( 2^{\delta} < 401/400 \) and
		\( \pi/\sqrt2 < 9/4 \),
		\[
		b(t) = \frac{K_{s}}{H_{s}} (t) \leq \frac{401}{400} (2 s - 1)
		\left(\frac{9}{4} + \log \frac{1}{\lvert t \rvert} \right).
		\]
		Then we get
		\begin{align*}
			\norm{b}_{4}^{4} \leq \left( \frac{401}{400} (2 s - 1) \right)^{4} \int_{0}^{1} \left(\frac{9}{4} +
			\log \frac{1}{\lvert t \rvert} \right)^{4} \dd t \leq \left( \frac{401}{400} (2 s - 1) \right)^{4}
			\frac{53745}{256}
		\end{align*}
		and
		\begin{align*}
			\norm{b}_{8}^{8} \leq \left( \frac{401}{400} (2 s - 1) \right)^{8} \int_{0}^{1} \left(\frac{9}{4} +
			\log \frac{1}{\lvert t \rvert} \right)^{8} \dd t \leq \left( \frac{401}{400} (2 s - 1) \right)^{8}
			\frac{25056712161}{65536}.
		\end{align*}
		These are the first two estimates in~\equ{uno}.
		
		\medskip
		\noindent
		We next prove
		\be \label{explicitresponse}
		p\, \gamma\, \norm{(\LLL_{s} )^{-1} b}_{\infty} \, <\, 7\, \delta.
		\ee
		If we use~\equ{explicitT} for \( b \) together with the first estimate in~\equ{uno}, the
		constant we obtain in \equ{explicitresponse} is too large. We compute instead the Legendre
		expansion of \( u = (\LLL_{s})^{-1} b \).
		
		We use the Legendre polynomials \( P_{l} \) of degree \( l \) normalized by \( P_{l}(1) = 1 \).
		They form an orthogonal basis of \( L^{2}(-1, 1) \) with \( \int_{-1}^{1} P_{l}(t)P_{m}(t) \dd t
		= \frac{2}{2 l + 1} \delta_{lm}. \) The coefficient of degree \( l \) in the expansion of \( f \) is
		\[
		f_{l} \, =\, \frac{2 l + 1}{2} \int_{-1}^{1} f(t)P_{l}(t) \dd t.
		\]
		In this basis the action of \( P \) is diagonal,
		\[
		P[P_{l}] \, =\, \nu_{l} P_{l},
		\qquad
		\nu_{l} \, =\, \frac{\Gamma(l + 1 + s)}{\Gamma(l + 1 - s)}.
		\]
		Writing \( b = \sum_{l \geq 0} b_{l} P_{l} \) in \( Pb = \kk \sigma_{E} \), we obtain
		$\nu_{l} b_{l} \, =\, \frac{\kk}{2}(2 l + 1)P_{l}(0).
		$
		Indeed, the arclength measure \( \sigma_{E} \) in the reduced equation is represented by \( \delta_{0} \), with expansion
		\[
		\delta_{0}(t)
		\, =\, \frac{1}{2} \sum_{l \geq 0} (2 l + 1)P_{l}(0)P_{l}(t).
		\]
		Consequently,
		$b(t) \, =\, \frac{\kk}{2} \sum_{l \geq 0}
		\frac{2 l + 1}{\nu_{l}} P_{l}(0)P_{l}(t).$
		The function \( u \) solves
		$
		\LLL_{s} u \, =\, b
		$
		in the class of axially symmetric functions even in \( t = z_{3} \). Since
		\( \LLL_{s} [P_{l}] = (\nu_{l} - p \gamma )P_{l}, \) its coefficients satisfy
		\[
		u_{l} = \frac{b_{l}}{\nu_{l} - (p\gamma)}
		= \frac{\kk}{2}
		\frac{(2 l + 1)P_{l}(0)}{\nu_{l}(\nu_{l} - p \gamma)} \quad {\mbox {when}} \quad \nu_{l} \neq p \gamma
		\]
		Using the parity identity
		$P_{l}(-t) \, =\, (-1)^{l} P_{l}(t)$ 
		we see that \( P_{l}(0) = 0 \) for every odd \( l \). Hence
		\[
		b(t) = \frac{\kk}{2} \sum_{j \geq 0}
		\frac{4 j + 1}{\nu_{2 j}} P_{2 j}(0)P_{2 j}(t),
		\qquad
		u(t) = \frac{\kk}{2} \sum_{j \geq 0}
		\frac{4 j + 1}{\nu_{2 j}(\nu_{2 j} - (p\gamma))}
		P_{2 j}(0)P_{2 j}(t).
		\]
		Define
		\[
		d_{l} := \frac{1}{\nu_{l}(\nu_{l} - (p\gamma))}, \qquad l \geq 2,
		\qquad
		J(t) := \sum_{j \geq 1} (4 j + 1)d_{2 j} P_{2 j}(t).
		\]
		Since \( \lvert P_{l}(t) \rvert \leq 1 \) for \( t \in [-1, 1] \) and
		\( (4 j + 1)d_{2 j} = O_{s}(j^{1 - 4 s}), \) the series defining \( J \) converges
		absolutely and uniformly on \( [-1, 1] \) whenever \( s > \tfrac{1}{2} \). Using
		$\frac{1}{2 \pi} \int_{0}^{2 \pi} P_{2 j}(\sqrt{1 - t^{2}}\, \cos \theta) \dd \theta
		\, =\, P_{2 j}(0)P_{2 j}(t)
		$, 
		an integration term by term gives
		\begin{align*}
			\frac{\kk}{4 \pi} \int_{0}^{2 \pi} J( \sqrt{1 - t^{2}}\, \cos \theta) \dd \theta
			&= \frac{\kk}{2} \sum_{j \geq 1} (4 j + 1)d_{2 j}
			\frac{1}{2 \pi} \int_{0}^{2 \pi} P_{2 j}( \sqrt{1 - t^{2}}\, \cos \theta) \dd \theta\\
			&= \frac{\kk}{2} \sum_{j \geq 1} (4 j + 1)d_{2 j}
			P_{2 j}(0)P_{2 j}(t).
		\end{align*}
		Thus we get
		\[
		u(t) = -A + \frac{\kk}{4 \pi} \int_{0}^{2 \pi}
		J\!\left(\sqrt{1 - t^{2}}\, \cos \theta \right) \dd \theta, \quad A := \frac{\kk}{2\, \gamma^{2}(p - 1)}
		\]
		We claim that \( J \) is increasing on \( [0, 1] \). Taking \( a = l + 1 - s \) and
		\( b = 2 s \) in the beta integral
		\[
		B(a, b)
		= \int_{0}^{1} r^{a - 1}(1 - r)^{b - 1} \dd r
		= \frac{\Gamma(a) \Gamma(b)}{\Gamma(a + b)},
		\qquad a, b > 0.
		\]
		and using~\equ{spectrum} we obtain
		\[
		\la_{l} := \nu_{l}^{-1}
		=
		\int_{0}^{1} r^{l}w_{s}(r) \dd r, \quad w_{s}(r) := \frac{r^{-s}(1 - r)^{2 s - 1}}{\Gamma(2 s)}
		\]
		Since \( p\, \gamma\, \la_{l} < 1 \) for \( l \geq 2 \), we can write
		\[
		d_{l} = \frac{1}{\nu_{l}(\nu_{l} - (p\gamma))}
		= \frac{\la_{l}^{2}}{1 - (p\gamma) \la_{l}}
		= \sum_{n \geq 0} (p\gamma)^{n} \la_{l}^{n + 2}.
		\]
		The Legendre generating function
		\[
		G(r, t) := \frac{1}{\sqrt{1 - 2 rt + r^{2}}}
		\, =\, \sum_{l \geq 0} r^{l} P_{l}(t)
		\]
		gives
		\[
		K_{r}(t) := \frac{1 - r^{2}}{(1 - 2 rt + r^{2})^{3/2}}
		\, =\, \sum_{l \geq 0} (2 l + 1)r^{l} P_{l}(t).
		\]
		We get
		\[
		K_{r}^{\mathrm{ev}}(t) - 1
		= \sum_{j \geq 1} (4 j + 1)r^{2 j} P_{2 j}(t) {\mbox {with}} \quad K_{r}^{\mathrm{ev}}(t)
		:= \frac{K_{r}(t) + K_{r}(-t)}{2}.
		\]
		For \( R = r_{1} \cdots r_{n + 2} \), the moment formula gives
		\[
		\la_{2 j}^{n + 2}
		= \int_{(0, 1)^{n + 2}} R^{2 j}
		\prod_{q = 1}^{n + 2} w_{s}(r_{q})\, dr_{1} \cdots dr_{n + 2}. \quad
		\]
		Substituting into the series for \( J \), we obtain
		\[
		J(t) = \sum_{n \geq 0} (p\gamma)^{n}
		\int_{(0, 1)^{n + 2}}
		\bigl[K_{R}^{\mathrm{ev}}(t) - 1 \bigr]
		\prod_{q = 1}^{n + 2} w_{s}(r_{q})\, dr_{1} \cdots dr_{n + 2}.
		\]
		
		For \( 0 < R < 1 \) and \( 0 < t < 1 \), direct differentiation gives
		\[
		\frac{d}{dt} K_{R}^{\mathrm{ev}}(t)
		= \frac{3 R(1 - R^{2})}{2}
		\left[
		(1 - 2 Rt + R^{2})^{-5/2}
		-(1 + 2 Rt + R^{2})^{-5/2}
		\right] > 0.
		\]
		Thus \( K_{R}^{\mathrm{ev}} \) is even and strictly increasing on \( [0, 1] \). Every
		weight in the integral representation of \( J \) is positive. Comparing the integrands at
		two points \( 0 \leq t_{1} < t_{2} \leq 1 \) therefore gives
		$J(t_{2}) \, >\, J(t_{1}).$
		
		Consequently, \( J \) is increasing in \( [0, 1] \). It is also even in \( [-1, 1] \).
		Since \( J \) increases with the absolute value of its argument, \( u \) increases as
		\( \lvert t \rvert \) decreases from \( 1 \) to \( 0 \). In particular,
		\be \label{responsemonotonicity}
		u(1) \, =\, u(-1) \, \leq\, u(t) \leq u(0).
		\ee
		On the other hand, we have
		\[
		u(0) \leq -A + \kk \sum_{j \geq 1} \frac{C_{j}^{2}}{2 j - 1}, \quad C_{j} := \lvert P_{2 j}(0) \rvert
		= 4^{-j} \binom{2 j}{j}.
		\]
		Since \( C_{j} \leq \tfrac{1}{2} \) for \( j \geq 1 \) and
		\( \sum_{j \geq 1} \frac{C_{j}}{2 j - 1} = 1 \), it follows that
		\[
		u(0) \, \leq\, -A + \frac{\kk}{2}
		\, =\, \frac{\kk}{2}
		\left(1 - \frac{1}{\gamma^{2}(p - 1)} \right) < 0.
		\]
		Together with~\equ{responsemonotonicity}, this proves
		\be \label{responsepolenorm}
		u(t) \, <\, 0, \qquad \norm{u}_{\infty} \, =\, -u(1).
		\ee
		
		\medskip
		\noindent
		Since \( P_{2 j}(1) = 1 \) and \( P_{2 j}(0) = (-1)^{j} C_{j} \),
		\[
		u(1) = -A + \frac{\kk}{2} \sum_{j \geq 1} (-1)^{j} a_{j},
		\qquad
		a_{j} := \frac{(4 j + 1)C_{j}}{\nu_{2 j}(\nu_{2 j} - p\gamma)}.
		\]
		The formula for the eigenvalues gives
		\[
		\frac{\nu_{2 j}}{\nu_{2 j + 2}}
		\leq \frac{4 j + 1}{4 j + 5},
		\qquad
		\frac{\nu_{2 j} - p\, \gamma}{\nu_{2 j + 2} - p\, \gamma}
		< \frac{\nu_{2 j}}{\nu_{2 j + 2}}.
		\]
		Hence
		\[
		\frac{a_{j + 1}}{a_{j}}
		\, \leq\, \frac{C_{j + 1}}{C_{j}} \frac{4 j + 1}{4 j + 5} \, <\, 1.
		\]
		Moreover, \( a_{j} \to 0 \), so the alternating-series estimate yields
		\[
		\sum_{j \geq 1} (-1)^{j} a_{j} \, \geq\, - a_{1} + a_{2} - a_{3}.
		\]
		Using
		\[
		a_{1} \, \leq\, 1, \qquad a_{3} \, \leq\, \frac{1}{8}, \qquad
		a_{2} \geq \frac{675}{2852},
		\]
		we obtain from~\equ{responsepolenorm}
		\[
		\norm{u}_{\infty}
		\, \leq\, A + \frac{\kk}{2}
		\left(1 - \frac{675}{2852} + \frac{1}{8} \right).
		\]
		Here the lower bound for \( a_{2} \) follows from
		\[
		\nu_{4} \leq \frac{1}{2} \prod_{r = 1}^{4}
		\frac{r + 1003/2000}{r - 1003/2000} < \frac{23}{5},
		\qquad p \gamma \geq \frac{3}{2},
		\]
		because
		\[
		a_{2} \, =\, \frac{27/8}{\nu_{4}(\nu_{4} - p\, \gamma )}
		\, \geq\, \frac{27/8}{(23/5)(23/5 - 3/2)}
		= \frac{675}{2852}.
		\]
		Since \( p - 1 \geq 2 \), we conclude that
		\[
		\norm{u}_{\infty}
		\leq \kk \left[
		\frac{1}{4\, \gamma^{2}}
		+ \frac{1}{2} \left(1 - \frac{675}{2852} + \frac{1}{8} \right)
		\right].
		\]
		Thus~\equ{circlesource} and~\equ{quattro} give
		\[
		\kk
		\, \leq\, \frac{401}{400} \pi (2 s - 1).
		\]
		Combining this with~\equ{gammabounds}, \( p \gamma \leq 151/100 \), and
		\( \pi < 22/7 \), we obtain
		\[
		p \gamma \norm{u}_{\infty}
		\leq
		\frac{151}{100} \frac{401}{400} \frac{22}{7}
		\left[
		\frac{160000}{157609}
		+ \frac{1}{2} \left(1 - \frac{675}{2852} + \frac{1}{8} \right)
		\right]\delta
		< 7\, \delta.
		\]
		This proves~\equ{explicitresponse}.
	\end{proof}
	
	\medskip
	We compute next the leading term of \( v_{s} \) at \( \Gamma \). The cusp described
	in~\equ{cuspintro} satisfies
	\be \label{cusp}
	\lim_{\lvert x \rvert \to 1}
	\frac{v_{s}(x)}{\bigl\lvert \lvert x \rvert - 1 \bigr\rvert^{2 s - 1}} = - 2^{1 - s}\, a_{s}\,
	\frac{\Gamma(((2 - 2 s) - 1)/2)}{2 \sqrt \pi\, \Gamma(1 - s)} > 0.
	\ee
	
	\begin{proof}[Proof of~\equ{cusp}]
		In~\equ{potentialintegral} let \( t = z_{3} \) tend to zero, so that \( \rho \)
		approaches \( 1 \). We claim that
		\be \label{expKs}
		K_{s}(t) = H_{s} - L_{s}\, \lvert t \rvert^{\delta} + o( \lvert t \rvert^{\delta}), \qquad
		L_{s} = \frac{1}{\pi} \int_{0}^{\infty} \bigl[r^{2 s - 2} - (1 + r^{2})^{s - 1} \bigr]\dd r,
		\ee
		where \( H_{s} \) is defined in~\equ{hm}, and \( \delta := 2 s - 1 \).
		
		We write
		\[
		K_{s}(t) = \frac{1}{2 \pi} \int_{0}^{2 \pi} \Bigl[2 \bigl(1 - \sqrt{1
			- t^{2}}\, \cos \theta \bigr) \Bigr]^{s - 1} \dd \theta
		\]
		and
		\[
		A(t, \theta) := 2 \bigl(1 - \sqrt{1 - t^{2}}\, \cos \theta \bigr), \qquad A(0, \theta)
		\, =\, 4 \sin^{2}(\theta/2).
		\]
		On a small arc \( \lvert \theta \rvert \leq \theta_{0} < \pi \) we have
		\[
		A(t, \theta) = t^{2} + \theta^{2} + R(t, \theta), \qquad
		\lvert R(t, \theta) \rvert \leq C \bigl(t^{4} + t^{2} \theta^{2} + \theta^{4} \bigr),
		\]
		as a consequence of Taylor expansion of \( \sqrt{1 - t^{2}} \) and \( \cos \theta \) at zero. With \( \theta = \lvert t \rvert r \) we find, for both signs of \( t \),
		\[
		A(t, \lvert t \rvert r) = t^{2}(1 + r^{2}) + O \bigl(t^{4}(1 + r^{4}) \bigr)
		= \lvert t \rvert^{2} \bigl[(1 + r^{2}) + \tilde{R}(t, r) \bigr],
		\]
		where \( \lvert \tilde{R}(t, r) \rvert \leq C \lvert t \rvert^{2}(1 + r^{2} + r^{4}) \). For \( 0 < r \leq \theta_{0}/\lvert t\rvert \) let
		\[
		\Phi_{t}(r) := \lvert t \rvert^{-2(s - 1)} \Bigl[A(t, \lvert t \rvert r)^{s - 1} - A(0,
		\lvert t \rvert r)^{s - 1} \Bigr].
		\]
		Extending \( \Phi_{t} \) by zero, we have
		\[
		\lvert \Phi_{t}(r) \rvert \leq C_{s}\, r^{2 s - 2}\ \ (0 < r \leq 1),
		\qquad
		\lvert \Phi_{t}(r) \rvert \leq C_{s}\, r^{2 s - 4}\ \ (r \geq 1).
		\]
		By dominated convergence we obtain
		\[
		\lim_{t \to 0} \int_{0}^{\infty} \Phi_{t}(r) \dd r
		= \int_{0}^{\infty} \bigl[(1 + r^{2})^{s - 1} - r^{2 s - 2} \bigr]\dd r
		= -\pi L_{s}.
		\]
		By evenness in \( \theta \),
		\[
		\frac{1}{2 \pi} \int_{\lvert \theta \rvert \leq \theta_{0}}
		\Bigl[A(t, \theta)^{s - 1} - A(0, \theta)^{s - 1} \Bigr]\dd \theta
		= \frac{\lvert t \rvert^{\delta}}{\pi} \int_{0}^{\theta_{0}/ \lvert t \rvert} \Phi_{t}(r) \dd r
		= -L_{s}\, \lvert t \rvert^{\delta} + o( \lvert t \rvert^{\delta}).
		\]
		On the rest of the circle, where \( \lvert \theta \rvert > \theta_{0} \), we have \( A(0, \theta) \geq 2(1 - \cos \theta_{0}) > 0 \) and \( A(t, \theta) = A(0, \theta) + O(t^{2}) \).
		Thus
		\[
		A(t, \theta)^{s - 1} - A(0, \theta)^{s - 1} \, =\, O_{s}(t^{2})
		\]
		uniformly on this set. This part is \( O_{s}(t^{2}) = o( \lvert t \rvert^{\delta}) \) as \( \delta < 1 < 2 \). Together with the integral on the small arc this proves~\equ{expKs}.
		
		In terms of the gamma function we have for \( L_{s} \) the expression
		\be \label{cuspconstantintro}
		L_{s} \, =\, -\frac{\Gamma(((2 - 2 s) - 1)/2)}{2 \sqrt \pi\, \Gamma(1 - s)} \, >\, 0.
		\ee
		Indeed, let \( I(a) = \int_{0}^{\infty}[r^{2 s - 2} - (a^{2} + r^{2})^{s - 1}]\dd r \).
		By scaling, \( I(a) = a^{2 s - 1} I(1) \). Differentiating with respect to \( a > 0 \)
		gives
		\[
		(1 - (2 - 2 s))I(1) = (2 - 2 s) \int_{0}^{\infty} (1 + r^{2})^{-((2 - 2 s) + 2)/2} \dd r
		= \frac{(2 - 2 s) \sqrt \pi\, \Gamma(((2 - 2 s) + 1)/2)}{2 \Gamma(((2 - 2 s) + 2)/2)},
		\]
		which gives~\equ{cuspconstantintro}. For \( t \) small, we write
		\[
		V_{s}(t) \, =\, \tau_{s}(1 - b(t)) + W_{s}(t) - \tau_{s}.
		\]
		Since \( W_{s} \in C^{1/4} \) and \( \delta < 1/4 \),
		\( \lvert W_{s}(t) - \tau_{s} \rvert = o( \lvert t \rvert^{\delta}) \). Therefore
		\[
		V_{s}(t) \, =\, \frac{\tau_{s} L_{s}}{H_{s}}\, \lvert t \rvert^{\delta}
		+ o( \lvert t \rvert^{\delta}).
		\]
		In the plane \( t = (1 - \lvert x \rvert^{2})/(1 + \lvert x \rvert^{2}) \) and
		\( U = 1 \) on \( \Gamma \). Since
		\( \lvert t \rvert = ||x| - 1| + O(( \lvert x \rvert - 1)^{2}) \) and
		\( \tau_{s}/H_{s} = 2^{1 - s} a_{s} \), we obtain~\equ{cusp}.
		
	\end{proof}
	
	\medskip
	We turn to the nondegeneracy of the profile constructed in
	Proposition~\ref{secbackground}.
	
	\begin{proposition}[Nondegeneracy of the broken profile]
		\label{perturbativebrokennondegeneracy}
		Let \( s \) be as in Proposition~\ref{secbackground}, let \( v_{s} \) be the broken
		profile constructed above, and let \( k \geq 2 \). Suppose that
		\( \vp \in \dot{H}^{s}(\R^{2}) \) is Kelvin invariant, invariant under rotation by
		\( 2 \pi/k \) and reflection in the \( x_{1} \)-axis, and satisfies
		\[
		(-\Delta)^{s} \vp \, =\, p\, \gamma v_{s}^{p - 1} \vp
		\inn \DD'(D),
		\qquad \operatorname{Tr}_{\Gamma} \vp \, =\, 0.
		\]
		Then \( \vp = 0 \).
	\end{proposition}
	
	\begin{proof}
		Let \( H \in H^{s}(\Sph) \) and \( V_{s} \in H^{s}(\Sph) \) be such that \( \vp = TH \) and \( v_{s} = TV_{s} \), where \( T \) is given by~\equ{Tdef}.
		For \( k \geq 2 \), let
		\( \mathcal{X}_{k} \) be the set of functions \( f: \Sph \to \R \)  that are invariant
		under rotation by \( 2 \pi/k \) about the vertical axis and under
		reflection in \( z_{2} \) and in \( z_{3} \).
		Then \( H \) belongs
		to \( \mathcal{X}_{k} \) and has zero trace on \( E \). Set \( Q_{s} = p \gamma
		V_{s}^{p - 1} \). By Lemma~\ref{brokenweakequivalence}, the equation on the disk
		becomes
		\be \label{brokenlinearenergy}
		\langle PH, \eta \rangle - p\, \gamma \int_{\Sph} V_{s}^{p - 1} H \eta \dd A \, =\, 0
		\ee
		for every \( \eta \in H^{s}(\Sph) \cap \mathcal{X}_{k} \) with zero trace on \( E \).
		
		Let \( H_{0}(z_{3}) = \frac{1}{2 \pi} \int_{0}^{2 \pi} H(Q_{\theta} z) \dd \theta \) and
		\( H_{\perp} = H - H_{0} \). Both \( H_{0} \) and \( H_{\perp} \) have zero trace on
		\( E \). From~\equ{brokenlinearenergy} we get
		\[
		\begin{aligned}
			\nu_{2}\int_{\Sph}H_{\perp}^{2}\dd A
			&\leq \langle PH_{\perp}, H_{\perp} \rangle
			= \int_{\Sph} Q_{s} H_{\perp}^{2} \dd A\leq \norm{Q_s}_{\infty}\int_{\Sph}H_{\perp}^{2}\dd A.
		\end{aligned}
		\]
		since \( H_{\perp} \) has zero mean by definition and its projection onto the first
		spherical harmonics vanishes by symmetry.
		
		By Proposition~\ref{secbackground}, \( 0 \leq V_{s} \leq W_{s} \leq 1 + 18 \delta \),
		where \( \delta = 2 s - 1 \). Since \( p \gamma = \nu_{1} \), it follows that
		\[
		\norm{Q_{s}}_{\infty}
		\leq \nu_{1}(1 + 18\, \delta)^{p - 1}
		< \frac{6}{5} \nu_{1} < \nu_{2},
		\qquad \frac{\nu_{2}}{\nu_{1}} = \frac{2 + s}{2 - s} \geq \frac{5}{3}.
		\]
		Here we used that \( \delta \leq \frac{3}{1000} \) and that \( p - 1 < 3 \).
		These inequalities force \( H_{\perp} = 0 \).
		
		The axially symmetric case remains: \( H = H_{0} \). By definition and
		symmetry there is a \( \B \in \R \) such that
		\[
		(P - Q_{s})H_{0} \, =\, -\B\, \sigma_{E}.
		\]
		We have \( Pb = \kk \sigma_{E} \) and \( b|_{E} = 1 \) by~\equ{circlesphere}
		and~\equ{circlesource}. We put \( \dot{\tau} = \B/\kk \) and \( \zeta = H_{0} + \dot{\tau} b \), so that
		\be \label{coupledkernel}
		(P - Q_{s}) \zeta \, =\, -\dot{\tau} Q_{s} b, \qquad
		\operatorname{Tr}_{E} \zeta \, =\, \dot{\tau}.
		\ee
		
		We return to the contraction which constructed \( W_s \). Recall \( \eta_s=W_s-1 \),
		\( \tau_s=1+(\eta_s)_E \), and \( \LLL_s=P-p\gamma \) from
		\equ{backgroundfixed}. Since \( H_0\in H^s \), Sobolev embedding gives
		\( \zeta\in L^4 \). Equation~\equ{coupledkernel} and the potential
		estimate then give continuity of \( \zeta \).
		
		Using the trace condition in~\equ{coupledkernel} and
		\( \gamma R'(\eta_s-\tau_s b)=Q_s-p\gamma \), we can rewrite
		\equ{coupledkernel} as
		\[
		\zeta=-p\gamma\,\dot\tau\LLL_s^{-1}b
		+\gamma\LLL_s^{-1}
		\big[R'(\eta_s-\tau_s b)(\zeta-\dot\tau b)\big].
		\]
		For this linear expression we have precisely the bound used in the contraction argument for~\equ{backgroundfixed}. Indeed,
		\( |R'(\eta_s-\tau_s b)|\leq(13/2)[r+(1+r)b] \), where
		\( r=18\delta \), and \( |\dot\tau|\leq\norm{\zeta}_\infty \).
		Using~\equ{explicitT} and~\equ{uno}, we obtain
		\[
		\norm{\zeta}_\infty\leq
		\Big\{7\delta+13\big[r(1+4\delta)
		+(1+r)(4\delta+25\delta^2)\big]\Big\}\norm{\zeta}_\infty
		<\frac9{10}\norm{\zeta}_\infty.
		\]
		The last bound is valid for the entire range \( 0<\delta\leq3/1000 \),
		including its endpoint. Thus \( \zeta=0 \), and upon taking its trace we get
		\( \dot\tau=0 \). We conclude that \( H_0=0 \).
		Together with \( H_\perp=0 \), this proves \( \vp=TH=0 \).
	\end{proof}

	\begin{corollary}[Coupled outer estimate]\label{outerinverse}
		Let \( \frac12<s\leq\frac12+\frac3{2000} \), and let \( f\in L^4(\Sph) \)
		be either axially symmetric and even or belong to \( \mathcal X_k \)
		for some \( k\geq2 \). Let \( Q_s=p\gamma V_s^{p-1} \), as above.
		Given \( g\in\R \), the system
		\be \label{coupledinhomogeneous}
		(P-Q_s)\zeta+Q_s b\,\dot\tau=f,\qquad
		\langle\zeta\rangle_E-\dot\tau=g,\qquad
		\langle\zeta\rangle_E:=\frac1{2\pi}\int_E\zeta\dd\sigma_E
		\ee
		has a unique solution with the same symmetries. For every fixed
		\( 0<\A<1/2 \), it satisfies
		\be \label{coupledestimate}
		\norm{\zeta}_{C^\A(\Sph)}+|\dot\tau|
		\leq C_{s,\A}\big(\norm f_4+|g|\big),
		\ee
		with a constant independent of \( k \).
	\end{corollary}
	
	\begin{proof}
		Eliminate \( \dot\tau=\langle\zeta\rangle_E-g \).
		The first equation becomes
		\[
		\begin{aligned}
			\zeta={}&\LLL_s^{-1}(f+Q_sb\,g)
			-p\gamma\langle\zeta\rangle_E\LLL_s^{-1}b+\gamma\LLL_s^{-1}
			\big[R'(\eta_s-\tau_s b)
			(\zeta-\langle\zeta\rangle_E b)\big].
		\end{aligned}
		\]
		The right-hand side preserves the symmetries in question. In either symmetry class the projection onto the first harmonics is zero, so we may use~\equ{explicitT}. Since
		\( |\langle\zeta\rangle_E|\leq\norm\zeta_\infty \), the estimate in
		our preceding estimates bound the linear expression in \( \zeta \)
		on the right in operator norm by a constant strictly below \( 9/10 \) on continuous functions.
		The contraction theorem gives a unique solution, with
		\[
		\norm\zeta_\infty
		\leq40\norm{f+Q_sb\,g}_4
		\leq C_s(\norm f_4+|g|),\qquad
		|\dot\tau|\leq\norm\zeta_\infty+|g|.
		\]
		Finally, \( P\zeta=Q_s(\zeta-b\dot\tau)+f \) belongs to \( L^4 \).
		The Riesz potential bound gives \( \zeta\in C^\A \) for
		\( \A<2s-1/2 \), and hence for every \( \A<1/2 \), with the bound
		in~\equ{coupledestimate}. None of these constants depends on \( k \).
	\end{proof}
	
	For the polygon we shall need to prescribe a small value \( g \) of \( W|_{E} - \tau \).
	The preceding corollary allows us to do this.
	
	\begin{lemma}\label{gfamilylemma}
		Fix \( s \) as in~\equ{range}. For every sufficiently small \( g \in \R \) there is a
		pair \( (W_{g}, \tau_{g}) \) satisfying
		\be \label{gfamily}
		PW_{g} = \gamma F(W_{g} - \tau_{g} b), \qquad W_{g}|_{E} - \tau_{g} = g,
		\qquad W_{0} = W_{s}, \quad \tau_{0} = \tau_{s}.
		\ee
		The function \( W_{g} \) is even in \( z_{3} \) and invariant under rotations about the vertical
		axis. With a constant \( C_{s} > 0 \), the estimate for every \( 0 < \A < 1/2 \) is
		\be \label{gfamilybound}
		\norm{W_{g} - W_{s}}_{C^{\A}} + \lvert \tau_{g} - \tau_{s} \rvert \, \leq\, C_{s}\, \lvert g \rvert.
		\ee
		Set \( V_{g} = W_{g} - \tau_{g} b \). We have in addition
		\be \label{gcusp}
		\lvert V_{g}(z) \rvert \leq C_{s}( \lvert g \rvert + \dist(z, E)^{\delta}), \qquad
		\norm{\nabla W_{g}}_{\infty} \leq C_{s}.
		\ee
	\end{lemma}
	
	\begin{proof}
		Apply the implicit function theorem to the following map on the space of continuous functions with the prescribed symmetries:
		\[
		(W, \tau) \longmapsto
		\bigl(W - P^{-1}[\gamma F(W - \tau b)], \ W|_{E} - \tau \bigr).
		\]
		The derivative at \( (W_s,\tau_s) \) is the map
		\( (\zeta,\dot\tau)\mapsto(\zeta,-\dot\tau) \) plus a compact operator:
		\( P^{-1} \) is compact on continuous functions, and the trace in the axial
		class takes values in \( \R \). Its kernel is zero by
		Corollary~\ref{outerinverse}, with \( f=0 \) and \( g=0 \).
		The Fredholm alternative therefore gives a bounded inverse on the stated
		space. The nonlinearity is continuously differentiable on bounded sets
		since \( p>3 \). We read off the \( C^{\A} \) bound~\equ{gfamilybound} from the equation. The right-hand side
		being bounded we also get \( W_{g} \in C^{1, \B} \) if \( \B < 2 s - 1 \). The behaviour of \( 1 - b \) and the fact that \( W_{g}|_{E} - \tau_{g} = g \) give~\equ{gcusp}.
	\end{proof}
	
	\section{The planar inner--outer construction above one half}
	\label{secconstruction}
	
	Let us prove Theorem~\ref{main}. We recall that by~\equ{covariance} the problem~\equ{equation}
	in \( \R^{2} \) can be written, using \( T \) as defined in~\equ{Tdef}, in the equivalent form
	\[
	P \UU = \gamma \lvert \UU \rvert^{p - 1} \UU
	\qquad \text{on }\Sph.
	\]
	The entire construction up to Subsection~\ref{secconclusion} will be made on the sphere. We
	then return to the plane. Fix \( s \) in the interval~\equ{range} and write
	\[
	\delta \, =\, 2 s - 1, \qquad 0 \, <\, \delta \leq \tfrac{3}{1000}.
	\]
	Since \( s > \frac{1}{2} \), in this section \( p = \frac{1 + s}{1 - s} > 3 \). We use \( C_{s} \) for constants that may depend on \( s \) and on the two parameters \( \Lam \) and \( \eta_{0} \) fixed below. They are independent of \( k \), \( g \) and \( \eta \). In the spherical \( L^{q} \) norms we use the area element \( dA \), the alternative convention \( d \omega = dA/(4 \pi) \) affecting only the constants.
	
	We allow \( g \) to run through
	\be \label{gwindow}
	\lvert g \rvert \leq \Lam\, h^{\delta}, \quad \text{where} \quad h = k^{-1},
	\ee
	for a number \( \Lam > 0 \) chosen in Subsection~\ref{secscale}. Let
	\( (W_{g}, \tau_{g}) \) be the local background family of Lemma~\ref{gfamilylemma}, so
	that, by~\equ{gfamily},
	\[
	PW_{g} \, =\, \gamma F(W_{g} - \tau_{g} b) \inn \Sph, \qquad
	W_{g}|_{E} - \tau_{g} \, =\, g,
	\]
	and write \( V_{g} = W_{g} - \tau_{g} b \). At \( g = 0 \) we recover the profile of
	Proposition~\ref{secbackground}, with \( W_{0} = W_{s} \), \( \tau_{0} = \tau_{s} \) and
	\( V_{0} = V_{s} \). By \equ{gfamilybound} and~\equ{gwindow},
	\be \label{taug}
	\norm{W_{g} - W_{s}}_{C^{\A}} + \lvert \tau_{g} - \tau_{s} \rvert \, \leq\, C_{s}\, k^{-\delta}.
	\ee
	Recall also that
	\be \label{Vsequation}
	PV_{s} = \gamma F(V_{s}) - \kk \tau_{s}\, \sigma_{E}, \qquad
	\kk \tau_{s} = \frac{2^{s} \Gamma(s)}{\Gamma(1 - s)}\, a_{s} = \la_{s},
	\qquad a_{s} = \frac{\tau_{s}}{2^{1 - s} H_{s}},
	\ee
	where \( \kk \) is the constant in~\equ{circlesource} and \( \la_{s} \) is given
	by~\equ{limitmass}.
	
	For a small number \( \eta \) we take
	\be \label{mutau}
	\tau = \tau_{g} + \eta, \qquad
	a(\tau) = \frac{\tau}{2^{1 - s} H_{s}}, \qquad
	\mu(\tau) = \big(a(\tau)\, k^{-1} \big)^{\frac{1}{1 - s}}.
	\ee
	The negative bubbles have scale \( \mu = \mu(\tau) \), and \( a(\tau_{s}) = a_{s} \). We fix \( g \) and solve for \( \eta \) at the same time as for the outer correction. This parameter
	accounts for the change in the coefficient of the circle potential on passing from the circle to
	the polygon. We determine \( g \) in the last step by requiring that the coefficient of
	the dilation mode vanish.
	
	Both the outer correction and \( \eta \) will be of order \( O(h^{\delta + 1/8}) \). Measured
	relative to the bubble, the inner correction will be of order \( O(h^{2 s}) \) as \( k \to \infty \). The estimates that follow are uniform for \( \lvert g \rvert \leq \Lam h^{\delta} \)
	and \( \lvert \eta \rvert \leq C_{s} h^{\delta + 1/8} \). In particular \( \tau \) stays in a compact subset
	of \( (0, \infty) \) and, by~\equ{taug},
	\( \lvert \tau - \tau_{s} \rvert \leq C_{s} h^{\delta} \).
	
	We introduce the charts in Subsection~\ref{seccharts} and split the equation in
	Subsection~\ref{seccorrection}. In Subsection~\ref{secpolygon} we estimate the error due to the polygon away from its vertices
	and compute, at a vertex, the first correction to the circle potential. We need the former
	estimate in the outer problem. After solving the outer and inner problems in
	Subsections~\ref{outerprobsol} and~\ref{secinner} we come back to the expansion at a vertex
	to determine \( g \) in Subsection~\ref{secscale}.
	
	\subsection{The polygon and the conformal charts}
	\label{seccharts}
	
	We begin by describing the polygon on the sphere. Let
	\be \label{vertices}
	e_{j} \, =\, \Big(\cos \frac{2 \pi(j - 1)}{k}, \ \sin \frac{2 \pi(j - 1)}{k}, \ 0 \Big)
	\in E, \qquad 1 \, \leq\, j \leq k,
	\ee
	be the vertices of the regular \( k \)-polygon inscribed in the equator, and for
	\( z \in \Sph \) define
	\be \label{sphericalbubbles}
	B_{j, \tau}(z) = \left(\frac{\mu}{1 - r_{\mu}\, z \cdot e_{j}} \right)^{1 - s},
	\qquad r_{\mu} = \sqrt{1 - \mu^{2}}, \qquad
	S_{\tau} = \sum_{j = 1}^{k} B_{j, \tau},
	\ee
	where \( \mu = \mu(\tau) \) is given by~\equ{mutau}. When the value of \( \tau \) is
	understood, we simply write \( B_{j} = B_{j, \tau} \).
	
	The functions \( B_{j} \) are the spherical versions of the negative bubbles
	in~\equ{solution}. Indeed, let \( \hat{e}_{j} \in \R^{2} \) denote the first two
	coordinates of \( e_{j} \). For \( x \in \R^{2} \) we have
	\( \Pi(x) \cdot e_{j} = 2 x \cdot \hat{e}_{j}/(1 + \lvert x \rvert^{2}) \), and hence
	\[
	1 - r_{\mu}\, \Pi(x) \cdot e_{j}
	= \frac{1 + \lvert x \rvert^{2} - 2 r_{\mu}\, x \cdot \hat{e}_{j}}{1 + \lvert x \rvert^{2}}
	= \frac{\mu^{2} + \lvert x - r_{\mu} \hat{e}_{j} \rvert^{2}}{1 + \lvert x \rvert^{2}}.
	\]
	With the transform \( Tf = U(f \circ \Pi) \) of~\equ{Tdef}, this gives
	\( T B_{j} = U_{\mu, \xi_{j, k}}, \) where the points \( \xi_{j, k} \) are exactly the
	centres \equ{centres}, and \( T S_{\tau} \) is the sum \( B_{k} \) of the introduction.
	In particular, for each \( B_{j} \) we have
	\[
	PB_{j} = \gamma B_{j}^{p} \qquad \text{in } \Sph,
	\]
	by~\equ{covariance}. As in the proof of Proposition~\ref{secbackground}, \( B_{a} = T(\tau b) \) for \( \tau = 2^{1 - s} H_{s}\, a \). Thus in comparing \( B_{k} \) and \( B_{a} \) we need
	only compare \( S_{\tau} \) and \( \tau b \) on the sphere, as in Lemma~\ref{quadrature}.
	
	Denote by \( T_{j} = (-\sin \frac{2 \pi(j - 1)}{k}, \cos \frac{2 \pi(j - 1)}{k}, 0) \) the unit
	tangent to \( E \) at \( e_{j} \) and put \( N = (0, 0, 1) \). The
	conformal chart centred at \( e_{j} \) is
	\be \label{chart}
	\sigma_{j}(y) = \frac{1 - \lvert y \rvert^{2}}{1 + \lvert y \rvert^{2}}\, e_{j} + \frac{2 y_{1}}{1 +
		\lvert y \rvert^{2}}\, T_{j}
	+ \frac{2 y_{2}}{1 + \lvert y \rvert^{2}}\, N \in \Sph, \qquad y \in \R^{2}.
	\ee
	In these coordinates \( y_{2} = 0 \) corresponds to the equator, and \( y_{1} = 0 \) to
	the meridian through \( e_{j} \). The map \( \sigma_{j} \) is the stereographic
	projection \( \Pi \) followed by the rotation of \( \R^{3} \) which sends
	\( (1, 0, 0) \), \( (0, 1, 0) \), \( (0, 0, 1) \) to \( T_{j} \), \( N \), \( e_{j} \),
	respectively. Since \( P \) commutes with rotations, \equ{covariance} holds in every
	chart in the form
	\be \label{chartcovariance}
	(-\Delta)^{s} \big[U\, (f \circ \sigma_{j}) \big] = U^{p}\, \big[(Pf) \circ \sigma_{j} \big],
	\qquad dA(\sigma_{j}(y)) = U(y)^{p + 1} \dd y.
	\ee
	Set
	\[
	\epsilon = \epsilon(\tau) = \frac{\mu}{1 + r_{\mu}}, \qquad \text{so that} \qquad
	\mu = \frac{2\, \epsilon}{1 + \epsilon^{2}}.
	\]
	At \( z = \sigma_{j}(y) \) we have
	\( z \cdot e_{j} = (1 - \lvert y \rvert^{2})/(1 + \lvert y \rvert^{2}) \). Since
	\( (1 - r_{\mu})(1 + r_{\mu}) = \mu^{2} \), that is \( 1 - r_{\mu} = \mu \epsilon \), we
	get
	\[
	1 - r_{\mu}\, \sigma_{j}(y) \cdot e_{j}
	= \frac{(1 - r_{\mu}) + (1 + r_{\mu})\, \lvert y \rvert^{2}}{1 + \lvert y \rvert^{2}}
	= \frac{\mu}{\epsilon}\;\frac{\epsilon^{2} + \lvert y \rvert^{2}}{1 + \lvert y \rvert^{2}}.
	\]
	The resulting identity is
	\be \label{chartbubble}
	U(y)\, B_{j}(\sigma_{j}(y)) \, =\, \epsilon^{s - 1}\, U \Big(\frac{y}{\epsilon} \Big).
	\ee
	We therefore take \( Y = y/\epsilon \) as the inner variable and transport a function
	\( \vp:\R^{2} \to \R \) to the sphere by
	\be \label{transport}
	(\mathcal{H}_{j} \vp)(\sigma_{j}(y)) \, =\, U(y)^{-1} \epsilon^{s - 1}\,
	\vp \Big(\frac{y}{\epsilon} \Big).
	\ee
	By~\equ{chartbubble}, if \( \lvert \vp \rvert \leq A\, U \) for some \( A \geq 0 \) then \( \lvert \mathcal{H}_{j} \vp \rvert \leq A\, B_{j} \). A finite limit of \( \vp/U \) at infinity
	gives continuity of \( \mathcal{H}_{j} \vp \) at the point \( -e_{j} \) omitted by the chart. We
	check this below for the inner solutions.
	
	To express \( P(\mathcal{H}_{1} \vp) = f \) in the inner variable, for \( f \) on \( \Sph \) we
	introduce
	\be \label{sourcerescaling}
	\wt{f}(Y) \, =\, \epsilon^{s + 1} U(\epsilon Y)^{p}\, f(\sigma_{1}(\epsilon Y)).
	\ee
	Since \( U(y)(\mathcal{H}_{1} \vp)(\sigma_{1}(y)) = \epsilon^{s - 1} \vp(y/\epsilon) \)
	and \( (-\Delta)^{s}[\epsilon^{s - 1} \vp( \cdot /\epsilon)](y)
	= \epsilon^{-s - 1}[(-\Delta)^{s} \vp](y/\epsilon) \),
	\equ{chartcovariance} gives
	\[
	P(\mathcal{H}_{1} \vp) = f \quad \Longleftrightarrow \quad
	(-\Delta)^{s} \vp = \wt{f}\ \text{ in }\R^{2}.
	\]
	The scaling
	\be \label{functionrescaling}
	\widehat{g}(Y) \, =\, \epsilon^{1 - s} U(\epsilon Y)\, g(\sigma_{1}(\epsilon Y))
	\ee
	has the advantage that \( \wt{F(g)} = F(\widehat{g}) \). In particular
	\( \widehat{\mathcal{H}_{1} \vp} = \vp \) and, by~\equ{chartbubble},
	\( \widehat{B_{1}} = U \). A rotation gives the corresponding identities at \( e_{j} \).
	
	The dilation field of the bubble is
	\be \label{defZ0}
	Z_{0}(Y) = Y \cdot \nabla U(Y) + (1 - s)\, U(Y)
	= -\frac{\pp}{\pp \la} \Big[\la^{s - 1} U \Big(\frac{Y}{\la} \Big) \Big]_{\la = 1}.
	\ee
	In the chart about \( e_{j} \) we associate to \( Z_{0} \) the function \( J_{j} \) on \( \Sph \) given by
	\be \label{Jacobisource}
	J_{j}(\sigma_{j}(\epsilon Y)) \, =\, U(\epsilon Y)^{-p}\, \epsilon^{-s - 1}\,
	U(Y)^{p - 1} Z_{0}(Y),
	\ee
	so that \( \wt{J_{1}} = U^{p - 1} Z_{0} \).
	
	\medskip\noindent
	For the inner coordinates we fix \( g \) as above and put
	\be \label{referenceepsilon}
	\epsilon_{0} = \frac{\mu(\tau_{g})}{1 + \sqrt{1 - \mu(\tau_{g})^{2}}}, \qquad
	\epsilon(\tau) = \frac{\mu(\tau)}{1 + \sqrt{1 - \mu(\tau)^{2}}}.
	\ee
	We have, by~\equ{tailcoefficient},
	\be \label{eps0size}
	C_{s}^{-1} h \, \leq\, \epsilon_{0}^{1 - s} \, \leq\, C_{s}\, h, \qquad \frac{\epsilon_{0}}{h} \to 0 \ass k \to \infty.
	\ee
	We use \( Y = y/\epsilon_{0} \) in both contractions, so varying \( \eta \) leaves the inner
	coordinates fixed. Replacing \( \epsilon \) by
	\( \epsilon_{0} \) in~\equ{transport}, we set
	\[
	(\mathcal{H}^{0}_{j} \vp)(\sigma_{j}(y)) = U(y)^{-1} \epsilon_{0}^{s
		- 1} \vp \Big(\frac{y}{\epsilon_{0}} \Big),
	\qquad \Phi = \sum_{j} \mathcal{H}^{0}_{j} \vp.
	\]
	In particular, by~\equ{chartbubble} at \( \tau = \tau_{g} \),
	\be \label{transportbound}
	\lvert \mathcal{H}^{0}_{j} \vp \rvert \, \leq\, \norm{\vp}_{*}\, B_{j, \tau_{g}},
	\ee
	where
	\be \label{nnorm-star}
	\norm{\vp}_{*} \, =\, \sup_{Y \in \R^{2}} \frac{\lvert \vp(Y) \rvert}{U(Y)}.
	\ee
	We denote by \( J^{0}_{j} \) the conformal source~\equ{Jacobisource} with \( \epsilon \)
	replaced by \( \epsilon_{0} \). Since \( \Phi \) is defined with the fixed scale
	\( \epsilon_{0} \), it does not depend on \( \eta \) when the inner function \( \vp \) is
	fixed. All the rescalings \equ{sourcerescaling} and~\equ{functionrescaling} below are
	performed with \( \epsilon_{0} \).
	
	\medskip\noindent
	The space of inner corrections is
	\be \label{defmathcalX}
	\begin{aligned}
		\mathcal{X} = & \{\vp: \R^{2} \to \R\, :\, \vp {\mbox { continuous and even in }} Y_{1},\, Y_{2},
		\quad \norm{\vp}_{*} < \infty, \\
		& \frac{\vp}{U} {\mbox { extends continuously to the point at infinity }}, \int_{\R^{2}} U^{p
			- 1} Z_{0}\, \vp \dd Y = 0\}
	\end{aligned}
	\ee
	
	\medskip\noindent
	For the outer problem we use the symmetry class
	\be \label{defXk}
	\begin{aligned}
		X_{k} = & \{f: \Sph \to \R\, :\, f {\mbox { invariant under the rotation by }} 2 \pi/k {\mbox { about the vertical axis, }} \\
		& f {\mbox { invariant under the reflections }} z_{2} \mapsto -z_{2} {\mbox { and }} z_{3} \mapsto -z_{3} \}
	\end{aligned}
	\ee
	In particular, \( S_{\tau}, b, W_{g}, V_{g} \in X_{k} \), as does the cutoff \( \chi \)
	defined below.
	The rotation by \( 2 \pi/k \) maps \( \sigma_{j} \) to
	\( \sigma_{j + 1} \). The reflection \( z_{2} \mapsto - z_{2} \) maps \( e_{j} \) to
	\( e_{k + 2 - j} \), indices being taken modulo \( k \), and maps
	\( \sigma_{j}(y_{1}, y_{2}) \) to \( \sigma_{k + 2 - j}(-y_{1}, y_{2}) \). The reflection
	\( z_{3} \mapsto - z_{3} \) maps \( \sigma_{j}(y_{1}, y_{2}) \) to
	\( \sigma_{j}(y_{1}, -y_{2}) \). Consequently, if \( \vp \) is even in \( Y_{1} \) and in
	\( Y_{2} \), then \( \sum_{j} \mathcal{H}_{j} \vp \) belongs to \( X_{k} \). Through
	\( T \), the class \( X_{k} \) gives the symmetries of Theorem~\ref{main}, namely
	rotation by \( 2 \pi/k \), reflection in the \( x_{1} \) axis, and the Kelvin
	transform~\equ{kelvin}.
	
	\subsection{The cutoffs and the exact splitting}\label{seccorrection}
	
	Let \( (W_{g}, \tau_{g}) \) be as in Lemma~\ref{gfamilylemma} and let \( S_{\tau} \) be
	given by~\equ{sphericalbubbles}. We seek a solution of \( P \UU = \gamma F(\UU) \) on
	\( \Sph \) of the form
	\[
	\UU \, =\, W_{g} - S_{\tau} + \Phi + \psi, \qquad \Phi \, =\, \sum_{j} \mathcal{H}^{0}_{j} \vp,
	\]
	where \( \vp \in \mathcal{X} \), \( \psi \) is continuous and belongs to \( X_{k} \), and
	\( \tau = \tau_{g} + \eta \). The spaces \( \mathcal{X} \) and \( X_{k} \) are defined
	in~\equ{defmathcalX} and~\equ{defXk}. Set \( W_{k} = W_{g} - S_{\tau} \) and
	\be \label{errordef}
	E \, =\, \gamma \Big\{F(W_{k}) - F(V_{g}) + \bb_{\tau} \Big\} \, =\, -PW_{k} + \gamma F(W_{k}),
	\ee
	\be \label{Sdef}
	S \, =\, E + p\, \gamma \lvert W_{k} \rvert^{p - 1}(\Phi + \psi) + \gamma N_{W_{k}}(\Phi + \psi),
	\ee
	where \( N_{w}(v) = F(w + v) - F(w) - p \lvert w \rvert^{p - 1} v \). Then
	\( P \UU - \gamma F(\UU) = P(\Phi + \psi) - S \), so that \( \UU \) solves the equation
	precisely when \( P(\Phi + \psi) = S \).
	
	\medskip
	\noindent
	Choose a fixed small number \( \eta_{0} > 0 \) and a smooth radial function
	\( \chi_{0}:\R^{2} \to [0, 1] \) such that
	\[
	\chi_{0}(y) = 1\ \text{ if } \lvert y \rvert < \eta_{0} h, \qquad
	\chi_{0}(y) = 0\ \text{ if } \lvert y \rvert > 2 \eta_{0} h.
	\]
	Let
	\be \label{cutoffs}
	\chi_{j}(\sigma_{j}(y)) \, =\, \chi_{0}(y), \quad \chi \, =\, \sum_{j = 1}^{k} \chi_{j}.
	\ee
	Since
	\( \lvert \sigma_{j}(y) - e_{j} \rvert = 2 \lvert y \rvert (1 + \lvert y \rvert^{2})^{-1/2} \),
	the function \( \chi_{j} \) equals one where \( \lvert z - e_{j} \rvert < \eta_{0} h \)
	and vanishes where \( \lvert z - e_{j} \rvert > 4 \eta_{0} h \). Adjacent vertices are at
	distance \( 2 \sin (\pi/k) \geq 4 h \). Hence, for \( \eta_{0} < \frac{1}{2} \), the
	supports of the functions \( \chi_{j} \) are disjoint, and every point of the support of
	\( 1 - \chi \) is at distance at least \( \eta_{0} h \) from all the vertices.
	
	\medskip\noindent
	For each fixed \( g \) in~\equ{gwindow}, we seek an inner correction \( \vp \), an outer
	correction \( \psi \) and two numbers \( \eta, c \in \R \) satisfying
	\be \label{exactsplit}
	P \psi = (1 - \chi)S, \qquad \langle \psi \rangle_{E} = \eta, \qquad
	P(\mathcal{H}^{0}_{j} \vp) = \chi_{j} S + c\, J^{0}_{j} \quad (1 \leq j \leq k),
	\ee
	where \( S \) is defined in~\equ{Sdef} and
	\( \langle \psi \rangle_{E} = \frac{1}{2 \pi} \int_{E} \psi \dd \sigma_{E} \) is the mean
	equatorial trace of~\equ{coupledinhomogeneous}. Adding the equations
	in~\equ{exactsplit} gives the exact identity
	\be \label{residual}
	P(W_{g} - S_{\tau} + \Phi + \psi) - \gamma F(W_{g} - S_{\tau} + \Phi + \psi) \, =\, c \sum_{j} J^{0}_{j}.
	\ee
	It remains to choose \( g \) so that \( c = 0 \).
	
	We refer to the first two equations in~\equ{exactsplit} as the outer problem, and to the
	third one as the inner problem.
	
	Each \( \mathcal{H}^{0}_{j} \vp \) is defined on the whole sphere. Under rotation from
	\( e_{1} \) to \( e_{j} \), the functions \( \chi_{1} S \), \( J^{0}_{1} \) and
	\( \mathcal{H}^{0}_{1} \vp \) become \( \chi_{j} S \), \( J^{0}_{j} \) and
	\( \mathcal{H}^{0}_{j} \vp \). Thus it suffices to solve the inner equation at
	\( e_{1} \), and the coefficient \( c \) is the same at every vertex. The condition
	\( \langle \psi \rangle_{E} = \eta \) couples \( \psi \) to the change in the coefficient
	of the circle potential. This gives invertibility of the outer linear problem as in Corollary~\ref{outerinverse}.
	
	\subsection{Polygonal sums}\label{secpolygon}
	
	We estimate the difference between \( S_{\tau} \) and \( \tau b \). 
	
	\begin{lemma}\label{quadrature}
		Put \( d = \operatorname{dist}(z, E) \). For some \( C_{s} > 0 \), on the support of \( 1 - \chi \) (see~\equ{cutoffs}),
		\begin{align}
			\lvert S_{\tau}(z) - \tau b(z) \rvert &\leq C_{s}\, h\, (d + h)^{2 s - 2},
			\label{quadraturevalue}\\
			\sum_{j} B_{j}(z)^{p}&\leq C_{s}\, h^{p - 1}(d + h)^{-2 s - 1}.
			\label{quadraturepower}
		\end{align}
		On the support of \( \chi_{j} \) (see~\equ{cutoffs}),
		\be \label{omitown}
		\Big| \sum_{l \neq j} B_{l}(z) - \tau b(z) \Big| \, \leq\, C_{s}\, h^{\delta},
		\ee
		\be \label{corefield}
		\Big|W_{g}(z) - \sum_{l \neq j} B_{l}(z) \Big| \leq C_{s}\, h^{\delta}, \qquad
		\Big|\nabla_{\Sph} \Big(W_{g} - \sum_{l \neq j} B_{l} \Big)(z) \Big| \leq C_{s}\, h^{2 s - 2}.
		\ee
		Finally,
		\be \label{singularsum}
		\sum_{j \neq 1}\, \lvert e_{j} - e_{1} \rvert^{2 s - 2} = kH_{s} + d_{s}\, k^{2 - 2 s} + O_{s}(1) \ass k \to \infty,
		\qquad
		d_{s} = 2^{2 s - 1} \pi^{2 s - 2} \zeta(2 - 2 s) < 0
		\ee
		where \( \zeta \) denotes the analytic continuation of the zeta function.
	\end{lemma}
	
	\begin{proof}
		Throughout the proof \( \tau \) stays in a fixed compact neighbourhood of \( \tau_{s} \).
		By~\equ{mutau},
		\be \label{tailcoefficient}
		2^{1 - s} \mu^{1 - s} = \frac{\tau h}{H_{s}}, \qquad \text{so that} \qquad
		\mu^{1 - s} \leq C_{s}\, h, \qquad \frac{\mu}{h} \leq C_{s}\, h^{\frac{s}{1
				- s}} \to 0 \ass k \to \infty.
		\ee
		For \( z \in \Sph \) we have \( \lvert z - e_{j} \rvert^{2} = 2 - 2 z \cdot e_{j} \), and
		hence
		\be \label{denominator}
		1 - r_{\mu}\, z \cdot e_{j} = \frac{1}{2}\, \lvert z - e_{j} \rvert^{2} + (1 - r_{\mu})\, z \cdot e_{j},
		\qquad 0 < 1 - r_{\mu} \leq \mu^{2}.
		\ee
		From~\equ{sphericalbubbles} we therefore write
		\[
		B_{j}(z) = \frac{\tau h}{H_{s}}\, \lvert z - e_{j} \rvert^{2 s - 2}(1 + \rho_{j})^{s - 1}, \qquad
		\rho_{j} = \frac{2(1 - r_{\mu})\, z \cdot e_{j}}{\lvert z - e_{j} \rvert^{2}}.
		\]
		Whenever \( \lvert z - e_{j} \rvert \geq \eta_{0} h \), we have
		\( \lvert \rho_{j} \rvert \leq 2 \mu^{2}/(\eta_{0} h)^{2} = o(1) \) as \( k \to \infty \), and consequently
		\be \label{tailreplacement}
		\Big|B_{j}(z) - \frac{\tau h}{H_{s}}\, \lvert z - e_{j} \rvert^{2 s - 2} \Big|
		\leq C_{s}\, h\, \mu^{2}\, \lvert z - e_{j} \rvert^{2 s - 4},
		\qquad B_{j}(z) \leq C_{s}\, h\, \lvert z - e_{j} \rvert^{2 s - 2}.
		\ee
		For every \( z \) we also have, by \equ{denominator} and \( 1 - r_{\mu} \geq \mu^{2}/2 \), the
		identity \( 1 - r_{\mu} z \cdot e_{j} \geq c\, ( \lvert z - e_{j} \rvert^{2} + \mu^{2}) \). Thus
		\be \label{ownbubblebound}
		B_{j}(z) \leq C_{s}\, h\, ( \lvert z - e_{j} \rvert + \mu)^{2 s - 2}
		\qquad \text{for every } z \in \Sph.
		\ee
		
		Write \( Q(\theta) = (\cos \theta, \sin \theta, 0) \) for the parametrization of the equator and
		\( z = (\varrho \cos \theta_{z}, \varrho \sin \theta_{z}, z_{3}) \), where \( \varrho = \sqrt{1 - z_{3}^{2}} \). The point on \( E \) nearest to \( z \) is then \( Q(\theta_{z}) \), so \( d^{2} = 2(1 - \varrho) \). Thus
		\be \label{angulardistanceformula}
		\lvert z - Q(\theta) \rvert^{2} \, =\, d^{2} + 4 \varrho\, \sin^{2} \Big(\frac{\theta
			- \theta_{z}}{2} \Big).
		\ee
		If \( \varrho \geq \frac{1}{2} \), this gives, for a universal constant \( c_{0} > 0 \),
		\be \label{angulardistancecomparison}
		c_{0} \big(d + \operatorname{dist}_{S^{1}}(\theta, \theta_{z}) \big) \leq \lvert z - Q(\theta) \rvert
		\leq d + \operatorname{dist}_{S^{1}}(\theta, \theta_{z}),
		\ee
		where \( \operatorname{dist}_{S^{1}} \) is the angular distance modulo \( 2 \pi \). If
		\( \varrho < \frac{1}{2} \), then \( d \geq 1 \) and
		\( 1 \leq \lvert z - Q(\theta) \rvert \leq 2 \) for every \( \theta \).
		
		\medskip\noindent\textit{Step 1. Estimate of a positive sum.}
		Suppose \( q > 1 \) and take \( z \) at distance at least \( \eta_{0} h \) from each of the
		vertices. We use the estimate
		\be \label{positivesum}
		\sum_{j}\, \lvert z - e_{j} \rvert^{-q} \, \leq\, C_{q}\, h^{-1}(d + h)^{1 - q}.
		\ee
		If \( \varrho < \frac{1}{2} \) the sum is at most \( k = h^{-1} \), and \( d \leq 2 \).
		If \( \varrho \geq \frac{1}{2} \), we order the vertices by their angular distance to
		\( \theta_{z} \). For each \( m \geq 1 \) there are at most two vertices whose angular
		distance lies in \( [2 \pi h(m - 1), 2 \pi hm) \). For the vertices with \( m = 1 \) we
		use \( \lvert z - e_{j} \rvert \geq \max \{\eta_{0} h, c_{0} d\} \geq c\, (d + h) \). For
		\( m \geq 2 \), \equ{angulardistancecomparison} gives
		\( \lvert z - e_{j} \rvert \geq c\, (d + mh) \). Therefore
		\[
		\sum_{j}\, \lvert z - e_{j} \rvert^{-q} \leq C_{q} \Big[(d + h)^{-q} + \sum_{m \geq 2} (d
		+ mh)^{-q} \Big]
		\leq C_{q} \Big[(d + h)^{-q} + h^{-1} \int_{h}^{\infty} (d + r)^{-q} \dd r \Big],
		\]
		and~\equ{positivesum} follows, since \( (d + h)^{-q} \leq h^{-1}(d + h)^{1 - q} \).
		
		\medskip\noindent\textit{Step 2. Proof of~\equ{quadraturevalue} and
			\equ{quadraturepower}.} We divide the circle into arcs \( I_{\ell} \) of length
		\( 2 \pi h \), centred at the angles \( \theta_{\ell} = 2 \pi(\ell - 1)h \) of the
		vertices \( e_{\ell} = Q(\theta_{\ell}) \). Angles are taken modulo \( 2 \pi \), so that
		\( I_{1} = [-\pi h, \pi h] \). With
		\( K_{z}(\theta) = \lvert z - Q(\theta) \rvert^{2 s - 2} \) we have,
		by~\equ{circlesphere},
		\[
		K_{s}(z) = \frac{1}{2 \pi} \int_{0}^{2 \pi} K_{z}(\theta) \dd \theta, \qquad
		\tau b(z) = \frac{\tau}{H_{s}}\, K_{s}(z).
		\]
		We claim that, at every point \( z \) at distance at least \( \eta_{0} h \) from the
		vertices,
		\be \label{arccomparison}
		\Big|h \sum_{\ell} K_{z}(\theta_{\ell}) - \frac{1}{2 \pi} \int_{0}^{2 \pi} K_{z} \dd \theta \Big|
		\leq C_{s}\, h\, (d + h)^{2 s - 2}.
		\ee
		For \( \varrho < \frac{1}{2} \) the derivative of \( K_{z} \) is uniformly bounded and
		the error is \( O(h) \). Suppose then that \( \varrho \geq \frac{1}{2} \). To compare the
		sum and the integral arc by arc we write
		\[
		hK_{z}(\theta_{\ell}) \, =\, \frac{1}{2 \pi} \int_{I_{\ell}} K_{z}(\theta_{\ell}) \dd \theta.
		\]
		No more than a fixed number of arcs meet \( \lvert \theta - \theta_{z} \rvert \leq 2 \pi h \).
		For each of these arcs \( \lvert z - e_{\ell} \rvert \geq c(d + h) \) and therefore \( h K_{z}(\theta_{\ell}) \leq C_{s} h(d + h)^{2 s - 2} \). To see that the same estimate holds for
		the integral, if \( d < h \) we integrate \( \lvert \theta - \theta_{z} \rvert^{2 s - 2} \)
		(recall that \( 2 - 2 s < 1 \)), while for \( d \geq h \) we have simply \( K_{z} \leq C_{s} d^{2 s - 2} \).
		
		On the remaining arcs we can differentiate the kernel and obtain
		\[
		\lvert K_{z}'(\theta) \rvert \leq (2 - 2 s)\, \lvert z - Q(\theta) \rvert^{2 s - 3} \leq
		C_{s}\, \big(d + \operatorname{dist}_{S^{1}}(\theta, \theta_{z}) \big)^{2 s - 3},
		\]
		and the fundamental theorem of calculus gives
		\[
		\Big|hK_{z}(\theta_{\ell}) - \frac{1}{2 \pi} \int_{I_{\ell}} K_{z} \dd \theta \Big|
		\leq \frac{1}{2 \pi} \int_{I_{\ell}}\, \lvert K_{z}(\theta_{\ell}) - K_{z}(\theta) \rvert \dd \theta
		\leq h \int_{I_{\ell}}\, \lvert K_{z}'(\theta) \rvert \dd \theta.
		\]
		Summing over the remaining arcs,
		\[
		h \int_{\operatorname{dist}_{S^{1}}(\theta, \theta_{z}) \geq 2 \pi h}\,
		\lvert K_{z}'(\theta) \rvert \dd \theta
		\leq C_{s}\, h \int_{2 \pi h}^{\pi} (d + r)^{2 s - 3} \dd r \leq C_{s}\, h\, (d + h)^{2 s - 2},
		\]
		since \( 2 s - 3 < -1 \). This proves~\equ{arccomparison}. By treating the nearest arcs
		before differentiating the kernel, we have also covered points of the equator between
		adjacent vertices.
		
		To prove~\equ{quadraturevalue}, we decompose
		\[
		S_{\tau} - \tau b = \sum_{j} \Big(B_{j} - \frac{\tau h}{H_{s}} K_{z}(\theta_{j}) \Big)
		+ \frac{\tau}{H_{s}} \Big(h \sum_{j} K_{z}(\theta_{j}) -
		\frac{1}{2 \pi} \int_{0}^{2 \pi} K_{z} \dd \theta \Big).
		\]
		By~\equ{tailreplacement} and~\equ{positivesum} with \( q = 4 - 2 s \), the first sum is
		bounded by
		\( C_{s} h \mu^{2} h^{-1}(d + h)^{2 s - 3} \leq C_{s}(\mu/h)^{2}\, h\, (d + h)^{2 s - 2} \).
		The second term is estimated by~\equ{arccomparison}. This proves \equ{quadraturevalue}.
		
		For~\equ{quadraturepower}, we observe that if
		\( \lvert z - e_{j} \rvert \geq \eta_{0} h \) then
		\( (1 - r_{\mu}) \lvert z \cdot e_{j} \rvert \leq \mu^{2} \leq \frac{1}{4} \lvert z - e_{j} \rvert^{2} \)
		for \( k \) large, so that \equ{denominator} gives
		\( 1 - r_{\mu} z \cdot e_{j} \geq \frac{1}{4} \lvert z - e_{j} \rvert^{2} \). Since
		\( (1 - s)p = 1 + s \), we get
		\[
		B_{j}(z)^{p} \leq 4^{1 + s} \mu^{1 + s}\, \lvert z - e_{j} \rvert^{-2 - 2 s}, \qquad
		\mu^{1 + s} = (\mu^{1 - s})^{p} \leq C_{s}\, h^{p}.
		\]
		Then~\equ{positivesum} with \( q = 2 + 2 s \) gives~\equ{quadraturepower}.
		
		\medskip\noindent\textit{Step 3. Proof of~\equ{omitown}.}
		By symmetry we may take \( j = 1 \). For \( z \) in the support of \( \chi_{1} \) we have
		\( \lvert z - e_{1} \rvert \leq 4 \eta_{0} h \). Hence
		\( \lvert \theta_{z} \rvert \leq C \eta_{0} h \), \( d \leq 4 \eta_{0} h \) and
		\( \varrho \geq \frac{1}{2} \). Choosing \( \eta_{0} \) sufficiently small, we may also
		assume that \( \lvert \theta_{z} \rvert \leq \pi h/2 \). We perform the decomposition
		\be \label{omitowndecomposition}
		\begin{aligned}
			\sum_{\ell \neq 1} B_{\ell}(z) - \tau b(z)
			&= \sum_{\ell \neq 1} \Big(B_{\ell}(z) - \frac{\tau h}{H_{s}} K_{z}(\theta_{\ell}) \Big)
			+ \frac{\tau}{H_{s}} \Big(h \sum_{\ell \neq 1} K_{z}(\theta_{\ell})
			-\frac{1}{2 \pi} \sum_{\ell \neq 1} \int_{I_{\ell}} K_{z} \dd \theta \Big)\\
			& \quad - \frac{\tau}{2 \pi H_{s}} \int_{I_{1}} K_{z} \dd \theta = :A_{1} + A_{2} + A_{3},
		\end{aligned}
		\ee
		and we estimate the three terms separately. Set
		\( m_{\ell} = \min \{\ell - 1, k - \ell + 1\} \). For \( \ell \neq 1 \) the angular separation of \( \theta_{\ell} \) and \( \theta_{z} \) is at
		least \( 2 \pi hm_{\ell} - \pi h/2 \geq \pi hm_{\ell} \), so
		by~\equ{angulardistancecomparison},
		\[
		\lvert z - e_{\ell} \rvert \, \geq\, c\, h\, m_{\ell}, \qquad \ell \neq 1.
		\]
		
		\smallskip\noindent\textit{Estimate of \( A_{1} \).}
		By~\equ{tailreplacement} and the separation just stated,
		\[
		\lvert A_{1} \rvert \leq C_{s}\, h \mu^{2} \sum_{\ell \neq 1}\, \lvert z - e_{\ell} \rvert^{2 s - 4}
		\leq C_{s}\, h \mu^{2} h^{2 s - 4} \sum_{m = 1}^{\infty} m^{2 s - 4} \leq C_{s}\, \mu^{2} h^{2 s - 3},
		\]
		since \( 4 - 2 s > 1 \). In particular,
		\be \label{omitownA1}
		\lvert A_{1} \rvert \, \leq\, C_{s}\, h^{2 s - 1} \Big(\frac{\mu}{h} \Big)^{2} \, =\, o(h^{2 s - 1}) \ass k \to \infty.
		\ee
		
		\smallskip\noindent\textit{Estimate of \( A_{2} \).}
		For every \( \ell \neq 1 \) the kernel \( K_{z} \) is smooth on \( I_{\ell} \), and as in
		Step~2,
		\[
		\Big|hK_{z}(\theta_{\ell}) - \frac{1}{2 \pi} \int_{I_{\ell}} K_{z} \dd \theta \Big|
		\leq h \int_{I_{\ell}}\, \lvert K_{z}'(\theta) \rvert \dd \theta.
		\]
		Since \( \lvert \theta_{z} \rvert \leq \pi h/2 \), we have
		\( \operatorname{dist}_{S^{1}}(\theta, \theta_{z}) \geq \pi h/2 \) for
		\( \theta \notin I_{1} \). Using~\equ{angulardistancecomparison}, we obtain
		\[
		\int_{S^{1} \setminus I_{1}}\, \lvert K_{z}'(\theta) \rvert \dd \theta \leq
		C_{s} \int_{\pi h/2}^{\pi} r^{2 s - 3} \dd r \leq C_{s}\, h^{2 s - 2},
		\]
		and therefore
		\be \label{omitownA2}
		\lvert A_{2} \rvert \leq C_{s}\, h \int_{S^{1} \setminus I_{1}}\,
		\lvert K_{z}'(\theta) \rvert \dd \theta \leq C_{s}\, h^{2 s - 1}.
		\ee
		
		\smallskip\noindent\textit{Estimate of \( A_{3} \).}
		Since \( 2 s - 2 < 0 \), \equ{angulardistancecomparison} gives
		\( K_{z}(\theta) \leq C_{s} \lvert \theta - \theta_{z} \rvert^{2 s - 2} \) for
		\( \theta \in I_{1} \). Furthermore \( \lvert \theta_{z} \rvert \leq \pi h/2 \), and
		hence
		\[
		\int_{I_{1}} K_{z} \dd \theta \leq C_{s} \int_{-\pi h}^{\pi h}\, \lvert \theta - \theta_{z} \rvert^{2 s
			- 2} \dd \theta
		\leq C_{s} \int_{-2 \pi h}^{2 \pi h}\, \lvert r \rvert^{2 s - 2} \dd r = \frac{2 C_{s}}{2 s
			- 1}(2 \pi h)^{2 s - 1}.
		\]
		Here we used \( s > \frac{1}{2} \), which guarantees the integrability of the kernel
		along the equator. Therefore
		\be \label{omitownA3}
		\lvert A_{3} \rvert \, \leq\, C_{s}\, h^{2 s - 1}.
		\ee
		Combining~\equ{omitowndecomposition} with~\equ{omitownA1}, \equ{omitownA2}
		and~\equ{omitownA3}, we conclude that
		\[
		\Big| \sum_{\ell \neq 1} B_{\ell}(z) - \tau b(z) \Big| \leq C_{s}\, \big(h^{2 s - 1} + \mu^{2} h^{2 s
			- 3} \big)
		\leq C_{s}\, h^{2 s - 1}.
		\]
		Since \( \delta = 2 s - 1 \), this proves~\equ{omitown}.
		
		\medskip\noindent\textit{Step 4. Proof of~\equ{corefield}.} Writing \( \tau = \tau_{g} + \eta \), we obtain \( W_{g} - \tau b = V_{g} - \eta b \). In the support of \( \chi_{1} \) we have \( d \leq 4 \eta_{0} h \), so by~\equ{gcusp} and
		\equ{gwindow} we get \( \lvert V_{g} \rvert \leq C_{s}( \lvert g \rvert + d^{\delta}) \leq C_{s} h^{\delta} \). Recalling also that \( \lvert \eta \rvert \leq C_{s} h^{\delta + 1/8} = o(h^{\delta}) \) as \( k \to \infty \) and that \( 0 < b \leq 1 \), we conclude from
		\equ{omitown} that the first bound of~\equ{corefield} holds.
		
		For the derivative, recall the formula for \( B_{\ell} \). Differentiating on the sphere, with
		\( \nabla_{\Sph} \) the spherical gradient, gives
		\[
		\nabla_{\Sph} B_{\ell}(z) = (1 - s)\, \mu^{1 - s} r_{\mu}\,
		(1 - r_{\mu} z \cdot e_{\ell})^{s - 2}\, \nabla_{\Sph}(z \cdot e_{\ell}).
		\]
		Here we use that \( \lvert \nabla_{\Sph}(z \cdot e_{\ell}) \rvert = \sqrt{1 - (z \cdot e_{\ell})^{2}} \leq \lvert z - e_{\ell} \rvert \) and that, for \( \ell \neq 1 \), \( 1 - r_{\mu} z \cdot e_{\ell} \geq \frac{1}{4} \lvert z - e_{\ell} \rvert^{2} \). We deduce
		\[
		\lvert \nabla_{\Sph} B_{\ell}(z) \rvert \leq C_{s}\, \mu^{1 - s}\, \lvert z - e_{\ell} \rvert^{2 s - 3}
		\leq C_{s}\, h\, \lvert z - e_{\ell} \rvert^{2 s - 3}.
		\]
		Using again \( \lvert z - e_{\ell} \rvert \geq chm_{\ell} \) for \( \ell \neq 1 \), and
		\( 3 - 2 s > 1 \), we conclude that
		\[
		\sum_{\ell \neq 1}\, \lvert \nabla_{\Sph} B_{\ell}(z) \rvert \leq C_{s}\, h \sum_{\ell \neq 1}\,
		\lvert z - e_{\ell} \rvert^{2 s - 3}
		\leq C_{s}\, h^{2 s - 2} \sum_{m = 1}^{\infty} m^{2 s - 3} \leq C_{s}\, h^{2 s - 2}.
		\]
		Together with the uniform bound \( \norm{\nabla_{\Sph} W_{g}}_{\infty} \leq C_{s} \) in
		\equ{gcusp}, this gives the second estimate in~\equ{corefield}.
		
		\medskip\noindent\textit{Step 5. Proof of~\equ{singularsum}.}
		Since \( \lvert e_{j} - e_{1} \rvert = 2 \sin (\pi(j - 1)/k) \), the sum
		in~\equ{singularsum} equals \( \sum_{l = 1}^{k - 1} f(l/k) \), with
		\( f(t) = (2 \sin \pi t)^{2 s - 2} \). By the computation leading to~\equ{hm},
		\[
		\int_{0}^{1} f(t) \dd t \, =\, \frac{1}{\pi} \int_{0}^{\pi} (2 \sin u)^{2 s - 2} \dd u \, =\, H_{s}.
		\]
		Set
		\[
		f_\flat(t) \, =\, f(t) - (2 \pi)^{2 s - 2} \big\{t^{2 s - 2} + (1 - t)^{2 s - 2} \big\}.
		\]
		At \( t = 0 \) we have the expansion \( (2 \sin \pi t)^{2 s - 2} = (2 \pi t)^{2 s - 2}(1 + O(t^{2})) \). In particular \( f_\flat \) is bounded and \( f_\flat'(t) = O(t^{2 s - 1}) \) is
		integrable. By symmetry the same conclusion holds at \( t = 1 \). Hence \( f_\flat \)
		has bounded variation on \( [0, 1] \), and hence
		\[
		\sum_{l = 1}^{k - 1} f_\flat(l/k) = k \int_{0}^{1} f_\flat(t) \dd t + O_{s}(1)
		= kH_{s} - \frac{2(2 \pi)^{2 s - 2}}{2 s - 1}\, k + O_{s}(1) \ass k \to \infty.
		\]
		On the other hand, for \( 0 < 2 - 2 s < 1 \),
		\[
		\sum_{l = 1}^{k - 1} l^{2 s - 2} \, =\, \frac{k^{2 s - 1}}{2 s - 1} + \zeta(2 - 2 s) + O_{s}(k^{2 s - 2}) \ass k \to \infty.
		\]
		This formula follows by comparing each term with the integral of \( t^{2 s - 2} \) on the
		corresponding unit interval. The differences form a convergent series, and
		\( \sum_{l = 1}^{N} l^{2 s - 2} - N^{2 s - 1}/(2 s - 1) \) converges, with error
		\( O_{s}(N^{2 s - 2}) \), to the analytic continuation \( \zeta(2 - 2 s) \). The two sums agree, by symmetry. Thus
		\[
		\begin{aligned}
			(2 \pi)^{2 s - 2} &\sum_{l = 1}^{k - 1} \Big\{\Big(\frac{l}{k} \Big)^{2 s - 2} + \Big(1 -
			\frac{l}{k} \Big)^{2 s - 2} \Big\}= 2(2 \pi)^{2 s - 2} k^{2 - 2 s} \sum_{l = 1}^{k - 1} l^{2 s - 2}= \frac{2(2 \pi)^{2 s - 2}}{2 s - 1}\, k \\
			&\quad + 2(2 \pi)^{2 s - 2} \zeta(2 - 2 s)\, k^{2 - 2 s}
			+ O_{s}(1) \ass k \to \infty.
		\end{aligned}
		\]
		On adding, the two contributions of order \( k/(2 s - 1) \) disappear. Recalling that \( 2(2 \pi)^{2 s - 2} = 2^{2 s - 1} \pi^{2 s - 2} \), we get~\equ{singularsum}. To
		check the sign, take \( \sigma = 2 - 2 s \). For \( 0 < \sigma < 1 \) we have
		\[
		(1 - 2^{1 - \sigma}) \zeta(\sigma) \, =\, \sum_{n \geq 1} (-1)^{n - 1} n^{-\sigma} \, >\, 0.
		\]
		Since \( 1 - 2^{1 - \sigma} < 0 \), it follows that \( \zeta(\sigma) < 0 \).
	\end{proof}
	
	\begin{remark}\label{r1}
		The same bounds as~\equ{quadraturevalue} and~\equ{quadraturepower} hold for the
		derivatives with respect to \( \tau \), namely
		\[
		\lvert \pp_{\tau}(S_{\tau} - \tau b) \rvert \leq C_{s}\, h\, (d + h)^{2 s - 2}, \qquad
		\sum_{j}\, \lvert \pp_{\tau} B_{j, \tau}^{p} \rvert \leq C_{s}\, h^{p - 1}(d + h)^{-2 s - 1}
		\onn \operatorname{supp}(1 - \chi),
		\]
		and \( \sum_{l \neq j} \lvert \pp_{\tau} B_{l, \tau} \rvert \leq C_{s} \) on
		\( \operatorname{supp}\chi_{j} \). Indeed, by~\equ{mutau},
		\[
		\pp_{\tau}\, \log \mu = \frac{1}{(1 - s) \tau}, \qquad
		\pp_{\tau} r_{\mu} = -\frac{\mu\, \pp_{\tau} \mu}{r_{\mu}} = O_{s}(\mu^{2}) \ass k \to \infty.
		\]
		Since \( 1 - r_{\mu} z \cdot e_{j} \geq 1 - r_{\mu} \geq \mu^{2}/2 \) everywhere,
		\be \label{logderivative}
		\lvert \pp_{\tau}\, \log B_{j, \tau} \rvert
		= (1 - s) \Big|\pp_{\tau}\, \log \mu + \frac{(\pp_{\tau} r_{\mu})\, z \cdot e_{j}}{1 - r_{\mu} z
			\cdot e_{j}} \Big|
		\leq C_{s},
		\ee
		that is, \( \lvert \pp_{\tau} B_{j, \tau} \rvert \leq C_{s} B_{j, \tau} \) and
		\( \lvert \pp_{\tau} B_{j, \tau}^{p} \rvert \leq C_{s} B_{j, \tau}^{p} \) on the whole
		sphere. The second and third estimates follow on using~\equ{quadraturepower} and \equ{omitown}. To
		obtain the first, recall from the proof the expression \( B_{j, \tau} = \frac{\tau h}{H_{s}} \lvert z - e_{j} \rvert^{2 s - 2}(1 + \rho_{j, \tau})^{s - 1} \), where \( \lvert \rho_{j, \tau} \rvert + \lvert \pp_{\tau} \rho_{j, \tau} \rvert \leq C_{s} \mu^{2} \lvert z - e_{j} \rvert^{-2} \) provided \( \lvert z - e_{j} \rvert \geq \eta_{0} h \). Differentiating,
		\[
		\Big|\pp_{\tau} B_{j, \tau} - \frac{h}{H_{s}}\, \lvert z - e_{j} \rvert^{2 s - 2} \Big|
		\leq C_{s}\, h\, \mu^{2}\, \lvert z - e_{j} \rvert^{2 s - 4}.
		\]
		Since \( \pp_{\tau}(\tau b) = b \) and
		\( \frac{h}{H_{s}} \sum_{j} \lvert z - e_{j} \rvert^{2 s - 2} - b
		= \frac{1}{H_{s}} \big(h \sum_{j} K_{z}(\theta_{j}) - \frac{1}{2 \pi} \int_{0}^{2 \pi} K_{z} \big) \),
		Steps~1 and~2 of the proof give the first bound. These derivative estimates involve only
		the explicit bubble formulas.
	\end{remark}
	
	These estimates give the bounds
	\be \label{bubblesumbounds}
	\norm{S_{\tau}}_{\infty} \leq C_{s}\, h^{-1}, \qquad
	S_{\tau} \leq C_{s}\ \text{ on }\operatorname{supp}(1 - \chi), \qquad
	\sum_{l \neq j} B_{l} \leq C_{s}\ \text{ on }\operatorname{supp}\chi_{j}.
	\ee
	The last two inequalities follow from~\equ{quadraturevalue} and~\equ{omitown}, since
	\( 0 < b \leq1 \). For the first we also need the maximum of \( B_{j} \). As
	\( 1 - r_{\mu} \geq \mu^{2}/2 \), we have
	\( B_{j} \leq (2/\mu)^{1 - s} \leq C_{s} h^{-1} \).
	
	We also need a rate of convergence in \( L^{1} \). We have
	\be \label{polygonL1}
	\norm{S_{\tau} - \tau b}_{L^{1}(\Sph)} \, \leq\, C_{s}\, h.
	\ee
	In the coordinates \( (z_{3}, \theta) \) the area element is \( dA = dz_{3} \dd \theta \)
	and \( \lvert z_{3} \rvert \leq d \leq \sqrt{2}\, \lvert z_{3} \rvert \). Outside the
	cutoff balls we integrate~\equ{quadraturevalue} in \( z_{3} \). The contribution to the
	norm is bounded by
	\[
	C_{s}\, h \int_{0}^{1} (t + h)^{2 s - 2} \dd t \, \leq\, C_{s}\, h,
	\]
	since \( 2 - 2 s < 1 \). Inside the \( j \)th ball, \( \tau b \) and the sum of the
	bubbles other than \( B_{j} \) are bounded. The balls have total area
	\( O(kh^{2}) = O(h) \). It remains to integrate \( B_{j} \) on its own ball.
	By~\equ{ownbubblebound} and polar coordinates,
	\[
	\sum_{j} \int_{\operatorname{supp}\chi_{j}} B_{j} \dd A \leq C_{s}\, k\, h \int_{0}^{C\, h} r^{2 s
		- 1} \dd r
	\leq C_{s}\, h^{2 s} = C_{s}\, h^{1 + \delta}.
	\]
	Combining the three contributions proves~\equ{polygonL1}.
	
	\subsection{Solving the outer problem}\label{outerprobsol}
	
	We turn to the outer problem in~\equ{exactsplit},
	\[
	P \psi \, =\, (1 - \chi)S, \qquad \langle \psi \rangle_{E} \, =\, \eta,
	\]
	for fixed \( g \) satisfying~\equ{gwindow} and \( \vp \in \mathcal{X} \) such that
	\[
	\norm{\vp}_{*} \, \leq\, M\, h^{2 s},
	\]
	for some \( M > 0 \) to be chosen later. We refer to \eqref{nnorm-star} for the definition of the $\| \cdot \|_*$-norm.
	
	\begin{proposition}\label{oout}
		The outer problem in~\equ{exactsplit} has a solution
		\[
		(\psi, \eta) \, =\, \big(\psi(\vp), \eta(\vp) \big) \in X_{k} \times \R
		\]
		which is unique in the ball
		\be \label{psibound}
		\norm{\psi(\vp)}_{C^{\A}} + \lvert \eta(\vp) \rvert \, \leq\, M_{1}\, h^{\delta + 1/8},
		\ee
		for some \( \A \in (0, \frac{1}{2}) \), with \( M_{1} \) independent of \( M \). If
		\( \norm{\vp_{i}}_{*} \leq Mh^{2 s} \),
		\be \label{psilip}
		\norm{\psi(\vp_{1}) - \psi(\vp_{2})}_{C^{\A}} + \lvert \eta(\vp_{1}) - \eta(\vp_{2}) \rvert
		\leq C_{s}\, \norm{\vp_{1} - \vp_{2}}_{*}.
		\ee
	\end{proposition}
	
	\medskip\noindent
	To separate the error in the polygonal sum from the change in \( \tau \), set
	\be \label{Ddef}
	\DD_{\tau} = S_{\tau} - \tau b, \qquad
	\bb_{\tau} = \sum_{j} B_{j, \tau}^{p}, \qquad
	Q_{g} = p\, \gamma\, \lvert V_{g} \rvert^{p - 1}.
	\ee
	Since \( \tau = \tau_{g} + \eta \), we have \( \tau_{g} b = \tau b - \eta b \), and
	therefore
	\be \label{Wkdecomposition}
	W_{g} - S_{\tau} \, =\, V_{g} - \eta b - \DD_{\tau}.
	\ee
	Thus, away from the vertices, the approximation differs from \( V_{g} \) by the small
	change of coefficient \( \eta b \) and by the quadrature error \( \DD_{\tau} \).
	By~\equ{quadraturevalue}, the latter is small except at distance \( O(h) \) from the
	equator.
	
	At \( \eta = 0 \) the error of \( W_{g} - S_{\tau_{g}} \) is
	\[
	E_{0} := -P(W_{g} - S_{\tau_{g}}) + \gamma F(W_{g} - S_{\tau_{g}})
	= \gamma \Big\{F(W_{g} - S_{\tau_{g}}) - F(V_{g}) + \bb_{\tau_{g}} \Big\},
	\]
	because \( PW_{g} = \gamma F(V_{g}) \) and \( PB_{j} = \gamma B_{j}^{p} \).
	
	\begin{lemma}\label{outererror} There exists a constant \( C_{s} \) such that
		\be \label{pointwiseoutererror}
		\lvert (1 - \chi)E_{0}(z) \rvert \, \leq\, C_{s}\, h\, (d + h)^{p \delta - 1}, \quad d
		\, =\, \operatorname{dist}(z, E),
		\ee
		\be \label{sharpoutererror}
		\norm{(1 - \chi)E_{0}}_{4} \leq C_{s}\, \vartheta_{h}, \qquad
		\vartheta_{h} =
		\begin{cases}
			h^{p \delta + 1/4}, & p \delta < 3/4, \\
			h\, (1 + \lvert \log h \rvert)^{1/4}, & p \delta = 3/4, \\
			h, & p \delta > 3/4,
		\end{cases}
		\ee
		with
		\be \label{thetasmall}
		\vartheta_{h} \, \leq\, C_{s}\, h^{\delta + 1/4} \, =\, o(h^{\delta + 1/8}) \ass k \to \infty.
		\ee
		We also have
		\be \label{DouterL4}
		\norm{(1 - \chi) \DD_{\tau}}_{4} \leq C_{s}\, h^{\delta + 1/4},
		\quad
		\norm{(1 - \chi)\, \pp_{\tau} \DD_{\tau}}_{4} \leq C_{s}\, h^{\delta + 1/4},
		\ee
		\be \label{TderivativeL4}
		\norm{(1 - \chi)\, \pp_{\tau} \bb_{\tau}}_{4} \, \leq\, C_{s}\, \vartheta_{h},
		\ee
		and
		\be \label{chicoefficient}
		\norm{\chi\, Q_{g}}_{4} \, \leq\, C_{s}\, h^{(p - 1) \delta + 1/4}.
		\ee
	\end{lemma}
	
	\begin{proof}
		
		By~\equ{gcusp}
		and~\equ{gwindow} we have
		\[
		\lvert V_{g}(z) \rvert \leq C_{s}( \lvert g \rvert + d^{\delta}) \leq C_{s}(d + h)^{\delta}, \qquad d
		= \operatorname{dist}(z, E).
		\]
		On the other hand, on the support of \( 1 - \chi \), the quadrature estimate
		\equ{quadraturevalue} gives
		\[
		\lvert \DD_{\tau_{g}}(z) \rvert \leq C_{s}\, h\, (d + h)^{2 s - 2} = C_{s}\, h\, (d + h)^{\delta - 1}
		\leq C_{s}(d + h)^{\delta}.
		\]
		Thus, by~\equ{Wkdecomposition} and the mean value theorem,
		\[
		\lvert F(W_{g} - S_{\tau_{g}}) - F(V_{g}) \rvert \leq C_{s}\, \big( \lvert V_{g} \rvert +
		\lvert \DD_{\tau_{g}} \rvert \big)^{p - 1}\, \lvert \DD_{\tau_{g}} \rvert
		\leq C_{s}(d + h)^{(p - 1) \delta}\, h\, (d + h)^{\delta - 1} = C_{s}\, h\, (d + h)^{p \delta - 1}.
		\]
		To estimate the remaining term in \( E_{0} \) we use~\equ{quadraturepower}. Since
		\( (1 - s)(p - 2) = 3 s - 1 = (1 - s)2 s + (1 + s)(2 s - 1) \), we have
		$p - 2 \, =\, 2 s + p \delta,$
		and therefore
		\[
		h^{p - 1}(d + h)^{-2 s - 1} = h\, (d + h)^{p \delta - 1} \Big(\frac{h}{d + h} \Big)^{p - 2} \leq h\, (d
		+ h)^{p \delta - 1}.
		\]
		The preceding estimates give~\equ{pointwiseoutererror}. In the coordinates
		\( (z_{3}, \theta) \) we have \( dA = dz_{3} \dd \theta \) and
		\( \lvert z_{3} \rvert \leq d \leq \sqrt2\, \lvert z_{3} \rvert \). Hence, for a
		nonincreasing function \( G \),
		\( \int_{\Sph} G(d) \dd A \leq 4 \pi \int_{0}^{1} G(t) \dd t \). From
		\equ{pointwiseoutererror} we deduce
		\[
		\norm{(1 - \chi)E_{0}}_{4}^{4} \, \leq\, C_{s}\, h^{4} \int_{0}^{1} (t + h)^{4 p \delta - 4} \dd t.
		\]
		Direct calculation gives
		\[
		\int_{0}^{1} (t + h)^{4 p \delta - 4} \dd t \leq C_{s}
		\begin{cases}
			h^{4 p \delta - 3}, & p \delta < 3/4, \\
			1 + \lvert \log h \rvert, & p \delta = 3/4, \\
			1, & p \delta > 3/4.
		\end{cases}
		\]
		This gives~\equ{sharpoutererror}. Only the first case occurs for \( s \)
		in~\equ{range}. The three bounds are recorded here since the same integral also occurs
		for larger \( s \). For example, at \( s = 3/5 \) one has \( p = 4 \) and
		\( p \delta = 4/5 \). In each case \( \vartheta_{h}/h^{\delta + 1/4} \) is bounded for
		\( \delta \leq 1/5 \), which proves \equ{thetasmall}.
		
		By~\equ{quadraturevalue}, on the support of \( 1 - \chi \) we have
		\( \lvert \DD_{\tau} \rvert \leq C_{s} h(d + h)^{\delta - 1} \). Since
		\( 4 \delta - 4 < -1 \), integration in the normal variable gives
		\[
		\norm{(1 - \chi) \DD_{\tau}}_{4}^{4} \leq C_{s}\, h^{4} \int_{0}^{1} (t + h)^{4\, \delta - 4} \dd t
		\leq C_{s}\, h^{4\, \delta + 1}.
		\]
		This is the first estimate in~\equ{DouterL4}.
		By Remark~\ref{r1}, \( \lvert \pp_{\tau} \DD_{\tau} \rvert \)
		satisfies the same pointwise bound as \( \lvert \DD_{\tau} \rvert \), and
		\( \lvert \pp_{\tau} \bb_{\tau} \rvert \leq C_{s} \bb_{\tau} \leq C_{s} h(d + h)^{p \delta - 1} \)
		on the support of \( 1 - \chi \). Arguing as in the proofs of~\equ{DouterL4}
		and~\equ{sharpoutererror}, we obtain the second estimate in~\equ{DouterL4} and
		\equ{TderivativeL4}. Finally, on the support of \( \chi \) we have
		\( d \leq 4 \eta_{0} h \), hence \( \lvert V_{g} \rvert \leq C_{s} h^{\delta} \) and
		\( Q_{g} \leq C_{s} h^{(p - 1) \delta} \). The support of \( \chi \) is contained in the
		union of \( k = h^{-1} \) balls of radius \( O(h) \), so its measure is
		\( O(kh^{2}) = O(h) \). Hence \equ{chicoefficient}.
	\end{proof}
	
	\medskip\noindent
	For the fixed point argument we introduce the operator
	\[
	\LLL_{g}(\psi, \eta) \, =\, \Big((P - Q_{g}) \psi + Q_{g}\, b\, \eta, \ \langle \psi \rangle_{E}
	- \eta \Big).
	\]
	
	\begin{lemma}\label{outerinverseg}
		Fix \( 0 < \A < \frac{1}{2} \). Take \( k \) sufficiently large and \( g \) satisfying~\equ{gwindow}. Given \( f \in L^{4}(\Sph) \) in the class \( X_{k} \) and \( q \in \R \), there is a unique pair \( (\psi, \eta) \), with \( \psi \in C^{\A}(\Sph) \) in the class \( X_{k} \), satisfying \( \LLL_{g}(\psi, \eta) = (f, q) \). Moreover
		\be \label{perturbedouterinverse}
		\norm{\psi}_{C^{\A}} + \lvert \eta \rvert \, \leq\, C_{s}\, \big(\norm{f}_{4} + \lvert q \rvert \big),
		\ee
		with \( C_{s} \) independent of \( k \) and of \( g \).
	\end{lemma}
	
	\begin{proof}
		At \( g = 0 \) the inverse is provided by nondegeneracy of the broken profile: \( V_{0} = V_{s} \)
		and \( Q_{0} = p \gamma V_{s}^{p - 1} = Q_{\tau_{s}} \). With \( \tau = \tau_{s} \),
		Corollary~\ref{outerinverse} yields the inverse of \( \LLL_{0} \) on \( X_{k} \) and the
		estimate~\equ{coupledestimate} with a constant independent of \( k \).
		
		By~\equ{taug} and the fact that \( 0 < b \leq1 \) we have \( \norm{V_{g} - V_{s}}_{\infty} \leq C_{s} \lvert g \rvert \). Now \( p - 1 > 1 \), so on any bounded interval \( \lvert t \rvert^{p - 1} \) is Lipschitz and we get
		\[
		\norm{Q_{g} - Q_{0}}_{\infty} \, \leq\, C_{s}\, \lvert g \rvert \, \leq\, C_{s}\, \Lam h^{\delta}.
		\]
		Indeed \( \LLL_{g}(\psi, \eta) = \LLL_{0}(\psi, \eta) - \big((Q_{g} - Q_{0})(\psi - \eta b), 0 \big) \). The norm of the operator subtracted on the right is bounded by \( C_{s} \Lam h^{\delta} \)
		as a map from \( C^{\A} \times \R \) to \( L^{4} \times \R \). We therefore invert \( \LLL_{g} \)
		by a Neumann series, which gives \equ{perturbedouterinverse} for all large \( k \). Each operator preserves the symmetry class \( X_{k} \).
	\end{proof}
	
	\medskip\noindent
	Recall also that \( F(t) = \lvert t \rvert^{p - 1} t \) with \( p > 3 \), so that
	\( F'(t) = p \lvert t \rvert^{p - 1} \),
	\( F''(t) = p(p - 1) \lvert t \rvert^{p - 3} t \) and
	\( \lvert F'''(t) \rvert = p(p - 1)(p - 2) \lvert t \rvert^{p - 3} \) for \( t \neq 0 \).
	Writing \( N_{w}(v) = \int_{0}^{1} (1 - t)F''(w + tv)\, v^{2} \dd t \) and integrating
	along segments, we obtain, for all real numbers
	\( a, b, w, w_{1}, w_{2}, v, v_{1}, v_{2} \),
	\begin{align}
		\lvert F'(a) - F'(b) \rvert &\leq C_{p}\, ( \lvert a \rvert + \lvert b \rvert)^{p - 2}\, \lvert a
		- b \rvert, \label{taylorF}\\
		\lvert N_{w}(v) \rvert &\leq C_{p}\, ( \lvert w \rvert + \lvert v \rvert)^{p - 2}\,
		\lvert v \rvert^{2}, \label{taylorN}\\
		\lvert N_{w}(v_{1}) - N_{w}(v_{2}) \rvert &\leq C_{p}\, ( \lvert w \rvert + \lvert v_{1} \rvert +
		\lvert v_{2} \rvert)^{p - 2}( \lvert v_{1} \rvert + \lvert v_{2} \rvert)\, \lvert v_{1} - v_{2} \rvert,
		\label{taylorNlip}\\
		\lvert N_{w_{1}}(v) - N_{w_{2}}(v) \rvert &\leq C_{p}\, ( \lvert w_{1} \rvert + \lvert w_{2} \rvert +
		\lvert v \rvert)^{p - 3}\, \lvert v \rvert^{2}\, \lvert w_{1} - w_{2} \rvert.
		\label{taylorNw}
	\end{align}
	The last inequality uses
	\( \pp_{w} N_{w}(v) = F'(w + v) - F'(w) - F''(w)v = \int_{0}^{1} (1 - t)F'''(w + tv)\, v^{2} \dd t \),
	and \( p > 3 \).
	
	\medskip
	\noindent
	\begin{proof}[Proof of Proposition~\ref{oout}]
		We fix \( g \) as in~\equ{gwindow} and \( \vp \in \mathcal{X} \) and assume that
		\[
		\norm{\vp}_{*} \, \leq\, M\, h^{2 s},
		\]
		where \( M \) is a large number that will be fixed in Subsection~\ref{secinner},
		independently of \( k \). By \equ{transportbound} and the bubble sum bounds
		\equ{bubblesumbounds},
		\be \label{tails}
		\lvert \Phi \rvert \leq C_{s}\,  \norm{\vp}_{*}\ \text{ on }\operatorname{supp}(1 - \chi), \qquad
		\Big| \sum_{j \neq 1} \mathcal{H}^{0}_{j} \vp \Big|
		\leq C_{s}\,  \norm{\vp}_{*}\ \text{ on }\operatorname{supp}\chi_{1}.
		\ee
		In particular,
		\be \label{Phiouterbound}
		\norm{(1 - \chi) \Phi}_{\infty} \, \leq\, C_{s}\,  \norm{\vp}_{*} \, \leq\, C_{s}\, M\, h^{2 s}.
		\ee
		Since \( \Phi \) is linear in \( \vp \), for two inner inputs we also have
		\be \label{Phiouterlip}
		\norm{(1 - \chi)(\Phi_{1} - \Phi_{2})}_{\infty} \, \leq\, C_{s}\, \norm{\vp_{1} - \vp_{2}}_{*}.
		\ee
		
		By~\equ{Wkdecomposition} we can write the right-hand side of the outer equation in the
		form
		\[
		S \, =\, \gamma \Big\{F \big(V_{g} - \eta b - \DD_{\tau} + \Phi + \psi \big) - F(V_{g}) + \bb_{\tau} \Big\}.
		\]
		Its linear part in \( (\psi, \eta) \) is \( Q_{g}(\psi - \eta b) \), with \( Q_{g} \) as
		in \equ{Ddef}. Transferring this term to the left, we can write the outer equation and the scalar condition in
		the form
		\be \label{outerexact}
		(P - Q_{g}) \psi + Q_{g}\, b\, \eta \, =\, \rR(\vp, \psi, \eta), \qquad
		\langle \psi \rangle_{E} - \eta \, =\, 0,
		\ee
		where
		\be \label{outerremainder}
		\rR(\vp, \psi, \eta) = \gamma(1 - \chi) \Big\{F \big(V_{g} - \DD_{\tau} + \Phi + \psi - \eta b \big)
		-F(V_{g}) + \bb_{\tau} \Big\} - Q_{g}(\psi - \eta b).
		\ee
		Here we take \( \tau = \tau_{g} + \eta \) in both \( \DD_{\tau} \) and \( \bb_{\tau} \). The
		arguments of \( F \) in~\equ{outerremainder} are uniformly bounded on the support of \( 1 - \chi \). This follows from \equ{bubblesumbounds}, \equ{tails} and the bound \( 0 < b \leq 1 \). We assume \( \norm{\psi}_{\infty} + \lvert \eta \rvert \leq 1 \).
		
		First, note that
		\[
		\rR(\vp, 0, 0) = (1 - \chi)E_{0}
		+ \gamma(1 - \chi) \Big\{F \big(V_{g} - \DD_{\tau_{g}} + \Phi \big) - F \big(V_{g}
		- \DD_{\tau_{g}} \big) \Big\}.
		\]
		On the support of \( 1 - \chi \) the two values at which we evaluate \( F \) stay in a fixed
		bounded interval. The mean value theorem, together with \equ{sharpoutererror},
		\equ{thetasmall} and~\equ{Phiouterbound}, gives
		\be \label{outeratzero}
		\norm{\rR(\vp, 0, 0)}_{4} \, \leq\, C_{s}(\vartheta_{h} +  \norm{\vp}_{*}) \, \leq\, C_{s}(h^{\delta + 1/8} +  \norm{\vp}_{*}).
		\ee
		We estimate next the variation with the exterior variables. Let
		\( (\psi_{i}, \eta_{i}) \), \( i = 1, 2 \), be two pairs and write
		\[
		\tau_{i} = \tau_{g} + \eta_{i}, \qquad q_{i} = \psi_{i} - \eta_{i} b, \qquad
		X_{i} = V_{g} - \DD_{\tau_{i}} + \Phi + q_{i}.
		\]
		We also write \( \Delta \psi = \psi_{1} - \psi_{2} \),
		\( \Delta \eta = \eta_{1} - \eta_{2} \), \( \Delta q = q_{1} - q_{2} \). By the mean
		value theorem,
		\[
		\gamma \big(F(X_{1}) - F(X_{2}) \big) = Q_{12}\, (X_{1} - X_{2}), \qquad
		Q_{12} = \gamma \int_{0}^{1} F'\big(X_{2} + t(X_{1} - X_{2}) \big) \dd t.
		\]
		Since \( X_{1} - X_{2} = \Delta q - (\DD_{\tau_{1}} - \DD_{\tau_{2}}) \), subtracting the
		two expressions in~\equ{outerremainder} gives
		\[
		\begin{aligned}
			\rR(\vp, \psi_{1}, \eta_{1}) - \rR(\vp, \psi_{2}, \eta_{2})
			&= (1 - \chi) \big(Q_{12} - Q_{g} \big) \Delta q - \chi\, Q_{g}\, \Delta q\\
			& \quad - (1 - \chi)\, Q_{12}\, \big(\DD_{\tau_{1}} - \DD_{\tau_{2}} \big)
			+ \gamma(1 - \chi) \big(\bb_{\tau_{1}} - \bb_{\tau_{2}} \big).
		\end{aligned}
		\]
		We estimate the four terms on the right-hand side separately. Since
		\( X_{i} - V_{g} = -\DD_{\tau_{i}} + \Phi + q_{i} \), \equ{taylorF}, \equ{DouterL4}
		and~\equ{Phiouterbound} yield
		\[
		\big\|(1 - \chi) \big(Q_{12} - Q_{g} \big) \big\|_{4} \leq C_{s}\, \Big\{h^{\delta + 1/4} +  \norm{\vp}_{*}
		+ \sum_{i = 1, 2} \big(\norm{\psi_{i}}_{\infty} + \lvert \eta_{i} \rvert \big) \Big\}.
		\]
		Since
		\( \norm{\Delta q}_{\infty} \leq \norm{\Delta \psi}_{\infty} + \lvert \Delta \eta \rvert \),
		this gives the required estimate for the first term. For the cutoff contribution we
		deduce from~\equ{chicoefficient} that
		\[
		\norm{\chi\, Q_{g}\, \Delta q}_{4} \leq C_{s}\, h^{(p - 1) \delta
			+ 1/4} \big(\norm{\Delta \psi}_{\infty} + \lvert \Delta \eta \rvert \big).
		\]
		For the third term the second estimate in~\equ{DouterL4} gives
		\[
		\norm{(1 - \chi)(\DD_{\tau_{1}} - \DD_{\tau_{2}})}_{4} \leq \lvert \Delta \eta \rvert
		\sup_{\tau}\, \norm{(1 - \chi) \pp_{\tau} \DD_{\tau}}_{4} \leq C_{s}\, h^{\delta + 1/4}\,
		\lvert \Delta \eta \rvert.
		\]
		Since \( Q_{12} \) is uniformly bounded on the support of \( 1 - \chi \), this gives
		\( \norm{(1 - \chi)Q_{12}(\DD_{\tau_{1}} - \DD_{\tau_{2}})}_{4} \leq C_{s} h^{\delta + 1/4} \lvert \Delta \eta \rvert \).
		Finally, by~\equ{TderivativeL4},
		\[
		\norm{(1 - \chi)(\bb_{\tau_{1}} - \bb_{\tau_{2}})}_{4} \, \leq\, C_{s}\, \vartheta_{h}\,
		\lvert \Delta \eta \rvert.
		\]
		Combining these estimates, and noting that
		\( h^{\delta + 1/4} + h^{(p - 1) \delta + 1/4} + \vartheta_{h} \leq C_{s} h^{1/8} \), we
		conclude that
		\be \label{outermaplip}
		\begin{aligned}
			\|\rR(\vp, \psi_{1}, \eta_{1}) - \rR(\vp, \psi_{2}, \eta_{2})\|_{4}
			&\leq C_{s}\, \Big\{h^{1/8} +  \norm{\vp}_{*}+ \sum_{i = 1, 2} \big(\norm{\psi_{i}}_{\infty} +
			\lvert \eta_{i} \rvert \big) \Big\}\\
			& \quad \times \big(\norm{\psi_{1} - \psi_{2}}_{\infty} + \lvert \eta_{1} - \eta_{2} \rvert \big).
		\end{aligned}
		\ee
		Taking \( (\psi_{2}, \eta_{2}) = (0, 0) \) in~\equ{outermaplip}, and using
		\equ{outeratzero}, we also obtain
		\be \label{outermapbound}
		\norm{\rR(\vp, \psi, \eta)}_{4} \leq C_{s}\, \Big\{h^{\delta + 1/8} +  \norm{\vp}_{*} + h^{1/8} \big(\norm{\psi}_{\infty} +
		\lvert \eta \rvert \big)
		+ \big( \norm{\vp}_{*} + \norm{\psi}_{\infty} + \lvert \eta \rvert \big) \big(\norm{\psi}_{\infty} +
		\lvert \eta \rvert \big) \Big\}.
		\ee
		
		\medskip\noindent
		We define the map
		\[
		\OO_{\vp}(\psi, \eta) \, =\, \LLL_{g}^{-1} \big(\rR(\vp, \psi, \eta),\, 0 \big)
		\]
		on the ball
		\[
		\bb_{h^{\delta + 1/8}} = \Big\{(\psi, \eta)\ :\ \psi \in C^{\A}(\Sph) \cap X_{k}, \
		\norm{\psi}_{C^{\A}} + \lvert \eta \rvert \leq M_{1} h^{\delta + 1/8} \Big\}.
		\]
		The right-hand side \( \rR(\vp, \psi, \eta) \) belongs to the class \( X_{k} \), since
		all the functions involved do. By~\equ{outermapbound} and
		\equ{perturbedouterinverse}, for \( (\psi, \eta) \in \bb_{h^{\delta + 1/8}} \),
		\[
		\begin{aligned}
			\norm{\psi'}_{C^{\A}} + \lvert \eta' \rvert &\leq C_{*} \big(h^{\delta + 1/8} + Mh^{2 s} \big)\\
			&\quad + C_{s}\, \big\{M_{1} h^{\delta + 1/4} + (Mh^{2 s} + M_{1} h^{\delta + 1/8})M_{1} h^{\delta + 1/8} \big\},
			\qquad (\psi', \eta') = \OO_{\vp}(\psi, \eta),
		\end{aligned}
		\]
		where \( C_{*} \) depends only on \( s \). We choose \( M_{1} = 2 C_{*} \). Recalling
		that \( h^{2 s} = o(h^{\delta + 1/8}) \) and \( h^{\delta + 1/8} \to 0 \) as \( k \to \infty \), we see that \( \OO_{\vp} \) maps \( \bb_{h^{\delta + 1/8}} \)
		into itself for \( k \) sufficiently large, once \( M \) has been fixed. Moreover,
		by~\equ{outermaplip} and \equ{perturbedouterinverse}, the Lipschitz constant of
		\( \OO_{\vp} \) on \( \bb_{h^{\delta + 1/8}} \) is bounded by
		\[
		C_{s}\, \big(h^{1/8} + Mh^{2 s} + 2 M_{1} h^{\delta + 1/8} \big) \, =\, o(1) \ass k \to \infty.
		\]
		For large \( k \) the map \( \OO_{\vp} \) is therefore a contraction on \( \bb_{h^{\delta + 1/8}} \).
		Let us write its unique fixed point as
		\[
		(\psi, \eta) \, =\, \big(\psi(\vp), \eta(\vp) \big).
		\]
		By construction, this pair solves the outer equation in \equ{exactsplit}.
		
		\medskip\noindent
		To estimate the dependence on \( \vp \), let \( \norm{\vp_{i}}_{*} \leq Mh^{2 s} \) and
		write \( (\psi_{i}, \eta_{i}) = (\psi(\vp_{i}), \eta(\vp_{i})) \), \( i = 1, 2 \). We
		subtract the two outer equations. In subtracting the remainders we change \( (\psi, \eta) \) first, keeping the other variables
		fixed, and then change \( \vp \). More precisely we write
		\[
		\rR(\vp_{1}, \psi_{1}, \eta_{1}) - \rR(\vp_{2}, \psi_{2}, \eta_{2})
		= \big[\rR(\vp_{1}, \psi_{1}, \eta_{1}) - \rR(\vp_{1}, \psi_{2}, \eta_{2}) \big]
		+ \big[\rR(\vp_{1}, \psi_{2}, \eta_{2}) - \rR(\vp_{2}, \psi_{2}, \eta_{2}) \big].
		\]
		We use~\equ{outermaplip} for the first difference. In the second the only change is that of \( \Phi \) in~\equ{outerremainder}, so by the mean value theorem and~\equ{Phiouterlip} we get
		\[
		\|\rR(\vp_{1}, \psi_{2}, \eta_{2}) - \rR(\vp_{2}, \psi_{2}, \eta_{2})\|_{4}
		\leq C_{s}\, \norm{(1 - \chi)(\Phi_{1} - \Phi_{2})}_{\infty} \leq C_{s}\, \norm{\vp_{1} - \vp_{2}}_{*}.
		\]
		Applying~\equ{perturbedouterinverse}, we obtain
		\[
		\norm{\psi_{1} - \psi_{2}}_{C^{\A}} + \lvert \eta_{1} - \eta_{2} \rvert \leq o(1) \big(\norm{\psi_{1}
			- \psi_{2}}_{C^{\A}} + \lvert \eta_{1} - \eta_{2} \rvert \big)
		+ C_{s}\, \norm{\vp_{1} - \vp_{2}}_{*} \ass k \to \infty.
		\]
		We absorb the first term to obtain \equ{psilip}. The constant in~\equ{psilip} need not be
		small. The small factor in the inner contraction comes from the rescaling of the outer
		correction. Indeed \( \epsilon_{0}^{1 - s} U(\epsilon_{0} Y) \leq C_{s} h \), whence \( \epsilon_{0}^{1 - s} \norm{\psi(\vp)}_{\infty} \leq C_{s}\, h^{2 s + 1/8} = o(h^{2 s}) \ass k \to \infty \). There is no need to differentiate \( \vp \). In the maps \( \mathcal{H}^{0}_{j} \) the scale \( \epsilon_{0} \) is fixed, so a change of \( \eta \) leaves \( \Phi \) unchanged.
		
	\end{proof}
	
	We also need an energy bound for \( \psi \).
	
	\begin{remark}
		At a fixed point~\equ{outerexact} reads \( P \psi = Q_{g}(\psi - \eta b) + \rR(\vp, \psi, \eta) \). By \equ{psibound} and \equ{outermapbound}, since \( Q_{g} \) and \( b \) are uniformly
		bounded, we have \( \norm{P \psi}_{4} \leq C_{s} h^{\delta + 1/8} \). Writing \( f = P \psi \) and using the spectral
		representation of \( P^{-1} \), we have
		\[
		\norm{\psi}_{H^{s}(P)}^{2} \, =\, \int_{\Sph} f\, P^{-1} f \dd A \, \leq\, \gamma^{-1}\,
		\norm{f}_{L^{2}(\Sph)}^{2},
		\]
		since the smallest eigenvalue of \( P \) is \( \nu_{0} = \gamma \), by \equ{spectrum}. As
		\( \Sph \) has finite measure, we conclude that
		\be \label{outerenergy}
		\norm{\psi}_{H^{s}(P)} \, \leq\, C_{s}\, \norm{P \psi}_{4} \, \leq\, C_{s}\, h^{\delta + 1/8}.
		\ee
	\end{remark}
	
	\subsection{The inner problem}\label{secinner}
	
	We substitute the outer solution \( (\psi, \eta) = (\psi(\vp), \eta(\vp)) \) into the
	inner equation in~\equ{exactsplit}, with \( j = 1 \).
	
	\begin{proposition}\label{iinner}
		Fix \( g \) as in~\equ{gwindow}. Let \( (\psi, \eta) = (\psi(\vp), \eta(\vp)) \) be
		given by Proposition~\ref{oout}. For some \( M > 0 \) the inner equation in~\equ{exactsplit}
		has a unique solution \( \vp \in \mathcal{X} \) satisfying
		\[
		\norm{\vp}_{*} \, \leq\, M h^{2 s}.
		\]
		
	\end{proposition}
	
	Throughout this subsection we rescale with \( \epsilon_{0} \) as in
	\equ{referenceepsilon} and take \( \tau = \tau_{g} + \eta(\vp) \).
	
	\medskip\noindent
	Put
	\[
	\la \, =\, \frac{\epsilon(\tau_{g} + \eta)}{\epsilon_{0}}, \qquad
	U_{\la}(Y) \, =\, \la^{s - 1} U \Big(\frac{Y}{\la} \Big).
	\]
	By~\equ{chartbubble} with \( \epsilon = \epsilon(\tau) \),
	\be \label{actualbubble}
	\epsilon_{0}^{1 - s} U(\epsilon_{0} Y)\, B_{1, \tau}(\sigma_{1}(\epsilon_{0} Y)) \, =\, U_{\la}(Y).
	\ee
	The boundedness of \( \pp_{\tau} \log \epsilon(\tau) = \pp_{\tau} \log \mu + O_{s}(\mu^{2}) \)
	implies \( \lvert \la - 1 \rvert \leq C_{s} \lvert \eta \rvert \). We also have the identities
	\( U_{\la}/U = \big(\la(1 + \lvert Y \rvert^{2})/(\la^{2} + \lvert Y \rvert^{2}) \big)^{1 - s} \) and \( \pp_{\la} U_{\la}(Y) = -\la^{s - 2} Z_{0}(Y/\la) \). Thus for \( \la \) close to one,
	\be \label{lambdabounds}
	\lvert U_{\la} - U \rvert \leq C_{s}\, \lvert \la - 1 \rvert\, U \leq C_{s}\, \lvert \eta \rvert\, U,
	\qquad
	\lvert \pp_{\la} U_{\la} \rvert \leq C_{s}\, U.
	\ee
	Thus \( \eta \) changes the scale of the explicit bubble alone. The argument \( Y \) of
	\( \vp \) stays fixed.
	
	Let
	\( \widehat{\chi}(Y) = \chi_{1}(\sigma_{1}(\epsilon_{0} Y)) = \chi_{0}(\epsilon_{0} Y) \).
	Then
	\[
	\operatorname{supp}\widehat{\chi} \subset B_{R}, \qquad
	\widehat{\chi} = 1\ \text{ in } B_{R/2}, \qquad R = \frac{2 \eta_{0} h}{\epsilon_{0}}.
	\]
	By~\equ{eps0size}, \( R^{2 - 2 s} \approx _{s} h^{2 - 2 s} h^{-2} \), that is,
	\be \label{Rsize}
	R \, \to\, \infty, \qquad R^{2 s - 2} \, \approx\, _{s} h^{2 s}, \qquad R^{4 s} \approx _{s} h^{2 s(1 - p)} \ass k \to \infty,
	\ee
	where the last relation follows from \( (2 - 2 s)(p - 1) = 4 s \). In particular, since
	\( U(Y) \approx _{s}(1 + \lvert Y \rvert)^{2 s - 2} \),
	\be \label{innerUlower}
	U(Y) \geq C_{s}^{-1} h^{2 s}\ \text{ on }\operatorname{supp}\widehat{\chi}, \qquad
	U(Y) \leq C_{s}\, h^{2 s}\ \text{ on }\operatorname{supp}(1 - \widehat{\chi}).
	\ee
	
	In the first chart we rescale the approximate solution. Define
	\be \label{V1definition}
	V_{1}(Y) = \epsilon_{0}^{1 - s} U(\epsilon_{0} Y) \Big[W_{g}
	- \sum_{j \neq 1} B_{j, \tau} \Big](\sigma_{1}(\epsilon_{0} Y)).
	\ee
	In view of~\equ{actualbubble}, applying~\equ{functionrescaling} to \( W_{g} - S_{\tau} \) gives
	\be \label{innerapprox}
	\widehat{W_{g} - S_{\tau}} \, =\, -U_{\la} + V_{1}.
	\ee
	Recalling that \( \epsilon_{0}^{1 - s} U(\epsilon_{0} Y) \leq 2^{1 - s} \epsilon_{0}^{1 - s} \leq C_{s} h \), we deduce from the first inequality in~\equ{corefield} and
	from~\equ{innerUlower} that
	\be \label{V1bound}
	\lvert V_{1} \rvert \leq C_{s}\, h^{1 + \delta} = C_{s}\, h^{2 s} \leq C_{s}\, U
	\qquad \text{on }\operatorname{supp}\widehat{\chi}.
	\ee
	This last bound will allow us to apply the inverse in the inner variables.
	
	\medskip\noindent
	The linear operator to be inverted in the inner variables is
	\be \label{inneroperator}
	L_{0} = (-\Delta)^{s} - p\, \gamma\, U^{p - 1} \qquad \text{in }\R^{2}.
	\ee
	Its bounded kernel consists of the linear combinations of \( \pp_{Y_{1}} U \), \( \pp_{Y_{2}} U \) and \( Z_{0} \), by~\cite{DDS}. We have explicitly
	\be \label{Z0formula}
	Z_{0}(Y) = (1 - s)\, U(Y)\, \frac{1 - \lvert Y \rvert^{2}}{1 + \lvert Y \rvert^{2}}, \qquad
	\lvert Z_{0} \rvert \leq (1 - s)\, U.
	\ee
	For functions even in \( Y_{1} \) and \( Y_{2} \) the two translations drop out, since \( \pp_{Y_{i}} U \) is odd in \( Y_{i} \). In this chart \( Y_{2} \mapsto - Y_{2} \) corresponds to Kelvin inversion and leaves \( Z_{0} \)
	invariant. We project out the dilation mode and in the end choose \( g \) so that the projection
	coefficient vanishes. In the computations involving projections and in Appendix~\ref{appe1} we
	use the shorter notation \( Z = Z_{0} \).
	
	On the right-hand side in \( \R^{2} \) we take the norm
	\be \label{commonsourcenorm}
	\norm{f}_{**} \, =\, \operatorname*{ess\,sup}_{Y \in \R^{2}}(1 + \lvert Y \rvert)^{4 s}\, \lvert f(Y) \rvert.
	\ee
	The following elementary weight inequalities will be used
	\be \label{innerweightrules}
	\begin{aligned}
		(1 + \lvert Y \rvert)^{4 s} U^{p - 1}& \approx _{s} 1, \qquad
		(1 + \lvert Y \rvert)^{4 s} U^{p} \approx _{s}(1 + \lvert Y \rvert)^{2 s - 2}, \qquad \\
		(1 + \lvert Y \rvert)^{4 s}&U^{p - 2} \approx _{s}(1 + \lvert Y \rvert)^{2 - 2 s}.
	\end{aligned}
	\ee
	We will use them repeatedly. In particular, by~\equ{Rsize},
	\( (1 + \lvert Y \rvert)^{4 s} U^{p - 2} \leq C_{s}\, h^{-2 s} \) on
	\( \operatorname{supp}\widehat{\chi} \). Also, by~\equ{Z0formula},
	\( (1 + \lvert Y \rvert)^{-4 s} \lvert Z_{0} \rvert \leq C_{s}(1 + \lvert Y \rvert)^{-2 - 2 s} \),
	which is integrable. Hence
	\be \label{pairingbound}
	\int_{\R^{2}}\, \lvert f\, Z_{0} \rvert \dd Y \, \leq\, C_{s}\, \norm{f}_{**}.
	\ee
	
	\begin{lemma}\label{innerinverse}
		Let \( f \) be even in \( Y_{1} \) and in \( Y_{2} \), with \( \norm{f}_{**} < \infty \).
		Then there exists a unique pair \( (\vp, c) \), with \( \vp \in \mathcal{X} \),
		satisfying
		\be \label{projectedinverse}
		L_{0} \vp \, =\, f + c\, U^{p - 1} Z_{0}, \qquad \int_{\R^{2}} U^{p - 1} Z_{0}\, \vp \, =\, 0.
		\ee
		Furthermore there exists \( C_{s} > 0 \) such that
		\be \label{innerinversebound}
		\norm{\vp}_{*} + \norm{\vp}_{\dot{H}^{s}} + \lvert c \rvert \, \leq\, C_{s}\, \norm{f}_{**},
		\ee
		and the coefficient is
		\be \label{innerc}
		c \, =\, -\frac{\int_{\R^{2}} f\, Z_{0}}{\int_{\R^{2}} U^{p - 1} Z_{0}^{2}}.
		\ee
		For \( L_{0} + q \) the same holds with \( f - q\vp \) replacing \( f \) in~\equ{innerc}, provided
		\( q \) is even in \( Y_{1} \) and \( Y_{2} \) and
		\( \sup_{\vp \neq 0} \norm{q \vp}_{**}/\norm{\vp}_{*} \) is small.
	\end{lemma}
	
	We give the proof in Appendix~\ref{appe1}.
	
	\begin{proof}[Proof of Proposition~\ref{iinner}]
		By~\equ{innerapprox}, the approximation \( W_{k} = W_{g} - S_{\tau} \) becomes
		\( -U_{\la} + V_{1} \) in the inner variable, and \( \Phi + \psi \) becomes
		\( \vp + V_{2} \), where
		\[
		V_{2}(Y) = \epsilon_{0}^{1 - s} U(\epsilon_{0} Y) \Big[\psi
		+ \sum_{j \neq 1} \mathcal{H}^{0}_{j} \vp \Big]
		(\sigma_{1}(\epsilon_{0} Y)).
		\]
		Indeed \( \widehat{\mathcal{H}^{0}_{1} \vp} = \vp \). By conformal covariance, and since
		the rescalings commute with the nonlinearity \( F \), the rescaled error~\equ{errordef}
		is given by the exact formula
		\be \label{innererrorformula}
		\gamma^{-1} \wt{E} = F(-U_{\la} + V_{1}) + U_{\la}^{p} + \sum_{j \neq 1} \wt{B_{j, \tau}^{p}}
		-\epsilon_{0}^{s + 1} U(\epsilon_{0} Y)^{p}\, F \big(V_{g}(\sigma_{1}(\epsilon_{0} Y)) \big).
		\ee
		Note that the main bubble is taken at its actual scale, by \equ{actualbubble}. Hence
		\( F(-U_{\la}) + U_{\la}^{p} = 0 \) identically, for every \( \la \). Since
		\( \wt{J^{0}_{1}} = U^{p - 1} Z_{0} \), the inner equation in~\equ{exactsplit} takes the
		form
		\be \label{innerexact}
		(L_{0} + q_{k}) \vp = \widehat{\chi}\, \wt{E} + p\, \gamma\, \widehat{\chi}\, | - U_{\la} + V_{1}|^{p
			- 1} V_{2}
		+ \gamma\, \widehat{\chi}\, N_{-U_{\la} + V_{1}}(\vp + V_{2}) + c\, U^{p - 1} Z_{0},
		\ee
		where
		\[
		q_{k} \, =\, p\, \gamma \Big[U^{p - 1} - \widehat{\chi}\, | - U_{\la} + V_{1}|^{p - 1} \Big].
		\]
		We impose the normalization \( \int_{\R^{2}} U^{p - 1} Z_{0}\, \vp = 0 \), and we solve
		the inner equation in the space \( \mathcal{X} \), see~\equ{defmathcalX}.
		
		By~\equ{lambdabounds}, \equ{V1bound} and~\equ{innerUlower},
		\be \label{wbound}
		\lvert w \rvert \leq C_{s}\, U \qquad \text{on }\operatorname{supp}\widehat{\chi}, \quad \text{where}
		\quad w = -U_{\la} + V_{1}.
		\ee
		
		The mean value theorem and \equ{V1bound} give, on the support of \( \widehat{\chi} \),
		\[
		\big|F(-U_{\la} + V_{1}) + U_{\la}^{p} \big| \leq C_{s}\, (U_{\la} + \lvert V_{1} \rvert)^{p - 1}\,
		\lvert V_{1} \rvert
		\leq C_{s}\, h^{2 s}\, U^{p - 1}.
		\]
		By~\equ{innerweightrules}, the weighted norm of this term is at most \( C_{s} h^{2 s} \).
		For the other bubbles we argue as in Step~3 of the proof of Lemma~\ref{quadrature}. For
		\( z \) in the support of \( \chi_{1} \) and \( j \neq 1 \), we have
		\( \lvert z - e_{j} \rvert \geq c\, hm_{j} \), and hence
		\[
		B_{j, \tau}(z) \, \leq\, C_{s}\, h\, \lvert z - e_{j} \rvert^{2 s - 2} \, \leq\, C_{s}\, h^{\delta} m_{j}^{-(2
			- 2 s)}.
		\]
		Since \( p(2 - 2 s) = 2 + 2 s > 1 \), it follows that
		\[
		\sum_{j \neq 1} B_{j, \tau}(z)^{p} \leq C_{s}\, h^{p \delta} \sum_{m = 1}^{\infty} m^{-p(2 - 2 s)}
		\leq C_{s}\, h^{p \delta}.
		\]
		Rescaling, and using
		\( \epsilon_{0}^{s + 1} = (\epsilon_{0}^{1 - s})^{p} \leq C_{s} h^{p} \),
		\( \sum_{j \neq 1} \wt{B_{j, \tau}^{p}} \leq C_{s}\, \epsilon_{0}^{s + 1} h^{p \delta} \leq C_{s}\, h^{p(1 + \delta)} = C_{s}\, h^{2 sp}. \)
		Similarly, since \( \lvert V_{g} \rvert \leq C_{s} h^{\delta} \) on the support of
		\( \chi_{1} \), the last term in~\equ{innererrorformula} is bounded by
		\( C_{s} h^{2 sp} \). On \( B_{R} \), the weighted norm of these two terms is at most
		\( C_{s} h^{2 sp} R^{4 s} \leq C_{s} h^{2 s} \), by~\equ{Rsize}. We conclude that
		\be \label{innererrorbound}
		\norm{\widehat{\chi}\, \wt{E}}_{**} \, \leq\, C_{s}\, h^{2 s}.
		\ee
		
		\medskip\noindent
		We now write
		\[
		(p\, \gamma)^{-1} q_{k} = (1 - \widehat{\chi})\, U^{p - 1} + \widehat{\chi}\, \big(U^{p - 1}
		- U_{\la}^{p - 1} \big)
		+ \widehat{\chi}\, \big(U_{\la}^{p - 1} - | - U_{\la} + V_{1}|^{p - 1} \big).
		\]
		Consider the product of each of these terms with \( \vp \). For the first,
		\equ{innerweightrules} and~\equ{Rsize} give the following bound for the weighted norm
		\[
		C_{s} \sup_{\lvert Y \rvert \geq R/2}(1 + \lvert Y \rvert)^{4 s} U^{p}\, \norm{\vp}_{*}
		\leq C_{s}\, R^{2 s - 2}\, \norm{\vp}_{*} \leq C_{s}\, h^{2 s}\, \norm{\vp}_{*}.
		\]
		For the second, use \( \lvert U_{\la}^{p - 1} - U^{p - 1} \rvert
		\leq C_{s} \lvert \eta \rvert U^{p - 1} \), by~\equ{lambdabounds}, and obtain
		\( C_{s} \lvert \eta \rvert \norm{\vp}_{*} \). For the last term we recall that
		\( \lvert t \rvert^{p - 1} = F'(t)/p \). By~\equ{taylorF}, \equ{V1bound}
		and~\equ{wbound},
		\[
		\big|U_{\la}^{p - 1} - | - U_{\la} + V_{1}|^{p - 1} \big| \leq C_{s}\, U^{p - 2}\, \lvert V_{1} \rvert
		\leq C_{s}\, h^{2 s}\, U^{p - 2}
		\]
		on the support of \( \widehat{\chi} \). Since
		\( \lvert \vp \rvert \leq \norm{\vp}_{*}\, U \), this last contribution is bounded by
		\( C_{s} h^{2 s}\, \norm{\vp}_{*} \) in the weighted norm. Combining these estimates, we
		obtain
		\be \label{qbound}
		\norm{q_{k} \vp}_{**} \, \leq\, C_{s}\, \big(h^{2 s} + \lvert \eta \rvert \big)\, \norm{\vp}_{*}.
		\ee
		Thus \( q_{k} \) is a small multiplication perturbation of the inner operator,
		by~\equ{psibound}.
		
		\medskip\noindent
		By~\equ{tails} and~\equ{psibound},
		\( \lvert \psi + \sum_{j \neq 1} \mathcal{H}^{0}_{j} \vp \rvert \leq C_{s}(h^{\delta + 1/8} + \norm{\vp}_{*}) \)
		on the support of \( \chi_{1} \). Since
		\( \epsilon_{0}^{1 - s} U(\epsilon_{0} Y) \leq C_{s} h \), we get
		\be \label{Bbound}
		\lvert V_{2} \rvert \leq b_{0} := C_{s}\, h\, (h^{\delta + 1/8} +
		\norm{\vp}_{*} ) \onn \operatorname{supp}\widehat{\chi}, \qquad
		\frac{b_{0}}{h^{2 s}} \leq C_{s}\, \big(h^{1/8} + Mh \big) = o(1) \ass k \to \infty.
		\ee
		In particular, by~\equ{innerUlower},
		\( \lvert V_{2} \rvert \leq C_{s}(b_{0}/h^{2 s})\, U = o(1)\, U \) on the support of
		\( \widehat{\chi} \). By~\equ{wbound} and \equ{innerweightrules}, it follows that
		\be \label{linearB}
		\big\|\widehat{\chi}\, \lvert w \rvert^{p - 1} V_{2} \big\|_{**} \, \leq\, C_{s}\, b_{0} \, =\, o(h^{2 s}) \ass k \to \infty.
		\ee
		For the nonlinear term, use~\equ{taylorN}. On the support of \( \widehat{\chi} \),
		taking \( v = \vp + V_{2} \), we have
		\[
		\lvert v \rvert \, \leq\, \norm{\vp}_{*}\, U + b_{0}, \qquad \lvert w \rvert + \lvert v \rvert
		\, \leq\, C_{s}\, U.
		\]
		Therefore
		\[
		\lvert N_{w}(\vp + V_{2}) \rvert \, \leq\, C_{s}\, U^{p - 2} \big(\norm{\vp}_{*}^{2} U^{2}
		+ b_{0}^{2} \big).
		\]
		Using~\equ{innerweightrules} and the bound
		\( (1 + \lvert Y \rvert)^{4 s} U^{p - 2} \leq C_{s} h^{-2 s} \) on
		\( \operatorname{supp}\widehat{\chi} \), we conclude that
		\be \label{innernonlinear}
		\big\|\widehat{\chi}\, N_{w}(\vp + V_{2}) \big\|_{**} \leq C_{s}\, \Big(\norm{\vp}_{*}^{2} +
		\frac{b_{0}^{2}}{h^{2 s}} \Big) = o(h^{2 s}) \ass k \to \infty.
		\ee
		Only the term \( V_{2}^{2} \) loses the factor \( R^{2 - 2 s} \approx _{s} h^{-2 s} \).
		
		\medskip\noindent
		For each fixed \( g \) satisfying~\equ{gwindow}, and for \( \vp \in \mathcal{X} \) with
		\( \norm{\vp}_{*} \leq Mh^{2 s} \), we define \( \mathcal{M}_{g}(\vp) \) by applying the
		projected inverse of Lemma~\ref{innerinverse} to the right-hand side of
		\equ{innerexact}, with \( q_{k} \vp \) moved to the right
		\be \label{innermap}
		L_{0}\, \mathcal{M}_{g}(\vp) = \mathfrak{f}[\vp] + \bar{c}\, U^{p - 1} Z_{0}, \qquad
		\mathfrak{f}[\vp] = -q_{k} \vp + \widehat{\chi}\, \wt{E}
		+ p\, \gamma\, \widehat{\chi}\, \lvert w \rvert^{p - 1} V_{2} + \gamma\, \widehat{\chi}\, N_{w}(\vp
		+ V_{2}).
		\ee
		All the quantities in \( \mathfrak{f}[\vp] \) are evaluated at the given inner input,
		including its outer solution \( (\psi(\vp), \eta(\vp)) \). The right-hand side
		\( \mathfrak{f}[\vp] \) is even in \( Y_{1} \) and \( Y_{2} \), by the symmetries of the
		construction. A fixed point of \( \mathcal{M}_{g} \) solves~\equ{innerexact}, with
		\( c = \bar{c} \).
		
		By~\equ{innerinversebound}, \equ{qbound}, \equ{innererrorbound}, \equ{linearB}
		and~\equ{innernonlinear},
		\[
		\norm{\mathcal{M}_{g}(\vp)}_{*} \leq C_{\sharp}\, h^{2 s} + C_{s}\, \Big\{(h^{2 s} + h^{\delta + 1/8})\, \norm{\vp}_{*}
		+ b_{0} + \norm{\vp}_{*}^{2} + \frac{b_{0}^{2}}{h^{2 s}} \Big\},
		\]
		where \( C_{\sharp} \) depends only on \( s \). For \( \norm{\vp}_{*} \leq Mh^{2 s} \), all
		the terms on the right-hand side, except the first one, are \( o(h^{2 s}) \) for fixed
		\( M \) as \( k \to \infty \), by~\equ{Bbound}. We choose \( M = 2 C_{\sharp} \)
		and then \( k \) sufficiently large. This gives the invariance of the ball
		\[
		\mathfrak{B} \, =\, \big\{\vp \in \mathcal{X}:\ \norm{\vp}_{*} \, \leq\, Mh^{2 s} \big\}.
		\]
		This fixes \( M \) in Subsection~\ref{outerprobsol}. This choice does not affect \( M_{1} \) in~\equ{psibound}.
		
		\medskip\noindent
		Given \( \vp_{1}, \vp_{2} \in \mathfrak{B} \), set
		\[
		\varrho \, =\, \norm{\vp_{1} - \vp_{2}}_{*}, \qquad A \, =\, \max_{i = 1, 2}\, \norm{\vp_{i}}_{*}.
		\]
		We write \( \Delta f = f_{1} - f_{2} \) and use the same convention for the other differences.
		By~\equ{psilip} we have \( \norm{\Delta \psi}_{\infty} + \lvert \Delta \eta \rvert \leq C_{s} \varrho \). Since \( \epsilon_{0} \) is fixed, the transports \( \mathcal{H}^{0}_{j} \) do not vary between the two choices, and \( | \sum_{j \neq 1} \mathcal{H}^{0}_{j}(\vp_{1} - \vp_{2})| \leq C_{s} \varrho \) on the support of \( \chi_{1} \). Thus \( \lvert \Delta V_{2} \rvert \leq C_{s} h \varrho \).
		Also \( \lvert \Delta \la \rvert \leq C_{s} \lvert \Delta \eta \rvert \leq C_{s} \varrho \). On
		the first core Remark~\ref{r1} gives \( \sum_{j \neq 1} \lvert \pp_{\tau} B_{j, \tau} \rvert \leq C_{s} \) and hence \( \lvert \Delta V_{1} \rvert \leq C_{s} h \varrho \). Adding these estimates gives
		\be \label{Blip}
		\lvert \Delta V_{2} \rvert + \lvert \Delta V_{1} \rvert
		\leq C_{s}\, h\, \varrho \onn \operatorname{supp}\widehat{\chi},
		\qquad \lvert \Delta \la \rvert \leq C_{s}\, \varrho.
		\ee
		Note that no derivative of the inner correction \( \vp \) occurs in these estimates.
		
		For the difference of the inner errors, consider the function
		\[
		\FF(\la, V) \, =\, F(-U_{\la} + V) + U_{\la}^{p}.
		\]
		We keep the two terms together when differentiating with respect to \( \la \) in order to
		retain the cancellation \( \FF(\la, 0) = 0 \). We obtain
		\[
		\pp_{\la} \FF = \big[F'(-U_{\la}) - F'(-U_{\la} + V) \big]\, \pp_{\la} U_{\la},
		\qquad \pp_{V} \FF = F'(-U_{\la} + V).
		\]
		Hence, by~\equ{taylorF} and~\equ{lambdabounds}, for
		\( \lvert V \rvert \leq C_{s} h^{2 s} \) and \( \lvert V \rvert \leq C_{s} U \),
		\[
		\lvert \pp_{\la} \FF \rvert \leq C_{s}\, h^{2 s}\, U^{p - 1}, \qquad \lvert \pp_{V} \FF \rvert
		\leq C_{s}\, U^{p - 1}.
		\]
		Using~\equ{Blip}, we obtain
		\( \lvert \Delta \FF \rvert \leq C_{s}(h^{2 s} + h)\, \varrho\, U^{p - 1} \) on the support
		of \( \widehat{\chi} \). For the remote powers we use
		\( \lvert \pp_{\tau} B_{j, \tau}^{p} \rvert \leq C_{s} B_{j, \tau}^{p} \), from
		\equ{logderivative}. Their rescaled difference is thus bounded by
		\( C_{s} h^{2 sp} \varrho \) on the support of \( \widehat{\chi} \), and its weighted
		norm is at most \( C_{s} h^{2 s} \varrho \). The last term in~\equ{innererrorformula}
		does not depend on \( \vp \). Consequently,
		\be \label{innererrorlip}
		\big\|\widehat{\chi}\, \Delta \wt{E} \big\|_{**} \, \leq\, C_{s}\, (h^{2 s} + h)\, \varrho.
		\ee
		For the terms containing the potential we have \( q_{1} \vp_{1} - q_{2} \vp_{2} = q_{1} \Delta \vp + (q_{1} - q_{2}) \vp_{2} \). We already estimated the first term in~\equ{qbound}. As for
		the second, we obtain from~\equ{taylorF}, \equ{lambdabounds} and~\equ{Blip} that
		\[
		\lvert w_{1} - w_{2} \rvert \leq \lvert U_{\la_{1}} - U_{\la_{2}} \rvert + \lvert \Delta V_{1} \rvert
		\leq C_{s}\, (U + h)\, \varrho, \qquad
		\lvert q_{1} - q_{2} \rvert \leq C_{s}\, \widehat{\chi}\, U^{p - 2}(U + h)\, \varrho.
		\]
		Recalling \( \lvert \vp_{2} \rvert \leq AU \), we deduce from \equ{innerweightrules} that
		\be \label{innerqlip}
		\norm{q_{1} \vp_{1} - q_{2} \vp_{2}}_{**} \, \leq\, C_{s}\, (h^{2 s} + h^{\delta + 1/8} + A)\, \varrho.
		\ee
		For the linear terms containing \( V_{2} \) we write the difference in the form
		\[
		\Delta \big( \lvert w \rvert^{p - 1} V_{2} \big) = \lvert w_{1} \rvert^{p - 1} \Delta V_{2} + \big(
		\lvert w_{1} \rvert^{p - 1} - \lvert w_{2} \rvert^{p - 1} \big)V_{2, 2}.
		\]
		We apply~\equ{Blip}, \equ{Bbound} and \equ{innerweightrules}, recalling that \( (1 + \lvert Y \rvert)^{4 s} U^{p - 2} \leq C_{s} h^{-2 s} \) on the support of \( \widehat{\chi} \), to get
		\be \label{innerlinearBlip}
		\big\|\widehat{\chi}\, \Delta \big( \lvert w \rvert^{p - 1} V_{2} \big) \big\|_{**}
		\leq C_{s}\, \Big(h + b_{0} + \frac{h\, b_{0}}{h^{2 s}} \Big) \varrho.
		\ee
		Finally, set \( v_{i} = \vp_{i} + V_{2, i} \). On the support of \( \widehat{\chi} \) we
		have
		\[
		\lvert v_{i} \rvert \leq AU + b_{0}, \qquad \lvert v_{1} - v_{2} \rvert \leq \varrho\, U
		+ C_{s}\, h \varrho \leq C_{s}(U + h)\, \varrho.
		\]
		By~\equ{taylorNlip} and~\equ{taylorNw}, using
		\( \lvert w_{i} \rvert + \lvert v_{i} \rvert \leq C_{s} U \) and \( p > 3 \),
		\[
		\begin{aligned}
			\lvert N_{w_{1}}(v_{1}) - N_{w_{2}}(v_{2}) \rvert
			&\leq \lvert N_{w_{1}}(v_{1}) - N_{w_{1}}(v_{2}) \rvert + \lvert N_{w_{1}}(v_{2})
			- N_{w_{2}}(v_{2}) \rvert \\
			&\leq C_{s}\, U^{p - 2}(AU + b_{0})(U + h)\, \varrho + C_{s}\, U^{p - 3}(AU + b_{0})^{2}(U
			+ h)\, \varrho.
		\end{aligned}
		\]
		In the weighted norm, \equ{innerweightrules} and \( U \geq C_{s}^{-1} h^{2 s} \) on the
		support of \( \widehat{\chi} \) give
		\be \label{innerlip}
		\big\|\widehat{\chi} \big(N_{w_{1}}(v_{1}) - N_{w_{2}}(v_{2}) \big) \big\|_{**}
		\leq C_{s}\, \Big\{A + b_{0} + \frac{hb_{0}}{h^{2 s}} + A^{2} + \frac{b_{0}^{2}}{h^{2 s}} + h
		\frac{b_{0}^{2}}{h^{4 s}} \Big\} \varrho
		= o(1)\, \varrho \ass k \to \infty.
		\ee
		Combining~\equ{innererrorlip}, \equ{innerqlip}, \equ{innerlinearBlip}
		and~\equ{innerlip} with \equ{innerinversebound}, we conclude that
		\[
		\norm{\mathcal{M}_{g}(\vp_{1}) - \mathcal{M}_{g}(\vp_{2})}_{*} \, \leq\, o(1)\, \norm{\vp_{1} - \vp_{2}}_{*} \ass k \to \infty.
		\]
		After substitution of the outer solution, this is the required contraction estimate. The choice
		of \( k \) is uniform for \( g \) in~\equ{gwindow}.
	\end{proof}
	
	\subsection{Choice of \texorpdfstring{\( g \)}{g}}\label{secscale}
	
	For the choice of \( g \) we need continuity of the coefficient of the dilation mode. Let us put together Propositions~\ref{oout} and~\ref{iinner}.
	
	\begin{proposition}\label{projectedsolution}
		Let \( s \) satisfy~\equ{range}. Then for all large \( k \) and all \( g \) in the
		interval~\equ{gwindow} there is a solution of~\equ{exactsplit} of the form \( (\vp, \psi, \eta, c_{k}(g)) \) satisfying
		\be \label{projectedsize}
		\norm{\vp}_{*} + \norm{\vp}_{\dot{H}^{s}} + \lvert c_{k}(g) \rvert \leq C_{s}\, h^{2 s}, \qquad
		\norm{\psi}_{C^{\A}} + \lvert \eta \rvert \leq C_{s}\, h^{\delta + 1/8}.
		\ee
		For every fixed \( k \) the map \( g \mapsto c_{k}(g) \) is continuous.
	\end{proposition}
	
	\begin{proof}
		The two fixed-point problems give the solution. For the estimate
		in \( \dot{H}^{s} \) we need only apply Lemma~\ref{innerinverse} to the
		equation~\equ{innermap}, for which the source norm of the right-hand side is \( O(h^{2 s}) \).
		
		Let us examine the dependence on \( g \). The only parameter in the rescaling that changes is \( \epsilon_{0} \). We are using, for all values of the parameter, the same space \( \mathcal{X} \), the same functions \( U, Z_{0} \) and the same projected inverse of \( L_{0} \) with its
		normalization. For a fixed \( \vp \) put \( r_{\vp} = \vp/U \). Formula~\equ{chartbubble} gives
		\[
		(\mathcal{H}^{0}_{j} \vp)(\sigma_{j}(y)) \, =\, B_{j, \tau_{g}}(\sigma_{j}(y))\, r_{\vp}(y/\epsilon_{0}).
		\]
		Here we use the continuity of \( r_{\vp} \) at infinity. In fact, for given \( k \) and \( \vp \), the right-hand side is then continuous with respect to \( g \) in the uniform norm. As for
		the other coefficients, we have \equ{gfamilybound}. For \( g \) near \( g_{0} \) the cutoffs
		\( \widehat{\chi} \) vary continuously, all with support in the same fixed ball.
		
		Our contractions are uniform in~\equ{gwindow}. Recall that for maps \( \mathcal{M}_{g} \) with
		contraction constant at most \( 1/2 \) the corresponding fixed points satisfy
		\[
		\norm{\vp_{g} - \vp_{g_{0}}}_{*} \leq 2\, \norm{\mathcal{M}_{g}(\vp_{g_{0}})
			- \mathcal{M}_{g_{0}}(\vp_{g_{0}})}_{*}
		\longrightarrow 0 \qquad \text{as } g \to g_{0}.
		\]
		Apply this to \( \OO_{\vp} \) for fixed \( \vp \), obtaining continuity of \( (\psi(\vp), \eta(\vp)) \) in \( g \), and then to the inner problem. Both times it suffices to have
		continuity under dilation of each fixed function.
		
		By~\equ{innerc} and~\equ{pairingbound} the coefficient depends linearly and continuously on \( \mathfrak{f}[\vp_{g}] \). This proves our assertion about \( c_{k}(g) \).
	\end{proof}
	It remains to find \( g \) for which \( c_{k}(g) = 0 \). Set
	\be \label{projectionconstants}
	A_{s} \, =\, -p\, \gamma \int_{\R^{2}} U^{p - 1} Z_{0} \, >\, 0, \qquad
	D_{s} = \int_{\R^{2}} U^{p - 1} Z_{0}^{2} > 0.
	\ee
	We use Proposition~\ref{projectedsolution} and take in \equ{innerexact} the test function \( Z_{0} \). The testing is justified by the energy estimate
	in~\equ{projectedsize}, since \( Z_{0} \) has finite energy. Using the self-adjointness
	of \( L_{0} \) and \( L_{0} Z_{0} = 0 \), we get the exact identity
	\be \label{fullprojectionidentity}
	D_{s}\, c_{k} = \int_{\R^{2}} q_{k} \vp\, Z_{0} - \int_{\R^{2}} \widehat{\chi}\, \wt{E}\, Z_{0}
	-p\, \gamma \int_{\R^{2}} \widehat{\chi}\, \lvert w \rvert^{p - 1} V_{2}\, Z_{0}
	-\gamma \int_{\R^{2}} \widehat{\chi}\, N_{w}(\vp + V_{2})\, Z_{0},
	\ee
	with \( w = -U_{\la} + V_{1} \). We claim that
	\be \label{leadingprojection}
	\int_{\R^{2}} \widehat{\chi}\, \wt{E}\, Z_{0}
	= p\, \gamma\, (2 \epsilon_{0})^{1 - s} J_{k} \int_{\R^{2}} U^{p - 1} Z_{0} + o(h^{2 s}) \ass k \to \infty
	\ee
	where
	\be \label{Jdef}
	J(z) \, =\, W_{g}(z) - \sum_{j \neq 1} B_{j, \tau}(z), \qquad J_{k} \, =\, J(e_{1}).
	\ee
	Here \( e_{1} \) is the first vertex as in~\equ{vertices}. Observe that
	\( V_{1}(Y) = \epsilon_{0}^{1 - s} U(\epsilon_{0} Y)\, J(\sigma_{1}(\epsilon_{0} Y)) \),
	by~\equ{V1definition}.
	
	We first expand \( J_{k} \) defined in~\equ{Jdef}. Since \( e_{1} \in E \), the defining
	condition for the family \( (W_{g}, \tau_{g}) \) gives
	\( W_{g}(e_1) = \tau_{g} + g = \tau - \eta + g. \) Replacing the other bubbles by their
	tails, and using \equ{tailreplacement} together with the separation
	\( \lvert e_{j} - e_{1} \rvert \geq c\, hm_{j} \), we obtain
	\[
	\sum_{j \neq 1} B_{j, \tau}(e_1) = \frac{\tau h}{H_{s}} \sum_{j \neq 1}\, \lvert e_{j}
	- e_{1} \rvert^{2 s - 2} + O_{s} \big(\mu^{2} h^{2 s - 3} \big), \ass k \to \infty.
	\]
	By~\equ{singularsum}, the right-hand side equals
	\[
	\tau + \frac{\tau d_{s}}{H_{s}}\, h^{\delta} + O_{s}(h) + O_{s} \big(\mu^{2} h^{2 s
		- 3} \big), \ass k \, \to\, \infty.
	\]
	Consequently,
	\be \label{Jexpansion}
	J_{k} = g - \eta - \frac{\tau d_{s}}{H_{s}}\, h^{\delta} + o(h^{\delta})
	= g - \frac{\tau_{s} d_{s}}{H_{s}}\, h^{\delta} + o(h^{\delta}), \ass k \to \infty.
	\ee
	Here we used
	\[
	\lvert \eta \rvert = O_{s}(h^{\delta + 1/8}) = o(h^{\delta}), \qquad \tau - \tau_{s} = O_{s}(h^{\delta}), \qquad
	\mu^{2} h^{2 s - 3} = h^{\delta} \Big(\frac{\mu}{h} \Big)^{2} = o(h^{\delta}), \ass k \to \infty
	\]
	and the \( O_{s}(1) \) remainder in~\equ{singularsum} contributes
	\( O_{s}(h) = o(h^{\delta}) \). All the remainders are uniform in the window
	\equ{gwindow}.
	
	\medskip\noindent
	Next we prove~\equ{leadingprojection}. By Taylor's formula, \equ{taylorN}
	and~\equ{V1bound},
	\[
	F(-U_{\la} + V_{1}) + U_{\la}^{p} = p\, U_{\la}^{p - 1} V_{1} + O_{s} \big(U^{p - 2}\,
	\lvert V_{1} \rvert^{2} \big).
	\]
	Consider first the linear term in \( V_{1} \). By the gradient estimate in
	\equ{corefield}, \( \lvert \nabla_{\Sph} J \rvert \leq C_{s} h^{2 s - 2} \) on the
	support of \( \chi_{1} \), and
	\( \lvert \sigma_{1}(\epsilon_{0} Y) - e_1 \rvert \leq 2 \epsilon_{0} \lvert Y \rvert \).
	Hence
	\[
	\lvert J(\sigma_{1}(\epsilon_{0} Y)) - J_{k} \rvert \, \leq\, C_{s}\, h^{2 s - 2} \epsilon_{0}\,
	\lvert Y \rvert.
	\]
	Moreover,
	\( \lvert U(\epsilon_{0} Y) - U(0) \rvert \leq C_{s} \epsilon_{0}^{2} \lvert Y \rvert^{2} \leq C_{s} h\, \epsilon_{0} \lvert Y \rvert \)
	on the support of \( \widehat{\chi} \), and \( \lvert J \rvert \leq C_{s} h^{\delta} \)
	there. Recalling \equ{V1definition}, and using \( U(0) = 2^{1 - s} \)
	and~\equ{eps0size}, we therefore obtain
	\be \label{V1centre}
	\big|V_{1}(Y) - (2 \epsilon_{0})^{1 - s} J_{k} \big| \leq C_{s}\, h^{2 s}\, \frac{\epsilon_{0}}{h}\,
	\lvert Y \rvert
	\qquad \text{on }\operatorname{supp}\widehat{\chi}.
	\ee
	It follows from~\equ{Z0formula} that \( U^{p - 1} \lvert Z_{0} \rvert \leq C_{s}(1 + \lvert Y \rvert)^{-2 - 2 s} \). The restriction \( s > \frac{1}{2} \) ensures that the first moment is
	finite,
	\[
	\int_{\R^{2}}\, \lvert Y \rvert\, U^{p - 1}\, \lvert Z_{0} \rvert \dd Y \, <\, \infty.
	\]
	Hence~\equ{V1centre} implies
	\[
	\Big| \int_{\R^{2}} \widehat{\chi}\, U^{p - 1} \big(V_{1} - (2 \epsilon_{0})^{1
		- s} J_{k} \big)Z_{0} \Big|
	\leq C_{s}\, h^{2 s}\, \frac{\epsilon_{0}}{h} \int_{\R^{2}}\, \lvert Y \rvert\, U^{p - 1}\,
	\lvert Z_{0} \rvert \leq C_{s}\, h^{2 s}\, \frac{\epsilon_{0}}{h} = o(h^{2 s}) \ass k \to \infty.
	\]
	Thus the integral can be estimated without a cutoff at a fixed inner radius. Also,
	since \( \widehat{\chi} = 1 \) in \( B_{R/2} \),
	\[
	\int_{\R^{2}} (1 - \widehat{\chi})\, U^{p - 1}\, \lvert Z_{0} \rvert
	\leq C_{s} \int_{\lvert Y \rvert > R/2} (1 + \lvert Y \rvert)^{-2 - 2 s} \dd Y \leq C_{s}\, R^{-2 s}.
	\]
	The error in dropping the cutoff is therefore \( O_{s}(h^{2 s} R^{-2 s}) \), in view of \( (2 \epsilon_{0})^{1 - s} \lvert J_{k} \rvert \leq C_{s} h^{2 s} \). Finally~\equ{lambdabounds} gives \( \lvert U_{\la}^{p - 1} - U^{p - 1} \rvert \leq C_{s} \lvert \eta \rvert U^{p - 1} \). We may therefore replace \( U_{\la} \) by \( U \) at a cost of \( O_{s}( \lvert \eta \rvert h^{2 s}) \). Putting these bounds together yields
	\[
	\int_{\R^{2}} \widehat{\chi}\, U_{\la}^{p - 1} V_{1} Z_{0}
	= (2 \epsilon_{0})^{1 - s} J_{k} \int_{\R^{2}} U^{p - 1} Z_{0}
	+ O_{s} \Big(h^{2 s} \Big[\frac{\epsilon_{0}}{h} + R^{-2 s} + \lvert \eta \rvert \Big]\Big) \ass k \to \infty.
	\]
	Each quantity in the last bracket goes to zero.
	
	\medskip\noindent
	We deal now with the other terms of~\equ{fullprojectionidentity}. For the Taylor
	remainder, using \( \lvert V_{1} \rvert \leq C_{s} h^{2 s} \), we obtain
	\[
	\int_{\R^{2}} \widehat{\chi}\, U^{p - 2}\, \lvert V_{1} \rvert^{2}\, \lvert Z_{0} \rvert
	\leq C_{s}\, h^{4 s} \int_{\R^{2}} U^{p - 2}\, \lvert Z_{0} \rvert \leq C_{s}\, h^{4 s}.
	\]
	Indeed, \( U^{p - 2} \lvert Z_{0} \rvert \leq C_{s} U^{p - 1} \) and the function \( U^{p - 1} \approx _{s}(1 + \lvert Y \rvert)^{-4 s} \) is integrable since \( 4 s > 2 \). As for the powers
	of the other bubbles and of the background in~\equ{innererrorformula}, each is bounded
	pointwise by \( C_{s} h^{2 sp} \) on \( B_{R} \). Since \( \int_{B_{R}} \lvert Z_{0} \rvert \leq C_{s} R^{2 s} \), their
	contribution to the projection is bounded by
	\[
	C_{s}\, h^{2 sp} R^{2 s} \, =\, C_{s}\, h^{2 sp} R^{4 s} R^{-2 s} \, \leq\, C_{s}\, h^{2 s} R^{-2 s} = o(h^{2 s}) \ass k \to \infty,
	\]
	by~\equ{Rsize}. This proves~\equ{leadingprojection}. For the remaining terms
	in~\equ{fullprojectionidentity} we use \equ{pairingbound}. By~\equ{qbound}
	and~\equ{projectedsize},
	\[
	\Big| \int_{\R^{2}} q_{k} \vp\, Z_{0} \Big| \, \leq\, C_{s}\, (h^{2 s} + h^{\delta + 1/8})\, h^{2 s} \, =\, o(h^{2 s}) \ass k \to \infty.
	\]
	Similarly, by~\equ{linearB} and~\equ{innernonlinear},
	\[
	\begin{aligned}
		\Big| \int_{\R^{2}} \widehat{\chi}\, \lvert w \rvert^{p - 1} V_{2}\, Z_{0} \Big| &\leq C_{s}\, b_{0}
		= o(h^{2 s}), \\
		\Big| \int_{\R^{2}} \widehat{\chi}\, N_{w}(\vp + V_{2})\, Z_{0} \Big| &\leq C_{s}\, \Big(h^{4 s} +
		\frac{b_{0}^{2}}{h^{2 s}} \Big) = o(h^{2 s}) \ass k \to \infty.
	\end{aligned}
	\]
	Substituting these estimates into~\equ{fullprojectionidentity}, we obtain
	\[
	D_{s}\, c_{k} = -p\, \gamma\, (2 \epsilon_{0})^{1 - s} J_{k} \int_{\R^{2}} U^{p - 1} Z_{0} + o(h^{2 s})
	= A_{s}\, (2 \epsilon_{0})^{1 - s} J_{k} + o(h^{2 s}) \ass k \to \infty.
	\]
	Recalling~\equ{Jexpansion}, and that \( (2 \epsilon_{0})^{1 - s} \approx _{s} h \) by
	\equ{eps0size}, so that \( o(h^{2 s}) = (2 \epsilon_{0})^{1 - s} o(h^{\delta}) \), we
	obtain
	\be \label{scaleequation}
	D_{s}\, c_{k}(g) = A_{s}\, (2 \epsilon_{0})^{1 - s} \Big[g - \frac{\tau_{s} d_{s}}{H_{s}}\, h^{\delta}
	+ o(h^{\delta}) \Big], \ass k \to \infty
	\ee
	uniformly in the window~\equ{gwindow}.
	
	\medskip\noindent\textit{Solution of the reduced equation.}
	Setting \( g = t\, h^{\delta} \) in~\equ{scaleequation} gives
	\be \label{limitingscale}
	\frac{D_{s}\, c_{k}(t\, h^{\delta})}{A_{s}(2 \epsilon_{0})^{1 - s} h^{\delta}} = t -
	\frac{\tau_{s} d_{s}}{H_{s}} + o(1), \ass k \to \infty
	\ee
	uniformly for \( \lvert t \rvert \leq \Lam \). We now choose \( \Lam \) in~\equ{gwindow}
	so that
	\[
	\Lam \, >\, \Big|\frac{\tau_{s} d_{s}}{H_{s}} \Big| + 1.
	\]
	For sufficiently large \( k \), the right-hand side of~\equ{limitingscale} is negative
	at \( t = -\Lam \) and positive at \( t = \Lam \). By the continuity of \( c_{k}(g) \)
	established in Proposition~\ref{projectedsolution}, there exists
	\( g_{k} \in [-\Lam h^{\delta}, \Lam h^{\delta}] \) such that
	\[
	c_{k}(g_{k}) \, =\, 0.
	\]
	Moreover, \equ{limitingscale} gives
	\be \label{groot}
	g_{k} \, =\, \frac{\tau_{s} d_{s}}{H_{s}}\, h^{\delta} + o(h^{\delta}) \ass k \, \to\, \infty.
	\ee
	Since \( d_{s} < 0 \), the selected value \( g_{k} \) is negative. By~\equ{taug}
	and~\equ{projectedsize}, the coefficient satisfies
	\[
	\tau \, =\, \tau_{g_{k}} + \eta \, =\, \tau_{s} + O_{s}(h^{\delta}) \ass k \to \infty.
	\]
	Thus, by~\equ{mutau} and the definition of \( a_{s} \),
	\[
	\mu_{k} = \mu(\tau) = \Big(\frac{\tau_{s}}{2^{1 - s} H_{s}} \Big)^{\frac{1}{1 - s}} h^{\frac{1}{1
			- s}} \big(1 + O_{s}(h^{\delta}) \big)
	= \Big(\frac{a_{s}}{k} \Big)^{\frac{1}{1 - s}} \big(1 + O_{s}(k^{1 - 2 s}) \big) \ass k \to \infty,
	\]
	which proves the scale asymptotics in~\equ{scale}. Since \( c_{k}(g_{k}) = 0 \), the
	identity~\equ{residual} now gives an exact solution of the equation
	\( P \UU = \gamma F(\UU) \) on \( \Sph \).
	
	\subsection{Returning to the plane}\label{secconclusion}
	
	We verify the remaining assertions of Theorem~\ref{main}.
	
	At the parameter \( g_{k} \) chosen in the preceding subsection, let
	\( (\vp, \psi, \eta) \) be given by Proposition~\ref{projectedsolution}, let
	\( \UU_{k} = W_{g_{k}} - S_{\tau} + \Phi + \psi \) be the exact spherical solution, and
	define
	\[
	u_{k} \, =\, T \UU_{k} \, =\, U\, \big[(W_{g_{k}} - S_{\tau} + \Phi + \psi) \circ \Pi \big].
	\]
	By~\equ{covariance} and \( U^{p} F(f) = F(Uf) \), \( u_{k} \) solves \equ{equation} in
	the whole plane. As we saw in Subsection~\ref{seccharts},
	\( TS_{\tau} = \sum_{j} U_{\mu_{k}, \xi_{j, k}} \), with centres given by~\equ{centres}.
	Since \( TW_{s} = w_{s} \), the remainder in~\equ{solution} is
	\be \label{remainderexpression}
	\phi_{k} = T \big(W_{g_{k}} - W_{s} + \Phi + \psi \big) = U\, \big[(W_{g_{k}} - W_{s} + \Phi
	+ \psi) \circ \Pi \big].
	\ee
	
	\medskip\noindent
	From~\equ{transportbound}, \equ{bubblesumbounds} and \equ{projectedsize},
	\[
	\norm{\Phi}_{\infty} \leq \norm{\vp}_{*}\, \norm{S_{\tau_{g_{k}}}}_{\infty} \leq C_{s}\, h^{2 s} h^{-1}
	= C_{s}\, h^{\delta} \ass k \to \infty.
	\]
	The outer correction has size \( O_{s}(h^{\delta + 1/8}) = o(h^{\delta}) \) as \( k \to \infty \). The background-family
	estimate~\equ{gfamilybound} and~\equ{groot} give
	\( \norm{W_{g_{k}} - W_{s}}_{\infty} \leq C_{s} \lvert g_{k} \rvert = O_{s}(h^{\delta}) \).
	These bounds and \equ{remainderexpression} prove
	\[
	\sup_{x \in \R^{2}} \frac{\lvert \phi_{k}(x) \rvert}{U(x)} = \norm{W_{g_{k}} - W_{s} + \Phi
		+ \psi}_{\infty} \leq C_{s}\, k^{1 - 2 s},
	\]
	which is the pointwise part of~\equ{scale}.
	
	\medskip\noindent
	To bound the energy, recall from Lemma~\ref{innerinverse} and~\equ{projectedsize} that \( \norm{\vp}_{\dot{H}^{s}(\R^{2})} \leq C_{s} h^{2 s} \). In each of the
	charts~\equ{chartcovariance} gives
	\[
	\norm{f}_{H^{s}(P)} = \norm{U(f \circ \sigma_{j})}_{\dot{H}^{s}}, \qquad
	U(y)(\mathcal{H}^{0}_{j} \vp)(\sigma_{j}(y))
	= \epsilon_{0}^{s - 1} \vp(y/\epsilon_{0}).
	\]
	The homogeneous energy is invariant under the dilation on the right. Thus each of the \( k \)
	terms in \( \Phi \) has the same energy norm as \( \vp \), whence
	\be \label{innerenergy}
	\norm{\Phi}_{H^{s}(P)} \, \leq\, C_{s}\, k\, h^{2 s} \, =\, C_{s}\, h^{\delta}.
	\ee
	For \( \psi \) we already have~\equ{outerenergy}. It remains to estimate
	\( W_{g_{k}} - W_{s} \). Subtracting the equations gives
	\[
	P(W_{g_{k}} - W_{s}) \, =\, \gamma \big(F(V_{g_{k}}) - F(V_{s}) \big).
	\]
	By~\equ{taug} and \( 0 < b \leq1 \), the right-hand side is bounded in \( L^{\infty} \)
	by \( C_{s} \lvert g_{k} \rvert \). As in the derivation of~\equ{outerenergy}, we use the spectral estimate to obtain
	\[
	\norm{W_{g_{k}} - W_{s}}_{H^{s}(P)} \, \leq\, C_{s}\, \lvert g_{k} \rvert \, \leq\, C_{s}\, h^{\delta}.
	\]
	Using \( \norm{Tf}_{\dot{H}^{s}(\R^{2})} = \norm{f}_{H^{s}(P)} \) in~\equ{remainderexpression}
	and recalling~\equ{innerenergy} and~\equ{outerenergy}, we obtain the energy estimate
	of~\equ{scale}. For fixed \( k \) the energy of each summand is finite.
	
	At the \( j \)th vertex
	\be \label{negativecorelimit}
	\mu_{k}^{1 - s}\, u_{k}(\xi_{j, k} + \mu_{k} Y) \, \longrightarrow\, - U(Y) \ass k \to \infty
	\ee
	uniformly for \( Y \) in bounded sets. Symmetry gives the same limit at every vertex.
	
	On compact subsets away from the equator \( E \), the estimate \equ{quadraturevalue} and
	\( \tau \to \tau_{s} \) give \( S_{\tau} \to \tau_{s} b \) uniformly. The term \( \lvert \Phi \rvert \) also goes uniformly to zero there and we get \( u_{k} \to v_{s} = T(W_{s} - \tau_{s} b) > 0 \) locally uniformly in \( \R^{2} \setminus \Gamma \) as \( k \to \infty \). To see convergence in \( L^{1}_{\mathrm{loc}}(\R^{2}) \) combine~\equ{polygonL1}
	with the pointwise bound on the remainder, observing that \( U^{-p} \) is bounded on compact
	sets in the plane and hence \( \int_{K} \lvert Tf \rvert \dd x \leq C_{K} \norm{f}_{L^{1}(\Sph)} \). Together with~\equ{negativecorelimit} this proves that \( u_{k} \) changes sign.
	
	All terms have the symmetries in the definition of \( X_{k} \), the reflections in the inner
	coordinates of \equ{chart} corresponding to these same symmetries at each vertex. In particular
	\( u_{k} \) is invariant under rotation by \( 2 \pi/k \), reflection about the \( x_{1} \) axis
	and Kelvin inversion~\equ{kelvin}. On the equator \( E \) its spherical representative takes a
	negative value of order \( h^{-1} \) at a vertex, by \equ{negativecorelimit}, and is \( O_{s}(h^{\delta}) \) between two successive vertices.
	
	In the plane take balls of radius \( L \mu_{k} \) about the centres, with \( L > 0 \) fixed. For
	large \( k \) they are disjoint since \( \mu_{k}/h \to 0 \) as \( k \to \infty \).
	By~\equ{negativecorelimit} and critical scaling each ball contributes at least a fixed
	positive amount to \( \int \lvert u_{k} \rvert^{p + 1} \). We can
	test the equation against \( u_{k} \) since it has finite energy, and obtain
	\[
	\norm{u_{k}}_{\dot{H}^{s}}^{2} \, =\, \gamma \int_{\R^{2}}\, \lvert u_{k} \rvert^{p + 1} \, \geq\, C_{s}^{-1} k.
	\]
	The energy therefore diverges, giving infinitely many distinct solutions.
	
	Consider next the convergence of the nonlinear terms in \equ{nonlinearitylimit}. We work first on the sphere. The bubble sum converges to its circle potential in \( L^{1} \), by
	\equ{polygonL1}. The other terms of \( \UU_{k} \) converge to those of \( V_{s} \)
	
	\be \label{sphereL1limit}
	\UU_{k} \to V_{s} = W_{s} - \tau_{s} b \qquad \text{in }L^{1}(\Sph) \ass k \to \infty.
	\ee
	For a smooth test function \( f \) on the sphere, self-adjointness, the equation
	\( P \UU_{k} = \gamma F(\UU_{k}) \) and~\equ{Vsequation} give
	\[
	\gamma \int_{\Sph} F(\UU_{k})\, f \dd A = \int_{\Sph} \UU_{k}\, Pf \dd A
	\longrightarrow \int_{\Sph} V_{s}\, Pf \dd A
	= \gamma \int_{\Sph} V_{s}^{p}\, f \dd A - \kk \tau_{s} \int_{E} f \dd \sigma_{E} \ass k \to \infty.
	\]
	The middle convergence uses the boundedness of \( Pf \) and \equ{sphereL1limit}. This
	proves the distributional convergence. To obtain convergence as measures, it remains to
	bound the total variations. The solution is bounded on the support of \( 1 - \chi \). On
	the \( j \)th ball, the reference and the actual bubbles are uniformly comparable,
	because \( \la \to 1 \) as \( k \to \infty \). Hence by~\equ{transportbound}, \equ{bubblesumbounds} and~\equ{projectedsize} we have \( \lvert \UU_{k} \rvert \leq C_{s} + 2 B_{j} \) there for all large \( k \). In particular
	\be \label{nonlinearityvariation}
	\int_{\Sph}\, \lvert F(\UU_{k}) \rvert \dd A \leq C_{s}\, \Big(1
	+ \sum_{j} \int_{\Sph} B_{j}^{p} \dd A \Big) \leq C_{s}.
	\ee
	For the last inequality recall the choice \( \epsilon = \epsilon(\tau) \)
	in~\equ{referenceepsilon}. In the coordinates centred at \( e_{j} \), by \equ{chartbubble} and
	the expression for the Jacobian in~\equ{chartcovariance} we have
	\[
	\int_{\Sph} B_{j}^{p} \dd A = \epsilon^{1 - s} \int_{\R^{2}} U(Y)^{p}\, U(\epsilon Y) \dd Y
	\leq C_{s}\, \epsilon^{1 - s} \int_{\R^{2}} U^{p} \dd Y \leq C_{s}\, h.
	\]
	In view of~\equ{nonlinearityvariation}, uniform approximation extends the conclusion to all
	continuous test functions.
	
	To return to the plane recall that \( dA = U^{p + 1} \dd x \) and \( F(u_{k}) = U^{p}\, F(\UU_{k}) \circ \Pi \). Hence for any continuous function \( \varpi \) of compact support in
	the plane \( \int_{\R^{2}} \gamma F(u_{k})\, \varpi \dd x = \int_{\Sph} \gamma F(\UU_{k})\,
	\big(U^{-1} \varpi \big) \circ \Pi^{-1} \dd A. \) Observe that \( U^{-1} \varpi \) is continuous
	of compact support and agrees with \( \varpi \) on \( \Gamma \) since \( U = 1 \) there.
	Moreover \( \Pi \) takes \( \Gamma \) onto \( E \) preserving arclength. The coefficient of the
	circle measure in the plane is consequently \( \kk \tau_{s} \), equal to \( \la_{s} \)
	by~\equ{Vsequation}. This proves
	\equ{nonlinearitylimit}.
	
	The coefficient can also be computed from the mass of a single bubble. Integration in polar coordinates gives \( \int_{\R^{2}} U^{p} \dd Y = \frac{2^{s + 1} \pi}{s}. \) A single positive bubble thus contributes a mass \( \gamma \mu^{1 - s} \int U^{p} \) to the
	nonlinear term. Now \( k \mu_{k}^{1 - s} \to a_{s} \) as \( k \to \infty \) and the vertices
	become equidistributed on \( \Gamma \). Per unit arclength we therefore get in the limit
	\[
	\frac{\gamma a_{s}}{2 \pi} \int_{\R^{2}} U^{p} \, =\, \frac{2^{s} a_{s}\, \Gamma(s)}{\Gamma(1 - s)}
	\, =\, \la_{s}.
	\]
	The bubbles enter \( u_{k} \) with a minus sign, so the coefficient is the negative of this number. The preceding test shows that the correction makes no contribution to the circle measure. Theorem~\ref{main} follows.

	\section{The planar construction below one half}\label{seclow}
	
	We prove Theorem~\ref{mainlow} in this section. Here
	\[
	0 < s < \tfrac{1}{2}, \qquad \text{so that} \qquad 2 - 2 s > 1, \qquad 1 < p = \frac{1 + s}{1 - s} < 3.
	\]
	Write \( h = k^{-1} \). The constants \( C_{s} \) depend at most on \( s \) and the cutoff
	parameter \( \eta_{0} \). They are uniform in \( k \) and in the scale \( d \) introduced below.
	
	The scale is fixed, as before, by the sum at one vertex after deleting the bubble there. Its size is of order one, with the principal contribution coming from nearby vertices. Away from the circle at any fixed positive distance, the entire sum of negative bubbles instead tends to zero. We can
	take the regular profile to be \( U \), that is, \( 1 \) on the sphere, and invert \( P - p \gamma \) for the outer problem. Only the scale remains to be determined.
	
	Decay in the inner problem is different in this range. If the source is bounded by a multiple of \( (1 + \lvert Y \rvert)^{-4 s} \), then for \( s < 1/2 \) the potential may decay only like \( (1 + \lvert Y \rvert)^{-2 s} \), more slowly than \( U \). Compact support of the source restores, outside the rescaled cutoff ball, the decay of \( U \).
	
	We begin with the two linear estimates in Subsections~\ref{seclowprelim}
	and~\ref{seclowinner}. The polygon error estimate in
	Subsection~\ref{seclowerror} will then allow us to solve for the corrections in
	Subsection~\ref{seclowcorrection}. The last step, in Subsection~\ref{seclowscale}, is to fix
	the scale.
	
	\subsection{The reference inverse and the nonlinearity}
	\label{seclowprelim}
	
	Consider again \( X_{k} \) as defined in~\equ{defXk}. Its elements are functions on \( \Sph \)
	invariant under rotation by \( 2 \pi/k \) about the vertical axis and under the reflections \( z_{2} \mapsto - z_{2} \) and \( z_{3} \mapsto - z_{3} \). If \( k \geq 2 \), each such function
	is orthogonal to the first harmonics \( z_{1} \), \( z_{2} \) and \( z_{3} \). Indeed \( \big( \int fz_{1} \dd A, \int fz_{2} \dd A \big) \) is fixed by rotation through \( 2 \pi/k \), hence
	must vanish, and \( \int fz_{3} \dd A = 0 \) by oddness of the integrand in \( z_{3} \).
	
	\begin{lemma}\label{loreferenceinverse}
		Suppose \( 0 < s < 1 \) and \( q > 1/s \). For any \( f \in L^{q}(\Sph) \) in the class \( X_{k} \), \( k \geq 2 \), there is one and only one continuous function \( \psi \) of class \( X_{k} \) solving \( (P - p \gamma) \psi = f \). Moreover
		\[
		\norm{\psi}_{\infty} \, \leq\, C_{s, q}\, \norm{f}_{q},
		\]
		with a bound independent of \( k \). Denote the solution by \( \psi = \TT f \).
	\end{lemma}
	
	\begin{proof}
		Recall from~\equ{sphereriesz} that the kernel of \( P^{-1} \) is \( c\, \lvert z - y \rvert^{2 s - 2} \). Membership of this kernel in \( L^{q'}(\Sph) \) uniformly in \( z \) requires exactly
		\( (2 - 2 s)q' < 2 \), that is, \( q > 1/s \). We get \( \norm{P^{-1} f}_{\infty} \leq C_{s, q} \norm{f}_{q} \) by H\"older's inequality and continuity of \( P^{-1} f \) by continuity of
		translations in \( L^{q'} \) applied to the kernel. This latter argument gives equicontinuity,
		since it is uniform for the images under \( P^{-1} \) of a bounded set in \( C(\Sph) \). In
		particular \( P^{-1} \) is compact on \( C(\Sph) \).
		
		Write \( C_{\perp} \) for the closed subspace of continuous functions orthogonal to \( z_{1}, z_{2}, z_{3} \). Since \( P^{-1} \) commutes with rotations, it preserves spherical harmonics of
		each degree, hence \( C_{\perp} \). There \( I - p \gamma P^{-1} \) is a compact perturbation of
		the identity. If \( g = p \gamma P^{-1} g \), then \( Pg = p \gamma g \). Now \( \nu_{l} \) is strictly increasing in \( l \) and \( \nu_{1} = p \gamma \). Thus
		by~\equ{spectrum} only first harmonics occur in \( g \). Hence \( g = 0 \) in \( C_{\perp} \).
		The Fredholm alternative gives the inverse of \( I - p \gamma P^{-1} \) on \( C_{\perp} \). Set
		\[
		\TT f \, =\, (I - p\, \gamma P^{-1})^{-1} P^{-1} f.
		\]
		For \( g = \TT f \) we have \( g - p \gamma P^{-1} g = P^{-1} f \), or equivalently \( (P - p \gamma)g = f \), and
		\[
		\norm{g}_{\infty} \leq \big\|(I - p\, \gamma P^{-1})^{-1} \big\|_{C_{\perp} \to C_{\perp}}\, C_{s, q}\,
		\norm{f}_{q}.
		\]
		As the operators preserve the symmetries of \( X_{k} \), we have \( g \) in \( X_{k} \).
		The inverse on \( C_{\perp} \) has norm independent of \( k \). The kernel calculation also
		gives uniqueness.
	\end{proof}
	
	When \( p < 3 \) we use the following substitutes for \equ{taylorF}--\equ{taylorNw}. Recall
	that \( N_{w}(z) = F(w + z) - F(w) - p \lvert w \rvert^{p - 1} z \). When \( 2 < p < 3 \), the
	function \( F''(t) = p(p - 1) \lvert t \rvert^{p - 3} t \) satisfies
	\( \lvert F''(t) \rvert = p(p - 1) \lvert t \rvert^{p - 2} \), and writing
	\( N_{w}(z) = \int_{0}^{1} (1 - t)F''(w + tz)\, z^{2} \dd t \) we obtain, for all real
	numbers \( w, z, z_{1}, z_{2}, a, b \),
	\begin{align}
		\lvert N_{w}(z) \rvert &\leq C_{p}\, \big( \lvert w \rvert^{p - 2}\, \lvert z \rvert^{2} +
		\lvert z \rvert^{p} \big), \label{lotaylor1}\\
		\lvert N_{w}(z_{1}) - N_{w}(z_{2}) \rvert &\leq C_{p}\, ( \lvert w \rvert + \lvert z_{1} \rvert +
		\lvert z_{2} \rvert)^{p - 2}( \lvert z_{1} \rvert + \lvert z_{2} \rvert)\, \lvert z_{1} - z_{2} \rvert,
		\label{lotaylor2}\\
		\big||a|^{p - 1} - \lvert b \rvert^{p - 1} \big|&\leq C_{p}\, ( \lvert a \rvert + \lvert b \rvert)^{p
			- 2}\, \lvert a - b \rvert.\label{lotaylor3}
	\end{align}
	For the second inequality, write
	\( N_{w}(z_{1}) - N_{w}(z_{2}) = \int_{0}^{1} \big[F'(w + z_{2} + t(z_{1} - z_{2})) - F'(w) \big](z_{1} - z_{2}) \dd t \),
	and use
	\( \lvert F'(w + x) - F'(w) \rvert \leq C_{p}( \lvert w \rvert + \lvert x \rvert)^{p - 2} \lvert x \rvert \).
	When \( 1 < p \leq 2 \), the derivative \( F'(t) = p \lvert t \rvert^{p - 1} \) is
	H\"older continuous with exponent \( p - 1 \). Integrating that difference gives instead
	\begin{align}
		\lvert N_{w}(z) \rvert &\leq C_{p}\, \lvert z \rvert^{p}, \label{lotaylor4}\\
		\lvert N_{w}(z_{1}) - N_{w}(z_{2}) \rvert &\leq C_{p}\, ( \lvert z_{1} \rvert +
		\lvert z_{2} \rvert)^{p - 1}\, \lvert z_{1} - z_{2} \rvert, \label{lotaylor5}\\
		\big||a|^{p - 1} - \lvert b \rvert^{p - 1} \big|&\leq C_{p}\, \lvert a - b \rvert^{p
			- 1}.\label{lotaylor6}
	\end{align}
	The constants in~\equ{lotaylor4}--\equ{lotaylor6} do not depend on \( w \). They will
	be used when \( p \leq 2 \), that is, when \( s \leq \frac{1}{3} \), including near the
	zeros of the signed approximation.
	
	\subsection{The parameters and the inner inverse}\label{seclowinner}
	
	We write \( d \) for the scale parameter and \( R \) for the rescaled cutoff radius.
	\( h^{2 - 2 s} \) and \( h^{\theta_{s}} \) will bound the inner and the
	outer corrections, respectively. In this range we take
	\be \label{loparameters}
	\mu = d\, h^{2}, \qquad d \in I_{s} := \big[\tfrac{1}{2} d_{s},\, 2 d_{s} \big], \qquad
	R = k,
	\ee
	where \( d_{s} \) and \( \theta_{s} \) are the numbers defined in \equ{lowconstants}. We
	use the bubbles \( B_{j} \) of \equ{sphericalbubbles}, now with this value of \( \mu \),
	and \( S_{k} = \sum_{j} B_{j} \). We use \( \epsilon = \mu/(1 + r_{\mu}) \) in the
	transports \( \mathcal{H}_{j} \) of~\equ{transport}, in the sources \( J_{j} \) of
	\equ{Jacobisource} and in the rescalings~\equ{sourcerescaling}
	and~\equ{functionrescaling}. The cutoffs \( \chi_{j} \) and \( \chi \) are defined
	in~\equ{cutoffs}. Since \( \epsilon = \frac{1}{2} \mu(1 + O(\mu^{2})) \), we have
	\[
	C_{s}^{-1} h^{2 - 2 s} \, \leq\, \epsilon^{1 - s} \, \leq\, C_{s}\, h^{2 - 2 s}, \qquad R^{2 s - 2} = h^{2 - 2 s}, \qquad
	h^{2 s} = o(h^{\theta_{s}}) \ass k \to \infty,
	\]
	uniformly for \( d \in I_{s} \). The last relation holds because
	\( \theta_{s} \leq s/4 < 2 s \). Let
	\( \widehat{\chi}(Y) = \chi_{1}(\sigma_{1}(\epsilon Y)) = \chi_{0}(\epsilon Y) \). Since
	\( h/\epsilon = (1 + r_{\mu})/(dh) \), there is a constant \( C_{1} > 1 \) such that, for
	every \( d \in I_{s} \),
	\be \label{locutoffradius}
	\operatorname{supp}\widehat{\chi} \subset B_{C_{1} R}, \qquad
	\widehat{\chi} = 1\ \text{ in } B_{R/C_{1}}.
	\ee
	In particular, since \( U(Y) \approx _{s}(1 + \lvert Y \rvert)^{2 s - 2} \),
	\be \label{loUlower}
	U \geq C_{s}^{-1} h^{2 - 2 s}\ \text{ on }\operatorname{supp}\widehat{\chi}, \qquad
	U \leq C_{s}\, h^{2 - 2 s}\ \text{ on }\operatorname{supp}(1 - \widehat{\chi}).
	\ee
	
	The natural inner source has decay \( (1 + \lvert Y \rvert)^{-4 s} \), as measured by the
	norm \( \norm{\cdot}_{**} \) of~\equ{commonsourcenorm}. For \( s < \frac{1}{2} \) its
	potential has the slower decay \( (1 + \lvert Y \rvert)^{-2 s} \), which determines the
	first inner norm, given by
	\[
	\norm{v}_{X} \, =\, \sup_{Y \in \R^{2}} (1 + \lvert Y \rvert)^{2 s}\, \lvert v(Y) \rvert.
	\]
	The inner functions are continuous and even separately in \( Y_{1} \) and \( Y_{2} \). The sources have the same symmetries and are bounded and measurable. Recall from
	\equ{inneroperator} and~\equ{defZ0} that
	\[
	L_{0} \, =\, (-\Delta)^{s} - p\, \gamma\, U^{p - 1}, \qquad Z_{0} \, =\, Y \cdot \nabla U + (1 - s)\, U.
	\]
	The translation modes are each odd in one coordinate, so \( Z_{0} \) spans the even bounded kernel of \( L_{0} \). To recover the full decay of the bubble
	beyond the cutoff radius we also use, for \( R \geq 1 \), the weight
	\[
	\omega_{R}(Y) =
	\begin{cases}
		(1 + \lvert Y \rvert)^{-2 s}, & \lvert Y \rvert \leq R, \\
		(1 + R)^{2 - 4 s}(1 + \lvert Y \rvert)^{2 s - 2}, & \lvert Y \rvert > R,
	\end{cases}
	\qquad
	\norm{v}_{R} = \sup_{Y \in \R^{2}} \frac{\lvert v(Y) \rvert}{\omega_{R}(Y)}.
	\]
	The two expressions agree at \( \lvert Y \rvert = R \). Since \( 2 - 4 s > 0 \), we have
	\( (1 + \lvert Y \rvert)^{-2 s} \leq (1 + R)^{2 - 4 s}(1 + \lvert Y \rvert)^{2 s - 2} \)
	for \( \lvert Y \rvert \leq R \), and consequently
	\be \label{lohybridU}
	\norm{v}_{X} \, \leq\, \norm{v}_{R}, \qquad \lvert v \rvert \, \leq\, C_{s}\, R^{2 - 4 s}\,
	\norm{v}_{R}\, U \inn \R^{2}.
	\ee
	
	\begin{lemma}\label{loinnerinverse}
		Let \( 0 < s < \frac{1}{2} \). Every source \( f \), even in \( Y_{1} \) and in
		\( Y_{2} \), with \( \norm{f}_{**} < \infty \), admits a unique pair \( (v, c) \), with
		\( v \) continuous and even, such that
		\be \label{loprojected}
		L_{0} v = f + c\, U^{p - 1} Z_{0}, \qquad \int_{\R^{2}} U^{p - 1} Z_{0}\, v = 0, \qquad
		\norm{v}_{X} + \lvert c \rvert \leq C_{s}\, \norm{f}_{**}.
		\ee
		The same holds for \( L_{0} + q \) in place of \( L_{0} \), if \( q \) is even and its
		norm as a multiplication operator from \( \norm{\cdot}_{X} \) to \( \norm{\cdot}_{**} \)
		is sufficiently small. Assume also \( L_{0} + q = (-\Delta)^{s} - b_{R} \) with \( b_{R} \) supported in \( B_{CR} \),
		\( \lvert b_{R} \rvert \leq C\, U^{p - 1} \), and \( f \) supported in \( B_{CR} \), for fixed
		\( C \). Then
		\be \label{lohybridbound}
		\norm{v}_{R} + \lvert c \rvert \, \leq\, C_{s}\, \norm{f}_{**},
		\ee
		uniformly in \( R \). Moreover \( v/U \) has a finite limit at infinity.
	\end{lemma}
	
	\begin{proof}
		Denote the Euclidean Riesz potential by \( I_{2 s} = (-\Delta)^{-s} \). Its kernel is
		proportional to \( \lvert X - Y \rvert^{2 s - 2} \) with a positive constant. We first prove
		\be \label{lorieszdecay}
		\int_{\R^{2}}\, \lvert X - Y \rvert^{2 s - 2}(1 + \lvert Y \rvert)^{-4 s} \dd Y \leq C_{s}\, (1 +
		\lvert X \rvert)^{-2 s}.
		\ee
		Suppose \( r = \lvert X \rvert \geq 2 \). For \( \lvert Y \rvert < r/2 \) we have
		\( \lvert X - Y \rvert \geq r/2 \), so this part of the integral is bounded by
		\[
		C_{s}\, r^{2 s - 2} \int_{\lvert Y \rvert < r/2} (1 + \lvert Y \rvert)^{-4 s} \dd Y
		\leq C_{s}\, r^{2 s - 2} r^{2 - 4 s} = C_{s}\, r^{-2 s},
		\]
		where we used \( 4 s < 2 \). For \( \lvert X - Y \rvert < r/2 \) we have
		\( \lvert Y \rvert \approx r \) and obtain
		\[
		C_{s}\, r^{-4 s} \int_{\lvert X - Y \rvert < r/2}\, \lvert X - Y \rvert^{2 s - 2} \dd Y
		\, =\, C_{s}\, r^{-2 s}.
		\]
		It remains to consider \( \lvert Y \rvert \geq r/2 \),
		\( \lvert X - Y \rvert \geq r/2 \). If \( \lvert Y \rvert \geq 2 r \) the integrand is
		bounded by \( C_{s} \lvert Y \rvert^{-2 - 2 s} \). Elsewhere the integrand is at most \( C_{s} r^{2 s - 2} r^{-4 s} \) on a set of area \( O(r^{2}) \). This gives \( C_{s} r^{-2 s} \) for either contribution. For bounded \( X \) we use local
		integrability. This proves~\equ{lorieszdecay}, or equivalently \( \norm{I_{2 s} f}_{X} \leq C_{s} \norm{f}_{**} \).
		
		Write \( (I - K)v = I_{2 s} f \) with \( Kv = I_{2 s}(p \gamma U^{p - 1} v) \). For compactness of \( K \) in the space of continuous functions with finite norm \( \norm{\cdot}_{X} \) we use the identity \( (2 - 2 s)(p - 1) = 4 s \), which gives
		\[
		\lvert U^{p - 1} v \rvert \, \leq\, C_{s}\, \norm{v}_{X}(1 + \lvert Y \rvert)^{-6 s}.
		\]
		First keep just the source in \( B_{L} \). For \( \norm{v}_{X} \leq1 \) the potentials are
		equicontinuous locally and decay uniformly as \( (1 + \lvert X \rvert)^{2 s - 2} \). Since \( 2 - 2 s > 2 s \) this suffices for uniform decay of the weighted tails.
		
		We estimate the operator norm of the omitted part by \( C_{s} L^{-2 s} \). For \( r = \lvert X \rvert \) split the potential of \( (1 + \lvert Y \rvert)^{-6 s} \mathbf{1}_{\lvert Y \rvert > L} \) as before. Consider the annulus \( L < \lvert Y \rvert < r/2 \), assuming of course \( r > 2 L \). For \( 6 s < 2 \) we bound the integral by \( C_{s} r^{2 s - 2} r^{2 - 6 s} = C_{s} r^{-4 s} \), giving at most \( C_{s} L^{-2 s} \) after multiplication by \( (1 + r)^{2 s} \).
		For \( 6 s > 2 \) we obtain \( C_{s} r^{2 s - 2} L^{2 - 6 s} \) and recall that
		\[
		(1 + r)^{2 s} r^{2 s - 2} L^{2 - 6 s} \, \leq\, C_{s}\, L^{-2 s},
		\]
		since \( 4 s - 2 < 0 \). For \( 6 s = 2 \), that is \( s = 1/3 \), we get \( C_{s} r^{-4 s} \log (r/L) \). To estimate the logarithmic factor set \( r = L \rho \). Then
		\[
		C_{s}\, L^{-2 s} \rho^{-2 s}\, \log \rho \, \leq\, C_{s}\, L^{-2 s}, \qquad \rho \, \geq\,2.
		\]
		For the part near the pole and for \( \lvert Y \rvert > \max\{L, 2 r\} \) we get in either case
		\( C_{s}(1 + r)^{2 s} \max\{L, r\}^{-4 s} \leq C_{s} L^{-2 s} \). In particular there is no loss
		at \( s = 1/3 \) of a factor \( \log L \). This proves compactness of \( K \) without an integrability assumption on the source.
		
		By~\cite{DDS}, the even kernel of \( I - K \) is spanned by
		\( Z_{0} \). Evaluate the continuous functional \( g \mapsto \int U^{p - 1} Z_{0}\, g \) on \( (I - K)v \) for any \( v \). We get zero. In fact \( I_{2 s}(U^{p - 1} Z_{0}) = Z_{0}/(p \gamma) \) and the Riesz kernel is symmetric, the integrals being absolutely convergent. There is no
		other condition, for the functional is nonzero and the range has codimension one by the Fredholm
		alternative. On \( I_{2 s} f \) we get \( (p \gamma)^{-1} \int fZ_{0} \). For absolute convergence note that the potential of \( U^{p - 1} \lvert Z_{0} \rvert \) is bounded by \( C_{s} U \) in view of~\equ{Z0formula}, and that \( \lvert f \rvert\, U \leq C_{s} \norm{f}_{**}(1 + \lvert Y \rvert)^{-2 - 2 s} \). Take
		\[
		c \, =\, -\frac{\int_{\R^{2}} fZ_{0}}{\int_{\R^{2}} U^{p - 1} Z_{0}^{2}},
		\]
		so that \( I_{2 s}(f + cU^{p - 1} Z_{0}) \) belongs to the range. Orthogonality fixes the
		multiple of \( Z_{0} \), and the bounded inverse theorem yields~\equ{loprojected} on this
		subspace. Move \( qv \) to the right and apply the Neumann series.
		
		Put \( A = \norm{f}_{**} \). To supplement the estimate \( \norm{v}_{X} + \lvert c \rvert \leq C_{s} A \), use the identities \( L_{0} + q = (-\Delta)^{s} - b_{R} \) and \( I_{2 s}(U^{p - 1} Z_{0}) = Z_{0}/(p \gamma) \) to write
		\[
		v \, =\, I_{2 s}(b_{R} v + f) + \frac{c}{p\, \gamma}\, Z_{0}.
		\]
		In view of \( \lvert b_{R} v \rvert \leq C_{s} U^{p - 1} A(1 + \lvert Y \rvert)^{-2 s} \) we see
		that \( g = b_{R} v + f \) is supported in \( B_{CR} \) and that
		\[
		\lvert g(Y) \rvert \leq C_{s} A(1 + \lvert Y \rvert)^{-4 s}, \qquad
		\int_{B_{CR}} \lvert g \rvert \leq C_{s} A R^{2 - 4 s}.
		\]
		When \( \lvert Y \rvert > 2 CR \), the inequality \( \lvert Y - Y' \rvert \geq \lvert Y \rvert /2 \) holds on this ball and we have
		\[
		\lvert I_{2 s} g(Y) \rvert \leq C_{s} A R^{2 - 4 s} \lvert Y \rvert^{2 s - 2}
		\leq C_{s} A\, \omega_{R}(Y), \qquad
		\lvert cZ_{0} \rvert \leq C_{s} A U \leq C_{s} A\, \omega_{R}.
		\]
		On \( \lvert Y \rvert \leq R \) we already have the required bound in \( X \). We can use it also on \( R < \lvert Y \rvert \leq 2 CR \), since \( (2 - 2 s) - 2 s = 2 - 4 s \) and
		\[
		(1 + \lvert Y \rvert)^{2 - 4 s} \, \leq\, (2 C + 1)^{2 - 4 s}(1 + R)^{2 - 4 s}.
		\]
		This proves~\equ{lohybridbound}. Expanding the potential of \( g \) at infinity gives the
		limit of \( v/U \).
	\end{proof}
	
	For the nonlinear argument take the norm \( \norm{\cdot}_{R} \), impose the orthogonality
	of~\equ{loprojected} and require continuity of \( v/U \) at infinity. Denote this space by \( \mathcal{X}_{R} \). For fixed \( R \) the weights \( \omega_{R} \) and \( U \) are comparable
	with constants depending on \( R \), hence the space is complete. For compactly supported
	sources the lemma gives a bound in \( \mathcal{X}_{R} \) on the perturbed inverse independent of
	\( R \).
	
	\subsection{The polygon and the size of its error}\label{seclowerror}
	
	We need the sum of the tails both off the circle, where it tends to zero and we can thus use the
	standard bubble, and at a vertex. There, omitting that vertex, we get a term of order one which
	determines the scale. Put
	\[
	W_{k} \, =\, 1 - S_{k}, \qquad E \, =\, \gamma \Big\{F(W_{k}) - 1 + \sum_{j} B_{j}^{p} \Big\}.
	\]
	The identities \( P1 = \gamma \) and \( PB_{j} = \gamma B_{j}^{p} \) give \( PW_{k} = \gamma F(W_{k}) - E \).
	
	\begin{lemma}\label{lopolygon}
		Let \( t = \operatorname{dist}(z, E) \). On the support of \( 1 - \chi \),
		\be \label{losumouter}
		S_{k}(z) \leq C_{s}\, \Big(\frac{h}{t + h} \Big)^{1 - 2 s}, \qquad
		\sum_{j} B_{j}(z)^{p} \leq C_{s}\, \Big(\frac{h}{t + h} \Big)^{1 + 2 s}.
		\ee
		On the support of \( \chi_{j} \),
		\be \label{losumcore}
		\sum_{l \neq j} B_{l} \, \leq\, C_{s}, \qquad
		\Big|\nabla_{\Sph} \sum_{l \neq j} B_{l} \Big| \, \leq\, C_{s}\, h^{-1}.
		\ee
		Finally,
		\be \label{lovertexsum}
		\sum_{j \neq 1}\, \lvert e_{j} - e_{1} \rvert^{2 s - 2} = \Sigma_{s}\, k^{2 - 2 s} + O_{s}(k) \ass k \to \infty, \qquad
		\Sigma_{s} = 2^{2 s - 1} \pi^{2 s - 2} \zeta(2 - 2 s) > 0,
		\ee
		where \( \zeta(2 - 2 s) = \sum_{l \geq 1} l^{2 s - 2} \) is a convergent series.
	\end{lemma}
	
	\begin{proof}
		By~\equ{loparameters}, \( \mu^{1 - s} = d^{1 - s} h^{2 - 2 s} \leq C_{s} h^{2 - 2 s} \)
		and \( \mu^{1 + s} = (\mu^{1 - s})^{p} \leq C_{s} h^{2 + 2 s} \).
		Formula~\equ{denominator} shows that, where
		\( \lvert z - e_{j} \rvert \geq \eta_{0} h \), we have
		\( 1 - r_{\mu} z \cdot e_{j} \geq \frac{1}{4} \lvert z - e_{j} \rvert^{2} \) for \( k \)
		large, and therefore
		\[
		B_{j}(z) \leq C_{s}\, h^{2 - 2 s}\, \lvert z - e_{j} \rvert^{2 s - 2}, \qquad
		B_{j}(z)^{p} \leq C_{s}\, h^{2 + 2 s}\, \lvert z - e_{j} \rvert^{-2 - 2 s}.
		\]
		On the support of \( 1 - \chi \) all the distances to the vertices are at least
		\( \eta_{0} h \). The positive sum estimate~\equ{positivesum} holds for every exponent
		\( q > 1 \). It only uses the placement of the vertices. With \( q = 2 - 2 s > 1 \) it
		gives
		\[
		S_{k} \, \leq\, C_{s}\, h^{2 - 2 s} h^{-1}(t + h)^{2 s - 1} \, =\, C_{s}\, \Big(\frac{h}{t + h} \Big)^{1 - 2 s},
		\]
		and with \( q = 2 + 2 s \) it gives the second estimate in~\equ{losumouter}.
		
		On the support of \( \chi_{1} \), as in Step~3 of the proof of Lemma~\ref{quadrature}, we
		have \( \lvert z - e_{l} \rvert \geq c\, h\, m_{l} \) for \( l \neq 1 \), with
		\( m_{l} = \min \{l - 1, k - l + 1\} \). Hence
		\[
		\sum_{l \neq 1} B_{l} \leq C_{s}\, h^{2 - 2 s} \sum_{m \geq 1} (hm)^{2 s - 2}
		= C_{s} \sum_{m \geq 1} m^{2 s - 2} \leq C_{s},
		\]
		since \( 2 - 2 s > 1 \). For the gradient we use, as in Step~4 of that proof,
		\( \lvert \nabla_{\Sph} B_{l} \rvert \leq C_{s} \mu^{1 - s} \lvert z - e_{l} \rvert^{2 s - 3} \).
		Thus
		\( \sum_{l \neq 1} \lvert \nabla_{\Sph} B_{l} \rvert \leq C_{s} h^{2 - 2 s} \sum_{m \geq 1} (hm)^{2 s - 3} \leq C_{s} h^{-1} \).
		By symmetry the same holds on every core. This proves~\equ{losumcore}.
		
		For~\equ{lovertexsum} we use \( \lvert e_{j} - e_{1} \rvert = 2 \sin (\pi(j - 1)/k) \).
		By symmetry of \( l \mapsto k - l \), it is enough to consider \( 1 \leq l \leq k/2 \).
		There \( 2 k \sin (\pi l/k) \geq 4 l \), and
		\( 2 k \sin (\pi l/k) = 2 \pi l\, (1 + O(l^{2}/k^{2})) \). Hence
		\[
		\begin{aligned}
			k^{2 s - 2} \sum_{1 \leq l \leq k/2} \Big(2 \sin \frac{\pi l}{k} \Big)^{2 s - 2}
			&= \sum_{1 \leq l \leq k/2} (2 \pi l)^{2 s - 2} + O_{s} \Big(k^{-2} \sum_{l \leq k/2} l^{2 s} \Big)\\
			&= (2 \pi)^{2 s - 2} \zeta(2 - 2 s) + O_{s}(k^{2 s - 1}) \ass k \to \infty,
		\end{aligned}
		\]
		where we also used \( \sum_{l > k/2} l^{2 s - 2} = O_{s}(k^{2 s - 1}) \). Adding the two
		halves gives~\equ{lovertexsum}, since
		\( 2(2 \pi)^{2 s - 2} = 2^{2 s - 1} \pi^{2 s - 2} \).
	\end{proof}
	
	\medskip\noindent\textit{The outer error.}
	We take $q \, =\, \frac{2}{s}.$
	In particular \( q > 1/s \), as required in Lemma~\ref{loreferenceinverse}. On the support of
	\( 1 - \chi \), \( W_{k} \) is bounded, by \equ{losumouter}. The mean value theorem gives
	\[
	\lvert (1 - \chi)E \rvert \, \leq\, C_{s}(1 - \chi) \Big(S_{k} + \sum_{j} B_{j}^{p} \Big).
	\]
	We integrate the estimate~\equ{losumouter} in the direction transverse to the equator. In the
	coordinates \( (z_{3}, \theta) \), \( dA = dz_{3} \dd \theta \) and \( \lvert z_{3} \rvert \leq t \leq \sqrt2 \lvert z_{3} \rvert \) as in Subsection~\ref{outerprobsol}. For \( b > 0 \),
	\[
	\int_{0}^{1} \Big(\frac{h}{t + h} \Big)^{bq} \dd t \leq C_{s}
	\begin{cases}
		h^{bq}, & bq < 1, \\
		h\, (1 + \lvert \log h \rvert), & bq = 1, \\
		h, & bq > 1,
	\end{cases}
	\]
	so that the \( L^{q} \) norm of \( (h/(t + h))^{b} \) is at most
	\( C_{s} h^{\min \{b, 1/q\}}(1 + \lvert \log h \rvert)^{1/q} \). Here
	\( b \in \{1 - 2 s, 1 + 2 s\} \) and \( 1/q = s/2 \). Since
	\( \theta_{s} = \frac{1}{4} \min \{s, 1 - 2 s\} < \min \{1 - 2 s, s/2\} \) strictly, the
	logarithm is absorbed and we obtain
	\be \label{looutererror}
	\norm{(1 - \chi)E}_{q} \, \leq\, C_{s}\, h^{\theta_{s}}.
	\ee
	We also need convergence of the coefficient in the outer linearized equation:
	\be \label{loAk}
	A_{k} \, =\, p\, \gamma \big[(1 - \chi)\, \lvert W_{k} \rvert^{p - 1} - 1 \big], \qquad \norm{A_{k}}_{q}
	\, =\, o(1) \ass k \to \infty.
	\ee
	Indeed, \( S_{k} \) stays bounded on the support of \( 1 - \chi \), where
	\[
	\big||1 - S_{k}|^{p - 1} - 1 \big| \, \leq\, C_{s}(S_{k} + S_{k}^{p - 1})
	\]
	whether \( p \leq2 \) or \( p > 2 \). Since \( S_{k} \to0 \) off \( E \) we can use dominated
	convergence. As for \( -p \gamma \chi \), its norm in \( L^{q} \) tends to zero because its
	support has area \( O(kh^{2}) = O(h) \). The estimates are uniform
	for \( d \in I_{s} \).
	
	\medskip\noindent\textit{The inner approximation.}
	In the first inner chart we write
	\be \label{loinnerapprox}
	\mathcal{W}(Y) = \epsilon^{1 - s} U(\epsilon Y)\, W_{k}(\sigma_{1}(\epsilon Y)) = -U(Y) + V_{1}(Y),
	\qquad
	V_{1} = \epsilon^{1 - s} U(\epsilon Y) \Big[1 - \sum_{j \neq 1} B_{j} \Big](\sigma_{1}(\epsilon Y)).
	\ee
	Here we used~\equ{chartbubble}, which gives \( \widehat{B_{1}} = U \). Since
	\( \epsilon^{1 - s} U(\epsilon Y) \leq C_{s} h^{2 - 2 s} \), \equ{losumcore} and
	\equ{loUlower} give, on the support of \( \widehat{\chi} \),
	\be \label{loV1bound}
	\lvert V_{1} \rvert \leq C_{s}\, h^{2 - 2 s}, \qquad U \geq C_{s}^{-1} h^{2 - 2 s}, \qquad
	\lvert \mathcal{W} \rvert \leq C_{s}\, U.
	\ee
	Rescaling the error we obtain the identity
	\be \label{loinnererrorformula}
	\gamma^{-1} \wt{E} \, =\, F(-U + V_{1}) + U^{p} + \sum_{j \neq 1} \wt{B_{j}^{p}}
	-\epsilon^{s + 1} U(\epsilon Y)^{p},
	\ee
	where the last term comes from rescaling the constant \( F(1) = 1 \). In view of \( F(-U) = -U^{p} \) the mean value theorem gives \( \lvert F(-U + V_{1}) + U^{p} \rvert \leq C_{s}(U + \lvert V_{1} \rvert)^{p - 1} \lvert V_{1} \rvert \leq C_{s} h^{2 - 2 s} U^{p - 1} \) on the support of
	\( \widehat{\chi} \). By~\equ{innerweightrules} the weighted norm is at most \( C_{s} h^{2 - 2 s} \). The remote powers are bounded on the core, by
	\equ{losumcore}, and
	\( \epsilon^{s + 1} = (\epsilon^{1 - s})^{p} \leq C_{s} h^{(2 - 2 s)p} \). Thus the last two
	terms in~\equ{loinnererrorformula} are bounded by \( C_{s} h^{(2 - 2 s)p} \), and on
	\( B_{C_{1} R} \) their weighted norm is at most
	\( C_{s} h^{(2 - 2 s)p} R^{4 s} = C_{s} h^{2 - 2 s} \), since \( (2 - 2 s)p = (2 - 2 s) + 4 s \). We
	conclude that
	\be \label{loinnererrorbound}
	\norm{\widehat{\chi}\, \wt{E}}_{**} \, \leq\, C_{s}\, h^{2 - 2 s}.
	\ee
	
	\medskip\noindent\textit{The inner potential.}
	For the inner linearization we have the perturbation
	\be \label{loqk}
	q_{k} = p\, \gamma \big[U^{p - 1} - \widehat{\chi}\, \lvert \mathcal{W} \rvert^{p - 1} \big], \qquad
	\norm{q_{k} v}_{**} \leq C_{s}\, h^{2 s}\, \norm{v}_{X}.
	\ee
	Recall that \( \lvert v \rvert \leq \norm{v}_{X}(1 + \lvert Y \rvert)^{-2 s} \).
	By~\equ{innerweightrules}, the part \( (1 - \widehat{\chi})U^{p - 1} \) contributes at
	most
	\[
	C_{s} \sup_{\lvert Y \rvert \geq R/C_{1}}(1 + \lvert Y \rvert)^{-2 s}
	\, \leq\, C_{s}\, R^{-2 s} \, =\, C_{s}\, h^{2 s}.
	\]
	On the support of \( \widehat{\chi} \) we distinguish two cases.
	If \( p \leq2 \), by~\equ{lotaylor6} we have
	\( \big|U^{p - 1} - \lvert \mathcal{W} \rvert^{p - 1} \big|
	\leq C_{s} \lvert V_{1} \rvert^{p - 1} \leq C_{s} h^{(2 - 2 s)(p - 1)} \).
	The contribution is bounded by
	\[
	C_{s}\, h^{(2 - 2 s)(p - 1)} \sup_{\lvert Y \rvert \leq C_{1} R}(1 + \lvert Y \rvert)^{2 s}
	= C_{s}\, h^{(2 - 2 s)(p - 1)} R^{2 s} = C_{s}\, h^{2 s},
	\]
	since \( h^{(2 - 2 s)(p - 1)} = h^{4 s} \).
	If \( p > 2 \), then \( s > 1/3 \). By~\equ{lotaylor3},
	\( \big|U^{p - 1} - \lvert \mathcal{W} \rvert^{p - 1} \big| \leq
	C_{s} U^{p - 2} \lvert V_{1} \rvert \leq C_{s} h^{2 - 2 s} U^{p - 2} \).
	This time we use \( (2 - 2 s)(p - 2) = 6 s - 2 \) and obtain the bound
	\[
	C_{s}\, h^{2 - 2 s} \sup_{\lvert Y \rvert \leq C_{1} R} (1 + \lvert Y \rvert)^{2 s - (6 s - 2)}
	= C_{s}\, h^{2 - 2 s} R^{2 - 4 s} = C_{s}\, h^{2 s}.
	\]
	This proves~\equ{loqk}. Moreover
	\( L_{0} + q_{k} = (-\Delta)^{s} - p \gamma \widehat{\chi} \lvert \mathcal{W} \rvert^{p - 1} \).
	The potential vanishes outside \( B_{C_{1} R} \) and is bounded by \( C_{s} U^{p - 1} \)
	according to \equ{loV1bound}. We may thus apply the last part of Lemma~\ref{loinnerinverse}
	to \( L_{0} + q_{k} \) with constants independent of \( k \) and \( d \).
	
	\subsection{The exact equations and the two contractions}
	\label{seclowcorrection}
	
	Fix \( d \in I_{s} \) and look for a solution of \( P \UU = \gamma F(\UU) \) of the form
	\[
	\UU \, =\, W_{k} + \Phi + \psi, \qquad \Phi \, =\, \sum_{j} \mathcal{H}_{j} \vp,
	\]
	where \( \vp \in \mathcal{X}_{R} \) is even in each variable and \( \psi \) is a continuous
	function in \( X_{k} \). With \( N_{w} \) as above, set
	\[
	S \, =\, E + p\, \gamma \lvert W_{k} \rvert^{p - 1}(\Phi + \psi) + \gamma N_{W_{k}}(\Phi + \psi).
	\]
	In particular \( P(\Phi + \psi) = S \). Rotating one vertex into another we see that a single
	coefficient \( c \) suffices in the splitting
	\be \label{loexactsplit}
	P \psi \, =\, (1 - \chi)S, \qquad P(\mathcal{H}_{j} \vp) \, =\, \chi_{j} S + c\, J_{j} \quad (1 \leq j \leq k).
	\ee
	On summing we are left with
	\be \label{loresidual}
	P(W_{k} + \Phi + \psi) - \gamma F(W_{k} + \Phi + \psi) \, =\, c \sum_{j} J_{j}.
	\ee
	We choose \( d \) so that \( c = 0 \). By Lemma~\ref{loreferenceinverse} we can invert \( P - p \gamma \) in \( X_{k} \) without any scalar condition on \( \psi \). We keep \( d \) fixed in
	both contractions, using the same \( \epsilon \) in each \( \mathcal{H}_{j} \).
	
	\medskip\noindent\textit{The outer problem for a fixed inner function.}
	Suppose that \( A = \norm{\vp}_{R} \leq M\, h^{2 - 2 s} \). The number \( M \) will be chosen
	independently of \( k \) and \( d \). Formula~\equ{lohybridU} gives \( \lvert \vp \rvert \leq
	C_{s} AR^{2 - 4 s} U \) globally, so that \( \lvert \mathcal{H}_{j} \vp \rvert \leq
	C_{s} AR^{2 - 4 s} B_{j} \). By~\equ{losumouter} and~\equ{losumcore},
	\be \label{lotails}
	\lvert \Phi \rvert \leq C_{s}\, A\, R^{2 - 4 s}\ \text{ on }\operatorname{supp}(1 - \chi), \qquad
	\Big| \sum_{j \neq 1} \mathcal{H}_{j} \vp \Big| \leq C_{s}\, A\, R^{2
		- 4 s}\ \text{ on }\operatorname{supp}\chi_{1}.
	\ee
	Since the dependence on \( \vp \) is linear, these bounds apply also to differences. Recall that
	\( h^{2 - 2 s} R^{2 - 4 s} = h^{2 - 2 s} h^{-(2 - 4 s)} = h^{2 s} = o(h^{\theta_{s}}) \) as \( k \to \infty \).
	
	Moving the reference linearization to the left we can write
	\be \label{loouterequation}
	(P - p\, \gamma) \psi = A_{k} \psi + p\, \gamma(1 - \chi)\, \lvert W_{k} \rvert^{p - 1} \Phi
	+ (1 - \chi) \big\{E + \gamma N_{W_{k}}(\Phi + \psi) \big\}.
	\ee
	Indeed on the right we have \( (1 - \chi)S - p \gamma \psi \) with \( A_{k} \) as
	in~\equ{loAk}. We use \( \TT \) from Lemma~\ref{loreferenceinverse} with \( q = 2/s \). Let
	\( z = AR^{2 - 4 s} + \norm{\psi}_{\infty} \). By~\equ{looutererror} and \equ{lotails} the
	first three terms have \( L^{q} \) norm bounded by \( C_{s} \big(h^{\theta_{s}} + AR^{2 - 4 s} + \norm{A_{k}}_{q} \norm{\psi}_{\infty} \big) \). On the support of \( 1 - \chi \) the function \( W_{k} \) stays bounded. Thus for either range of the exponent we obtain from
	\equ{lotaylor1}--\equ{lotaylor5}
	\[
	\lvert N_{W_{k}}(\Phi + \psi) \rvert \leq C_{s}(z^{p} + z^{2}), \qquad
	\lvert N_{W_{k}}(\Phi_{1} + \psi_{1}) - N_{W_{k}}(\Phi_{2} + \psi_{2}) \rvert \leq C_{s}(z^{p - 1}
	+ z) \big( \lvert \Phi_{1} - \Phi_{2} \rvert + \lvert \psi_{1} - \psi_{2} \rvert \big),
	\]
	where for two inputs \( z \) stands for the larger value. For the map \( \psi \mapsto \TT[\text{right-hand side of }
	\equ{loouterequation}] \) this gives
	\[
	\norm{\TT[\cdots]}_{\infty} \leq C_{*} \big(h^{\theta_{s}} + AR^{2 - 4 s} \big) + C_{s}\, \big\{\norm{A_{k}}_{q}\,
	\norm{\psi}_{\infty} + z^{p} + z^{2} \big\},
	\]
	where \( C_{*} \) depends on \( s \) alone. Its Lipschitz constant as a function of \( \psi \) is bounded by \( C_{s}(\norm{A_{k}}_{q} + z^{p - 1} + z) \). Once \( M \) is fixed, take \( k \) large enough for \( MR^{2 - 4 s} h^{2 - 2 s} = Mh^{2 s} \leq h^{\theta_{s}} \) to hold. This map takes the ball \( \norm{\psi}_{\infty} \leq M_{1} h^{\theta_{s}} \) into itself for \( M_{1} = 4 C_{*} \) and is contractive for large \( k \), as \( \norm{A_{k}}_{q} = o(1) \) and \( z = O(h^{\theta_{s}}) = o(1) \) when \( k \to \infty \). Denote the solution by \( \psi = \psi(\vp) \). Applying these estimates to differences and absorbing the small multiple of the
	difference of the outer corrections we obtain
	\be \label{lopsi}
	\norm{\psi(\vp)}_{\infty} \leq M_{1}\, h^{\theta_{s}}, \qquad
	\norm{\psi(\vp_{1}) - \psi(\vp_{2})}_{\infty} \leq C_{s}\, R^{2 - 4 s}\, \norm{\vp_{1} - \vp_{2}}_{R}.
	\ee
	The change to inner variables compensates for \( R^{2 - 4 s} \) in the latter estimate.
	
	\medskip\noindent\textit{The rescaled inner equation.}
	It is enough by symmetry to write the equation for \( j = 1 \). Let us set in this chart
	\[
	V_{2}(Y) = \epsilon^{1 - s} U(\epsilon Y) \Big[\psi
	+ \sum_{j \neq 1} \mathcal{H}_{j} \vp \Big](\sigma_{1}(\epsilon Y)),
	\]
	so that \( \Phi + \psi \) reads \( \vp + V_{2} \). With the outer solution inserted,
	the inner equation in~\equ{loexactsplit} becomes, since
	\( \wt{J_{1}} = U^{p - 1} Z_{0} \),
	\be \label{loinnerexact}
	(L_{0} + q_{k}) \vp = \widehat{\chi}\, \wt{E} + p\, \gamma\, \widehat{\chi}\,
	\lvert \mathcal{W} \rvert^{p - 1} V_{2}
	+ \gamma\, \widehat{\chi}\, N_{\mathcal{W}}(\vp + V_{2}) + c\, U^{p - 1} Z_{0},
	\ee
	where \( q_{k} \), defined in~\equ{loqk}, is independent of \( \vp \). On the support of \( \widehat{\chi} \) we use \equ{lopsi} and~\equ{lotails} as well as \( \epsilon^{1 - s} U(\epsilon Y) \leq C_{s} h^{2 - 2 s} \) to get
	\be \label{loV2bound}
	\lvert V_{2} \rvert \leq C_{s}\, h^{2 - 2 s} \big(h^{\theta_{s}} + Mh^{2 s} \big), \qquad
	\lvert V_{2, 1} - V_{2, 2} \rvert \leq C_{s}\, h^{2 s}\, \norm{\vp_{1} - \vp_{2}}_{R}.
	\ee
	For the second inequality we used~\equ{lopsi} and the identity \( h^{2 - 2 s} R^{2 - 4 s} = h^{2 s} \). It is this small factor that we gain in passing from the outer correction to the
	inner equation.
	
	\medskip\noindent\textit{Estimate of the nonlinear term.}
	Since on \( \lvert Y \rvert \leq C_{1} R \) we have \( (1 + \lvert Y \rvert)^{-2 s} \geq C_{s}^{-1} h^{2 s} \), for \( \norm{\vp}_{R} \leq Mh^{2 - 2 s} \) we deduce from
	\equ{loV2bound} that
	\be \label{lovbound}
	\lvert \vp + V_{2} \rvert \leq C_{s}\, M\, h^{2 - 2 s} \big\{(1 + \lvert Y \rvert)^{-2 s} + h^{\theta_{s}} \big\}, \qquad
	\lvert \Delta(\vp + V_{2}) \rvert \leq C_{s}\, \norm{\Delta \vp}_{R}\, (1 + \lvert Y \rvert)^{-2 s},
	\ee
	on the support of \( \widehat{\chi} \). Here \( \Delta \) stands for the difference
	corresponding to two choices of the inner function. If \( p \leq 2 \), \equ{lotaylor4} gives
	\be \label{lononlinearsmallp}
	\norm{\widehat{\chi}\, N_{\mathcal{W}}(\vp + V_{2})}_{**} \leq C_{s}\, M^{p}\, h^{2 - 2 s} \big(h^{2 sp}
	+ h^{p \theta_{s}} \big) = o(h^{2 - 2 s}) \ass k \to \infty.
	\ee
	Indeed, the contribution of \( \vp \) to the weighted norm is bounded by a constant times
	\[
	h^{(2 - 2 s)p} \sup_{\lvert Y \rvert \leq C_{1} R} (1 + \lvert Y \rvert)^{4 s - 2 sp} = h^{(2 - 2 s)p} R^{4 s - 2 sp} = h^{2 - 2 s + 2 sp},
	\]
	since \( 4 s - 2 sp \geq 0 \) and \( h^{(2 - 2 s)p} R^{4 s} = h^{2 - 2 s} \). The constant outer
	term has weighted size \( h^{(2 - 2 s)p + p \theta_{s}}\allowbreak R^{4 s} = h^{2 - 2 s + p \theta_{s}} \). By~\equ{lotaylor5},
	the Lipschitz constant of this term is at most
	\[
	\begin{aligned}
		&C_{s}\, h^{(2 - 2 s)(p - 1)} \sup_{\lvert Y \rvert \leq C_{1} R} (1 + \lvert Y \rvert)^{2 s} \big\{(1 +
		\lvert Y \rvert)^{-2 s(p - 1)} + h^{(p - 1) \theta_{s}} \big\}\\
		&\qquad \leq C_{s}\, \big(h^{2 sp} + h^{2 s + (p - 1) \theta_{s}} \big) = o(1) \ass k \to \infty,
	\end{aligned}
	\]
	because \( h^{(2 - 2 s)(p - 1)} = h^{4 s} \) and \( R^{2 s} = h^{-2 s} \).
	
	If \( p > 2 \), then \( \lvert \vp + V_{2} \rvert /U = o(1) \) on the support of \( \widehat{\chi} \) as \( k \to \infty \) since
	\( h^{2 - 2 s}(1 + \lvert Y \rvert)^{-2 s}/U \leq C_{s} h^{2 - 2 s} R^{2 - 4 s} = C_{s} h^{2 s} \) and \( h^{2 - 2 s + \theta_{s}}/U \leq
	C_{s} h^{\theta_{s}} \) there. Thus \( \lvert \mathcal{W} \rvert + \lvert \vp + V_{2} \rvert \leq C_{s} U \), and
	\equ{lotaylor1}, together with \( (2 - 2 s)(p - 2) = 6 s - 2 > 0 \), gives
	\be \label{lononlinearlargep}
	\begin{aligned}
		\norm{\widehat{\chi}\, N_{\mathcal{W}}(\vp + V_{2})}_{**}
		&\leq C_{s}\, M^{2} h^{4 - 4 s} \sup_{\lvert Y \rvert \leq C_{1} R} \big\{(1 + \lvert Y \rvert)^{2 - 6 s}
		+ h^{2 \theta_{s}}(1 + \lvert Y \rvert)^{2 - 2 s} \big\}\\
		&\leq C_{s}\, M^{2} \big(h^{4 - 4 s} + h^{2 - 2 s + 2 \theta_{s}} \big) = o(h^{2 - 2 s}) \ass k \to \infty,
	\end{aligned}
	\ee
	since \( h^{2 - 2 s} R^{2 - 2 s} = 1 \). For differences, \equ{lotaylor2} and
	\equ{lovbound} give the Lipschitz constant
	\[
	C_{s}\, M\, h^{2 - 2 s} \sup_{\lvert Y \rvert \leq C_{1} R} \big\{(1 + \lvert Y \rvert)^{2 - 6 s} + h^{\theta_{s}}\, (1 +
	\lvert Y \rvert)^{2 - 4 s} \big\}
	\leq C_{s}\, M \big(h^{2 - 2 s} + h^{2 s + \theta_{s}} \big) = o(1) \ass k \to \infty.
	\]
	In either case we take the weight all the way to the cutoff radius, since the bounded part of \( V_{2} \) need not decay in the inner variables.
	
	\medskip\noindent\textit{The inner fixed point argument.}
	Given \( \vp \in \mathcal{X}_{R} \) satisfying \( \norm{\vp}_{R} \leq Mh^{2 - 2 s} \), denote by \( \mathcal{M}_{d}(\vp) \) the solution provided by Lemma~\ref{loinnerinverse} of the projected
	equation
	\[
	(L_{0} + q_{k})\, \mathcal{M}_{d}(\vp) = \mathfrak{f}[\vp] + \bar{c}\, U^{p - 1} Z_{0}, \qquad
	\mathfrak{f}[\vp] = \widehat{\chi}\, \wt{E} + p\, \gamma\, \widehat{\chi}\,
	\lvert \mathcal{W} \rvert^{p - 1} V_{2}
	+ \gamma\, \widehat{\chi}\, N_{\mathcal{W}}(\vp + V_{2}),
	\]
	where \( V_{2} \) is computed with \( \psi = \psi(\vp) \). The source
	\( \mathfrak{f}[\vp] \) is even and supported in \( B_{C_{1} R} \). By
	\equ{lohybridbound}, \equ{loinnererrorbound}, \equ{loV2bound},
	\equ{innerweightrules} and \equ{lononlinearsmallp}--\equ{lononlinearlargep},
	\[
	\norm{\mathcal{M}_{d}(\vp)}_{R} \, \leq\, C_{\sharp}\, h^{2 - 2 s} + C_{s}\, h^{2 - 2 s} \big(h^{\theta_{s}} + Mh^{2 s} \big)
	+ o(h^{2 - 2 s}) \ass k \to \infty,
	\]
	where \( C_{\sharp} \) depends only on \( s \). The term linear in \( V_{2} \) has source norm \( O_{s}(h^{2 - 2 s + \theta_{s}}) \) and Lipschitz constant \( O_{s}(h^{2 s}) \) by~\equ{loV2bound}. Fix \( M = 2 C_{\sharp} \). For large \( k \) we thus have a contraction of the ball \( \norm{\vp}_{R} \leq Mh^{2 - 2 s} \)
	in \( \mathcal{X}_{R} \) into itself.
	
	\begin{proposition}\label{loprojectedsolution}
		Let \( k \) be sufficiently large. For each \( d \in I_{s} \) the system~\equ{loexactsplit}
		admits a solution of the form \( (\vp_{k, d}, \psi_{k, d}, c_{k}(d)) \) satisfying
		\be \label{loprojectedsize}
		\norm{\vp_{k, d}}_{R} + \lvert c_{k}(d) \rvert \leq C_{s}\, h^{2 - 2 s}, \qquad \norm{\psi_{k, d}}_{\infty}
		\leq C_{s}\, h^{\theta_{s}}.
		\ee
		For fixed \( k \), \( c_{k}(d) \) depends continuously on \( d \).
	\end{proposition}
	
	\begin{proof}
		Let us check the last assertion. Once \( k \) is fixed, neither \( R = k \) nor \( \mathcal{X}_{R} \) varies. For \( d \) ranging in \( I_{s} \), a compact interval, the functions
		\( \widehat{\chi} \) vary continuously, and all vanish outside \( B_{C_{1} R} \). But there \( q_{k} = p \gamma U^{p - 1} \) whatever the value of \( d \). This proves continuity in operator
		norm for the multiplier \( q_{k} \) and, by the Neumann series, for the perturbed projected
		inverse. For the transport, dividing by \( U \), we can write \( (\mathcal{H}_{j} \vp)(\sigma_{j}(y)) = B_{j}(\sigma_{j}(y))\, (\vp/U)(y/\epsilon) \). Dilations of any one
		continuous function on the compactified plane vary continuously in the uniform norm. The other
		factor being continuous, we obtain continuity in that norm on the sphere. Hence both maps are continuous
		in \( d \) for fixed input. For \( \mathcal{M}_{d} \) with contraction constant at most \( \frac{1}{2} \) we use
		\be \label{fixedpointcontinuity}
		\norm{\vp_{d} - \vp_{d_{0}}}_{R} \leq 2\, \norm{\mathcal{M}_{d}(\vp_{d_{0}})
			- \mathcal{M}_{d_{0}}(\vp_{d_{0}})}_{R}
		\longrightarrow 0 \qquad \text{as } d \to d_{0}.
		\ee
		The same argument for the outer map proves the continuity of \( \psi_{k, d} \), and the
		scalar part of the projected inverse,
		\( c = - \int (\mathfrak{f}[\vp] - q_{k} \vp)Z_{0} \big/ \int U^{p - 1} Z_{0}^{2} \),
		then proves the continuity of \( c_{k}(d) \).
	\end{proof}
	
	\subsection{The scale projection and the conclusion}\label{seclowscale}
	
	To choose \( d \) so that \( c_{k}(d) = 0 \), we evaluate the contribution of the other
	bubbles at \( e_{1} \). Set
	\[
	J_{k}(d) \, =\, 1 - \sum_{j \neq 1} B_{j}(e_{1}).
	\]
	Replacing the other bubbles by their tails introduces an error
	\( O_{s}((\mu/h)^{2}) = O_{s}(h^{2}) \) by~\equ{tailreplacement}, with
	\( 2^{1 - s} \mu^{1 - s} \) in place of \( \tau h/H_{s} \). Since
	\( 2^{1 - s} \mu^{1 - s} = 2^{1 - s} d^{1 - s} h^{2 - 2 s} \), \equ{lovertexsum} gives
	\be \label{locentreexpansion}
	J_{k}(d) = 1 - \Lam_{s}\, d^{1 - s} + O_{s}(h^{1 - 2 s}) \ass k \to \infty, \qquad
	\Lam_{s} = 2^{1 - s} \Sigma_{s} = 2^{s} \pi^{2 s - 2} \zeta(2 - 2 s),
	\ee
	uniformly for \( d \in I_{s} \). Note that \( d_{s} = \Lam_{s}^{-1/(1 - s)} \), by
	\equ{lowconstants}.
	
	Recall the positive constants in~\equ{projectionconstants},
	\[
	A_{s} = -p\, \gamma \int_{\R^{2}} U^{p - 1} Z_{0} = (1 - s) \gamma \int_{\R^{2}} U^{p} > 0, \qquad
	D_{s} = \int_{\R^{2}} U^{p - 1} Z_{0}^{2} > 0.
	\]
	We recall that the computation of \( A_{s} \) in Subsection~\ref{secscale} was valid for all \( 0 < s < 1 \).
	
	Let \( k \) and \( d \) be given. To test the equation we need not first make \( c_{k}(d) \)
	zero. In fact the right-hand side of the equation for \( (-\Delta)^{s} \vp \) is a bounded
	function with compact support plus a multiple of \( U^{p - 1} Z_{0} \), which is of order \( (1 + \lvert Y \rvert)^{-2 - 2 s} \). Both terms belong to \( L^{2/(1 + s)} \). Riesz representation
	and~\equ{sobolevdual} imply \( \vp \in \dot{H}^{s} \). Since \( Z_{0} \) is of finite energy
	and \( L_{0} Z_{0} = 0 \), we can test~\equ{loinnerexact} with \( Z_{0} \). Here compact support refers to
	fixed \( k \). Only after choosing the scale will we need the uniform energy estimate. We obtain
	\be \label{loprojectionidentity}
	D_{s}\, c_{k}(d) = \int_{\R^{2}} q_{k} \vp\, Z_{0} - \int_{\R^{2}} \widehat{\chi}\, \wt{E}\, Z_{0}
	-p\, \gamma \int_{\R^{2}} \widehat{\chi}\, \lvert \mathcal{W} \rvert^{p - 1} V_{2}\, Z_{0}
	-\gamma \int_{\R^{2}} \widehat{\chi}\, N_{\mathcal{W}}(\vp + V_{2})\, Z_{0}.
	\ee
	We claim that
	\be \label{loscaleequation}
	D_{s}\, c_{k}(d) \, =\, A_{s}\, (2\, \epsilon)^{1 - s} \big\{1 - \Lam_{s}\, d^{1 - s} + o(1) \big\} \ass k \to \infty,
	\ee
	uniformly for \( d \in I_{s} \).
	
	\medskip\noindent\textit{The leading contribution.}
	By~\equ{losumcore}, the field \( J = 1 - \sum_{j \neq 1} B_{j} \) is bounded on the
	first core and has gradient \( O_{s}(h^{-1}) \). We have \( \lvert \sigma_{1}(\epsilon Y) - e_{1} \rvert \leq 2 \epsilon \lvert Y \rvert \) and
	\( \lvert U(\epsilon Y) - U(0) \rvert \leq C_{s} \epsilon^{2} \lvert Y \rvert^{2} \leq C_{s}(\epsilon/h) \lvert Y \rvert \) on the support of \( \widehat{\chi} \).
	Thus~\equ{loinnerapprox} gives, on recalling that \( U(0) = 2^{1 - s} \),
	\[
	\big|V_{1}(Y) - (2\, \epsilon)^{1 - s} J_{k}(d) \big| \leq C_{s}\, h^{2 - 2 s} \min \Big\{1,
	\frac{\epsilon}{h}\, \lvert Y \rvert \Big\}
	\qquad \text{on }\operatorname{supp}\widehat{\chi}.
	\]
	By~\equ{Z0formula}, \( U^{p - 1} \lvert Z_{0} \rvert \leq C_{s}(1 + \lvert Y \rvert)^{-2 - 2 s} \), which is integrable for \( s > 0 \). Splitting the integral at
	\( \lvert Y \rvert = h/\epsilon \), we obtain
	\[
	\int_{\R^{2}} U^{p - 1}\, \lvert Z_{0} \rvert \min \Big\{1, \frac{\epsilon}{h}\,
	\lvert Y \rvert \Big\} \dd Y
	\leq C_{s}\, \Big(\frac{\epsilon}{h} \Big)^{2 s} = o(1) \ass k \to \infty,
	\]
	since \( 2 s < 1 \) and \( \epsilon/h \to 0 \). Moreover, by~\equ{locutoffradius},
	\( \int (1 - \widehat{\chi})U^{p - 1} \lvert Z_{0} \rvert \leq C_{s} R^{-2 s} \). Hence
	\[
	\begin{aligned}
		p\, \gamma \int_{\R^{2}} \widehat{\chi}\, U^{p - 1} V_{1}\, Z_{0}
		&= p\, \gamma\, (2\, \epsilon)^{1 - s} J_{k}(d) \int_{\R^{2}} U^{p - 1} Z_{0} + o(h^{2 - 2 s})\\
		&= -A_{s}\, (2\, \epsilon)^{1 - s} J_{k}(d) + o(h^{2 - 2 s}) \ass k \to \infty.
	\end{aligned}
	\]
	
	\medskip\noindent\textit{The remaining terms.}
	To estimate the nonlinear error in \( F(-U + V_{1}) + U^{p} = pU^{p - 1} V_{1} + \big[F(-U + V_{1}) + U^{p} - pU^{p - 1} V_{1} \big] \) we distinguish two cases. If \( p \leq 2 \),
	\equ{lotaylor4} gives the bound \( C_{s} \lvert V_{1} \rvert^{p} \leq C_{s} h^{(2 - 2 s)p} \),
	so the pairing with \( Z_{0} \) is at most
	\[
	C_{s}\, h^{(2 - 2 s)p} \int_{B_{C_{1} R}}\, \lvert Z_{0} \rvert \, \leq\, C_{s}\, h^{(2 - 2 s)p} R^{2 s}
	\, =\, C_{s}\, h^{2},
	\]
	since \( (2 - 2 s)p = 2 + 2 s \). For \( p > 2 \), \equ{lotaylor1} bounds it by
	\( C_{s} U^{p - 2} \lvert V_{1} \rvert^{2} \), and its pairing is at most
	\[
	C_{s}\, h^{4 - 4 s} \int_{0}^{C_{1} R} r\, (1 + r)^{-4 s} \dd r \, \leq\, C_{s}\, h^{4 - 4 s} R^{2 - 4 s}
	\, =\, C_{s}\, h^{2}.
	\]
	The central and remote powers in~\equ{loinnererrorformula} are bounded by
	\( C_{s} h^{(2 - 2 s)p} \) on \( B_{C_{1} R} \), and they have the same \( O_{s}(h^{2}) \)
	projection. Since \( 2 - 2 s < 2 \), all these terms are \( o(h^{2 - 2 s}) \) as \( k \to \infty \). The perturbation
	\( q_{k} \vp \) has source norm \( O_{s}(h^{2 s} h^{2 - 2 s}) \), by \equ{loqk}
	and~\equ{lohybridU}. For the term linear in \( V_{2} \) and the nonlinear correction the source norm is \( o(h^{2 - 2 s}) \) by~\equ{loV2bound} and~\equ{lononlinearsmallp}--\equ{lononlinearlargep}. Pairing
	with \( Z_{0} \) preserves this bound by~\equ{pairingbound}. Recall the minus sign of the error
	in~\equ{loprojectionidentity}. Its leading coefficient \( -A_{s} \) thus enters the projection
	as \( A_{s} \). Now~\equ{locentreexpansion} and \( (2 \epsilon)^{1 - s} \approx _{s} h^{2 - 2 s} \) give~\equ{loscaleequation}.
	
	\medskip\noindent\textit{Choice of the scale.}
	The decreasing function \( d \mapsto 1 - \Lam_{s} d^{1 - s} \) vanishes simply at \( d = d_{s} \) and takes at the endpoints of \( I_{s} \) the values \( 1 - 2^{s - 1} > 0 \) and \( 1 - 2^{1 - s} < 0 \). Thus, dividing~\equ{loscaleequation} by \( A_{s}(2 \epsilon)^{1 - s} \), which is
	positive, we get \( c_{k}(\frac{1}{2} d_{s}) > 0 \) and \( c_{k}(2 d_{s}) < 0 \) for all large
	\( k \). By Proposition~\ref{loprojectedsolution} and continuity we can find \( d_{k} \in I_{s} \) such that \( c_{k}(d_{k}) = 0 \). Returning to~\equ{loscaleequation} we see that \( d_{k} \to d_{s} \) as \( k \to \infty \). At
	that parameter, \equ{loresidual} gives an exact solution of
	\( P \UU_{k} = \gamma F(\UU_{k}) \) on \( \Sph \), with
	\( \UU_{k} = W_{k} + \Phi + \psi \), and
	\[
	\mu_{k} \, =\, d_{k}\, k^{-2} \, =\, d_{s}\, k^{-2} \big(1 + o_{s}(1) \big) \ass k \to \infty.
	\]
	
	\medskip\noindent\textit{The remainder.}
	We verify next the remaining assertions of Theorem~\ref{mainlow}. Let
	\( u_{k} = T \UU_{k} \). By conformal covariance it solves~\equ{equation}, and since
	\( T1 = U \) and \( TB_{j} = U_{\mu_{k}, \xi_{j, k}} \),
	\[
	u_{k} \, =\, U - B_{k} + \phi_{k}, \qquad \phi_{k} \, =\, T(\Phi + \psi).
	\]
	From~\equ{lohybridU} and~\equ{loprojectedsize} we have on the whole sphere \( \lvert \Phi \rvert \leq C_{s} h^{2 - 2 s} R^{2 - 4 s} S_{k} = C_{s} h^{2 s} S_{k} \). Combining this with \( \norm{\psi}_{\infty} \leq C_{s} h^{\theta_{s}} \) and using conformal
	covariance we obtain
	\[
	\lvert \phi_{k} \rvert \leq C_{s}\, \big\{h^{\theta_{s}}\, U + h^{2 s} B_{k} \big\}
	= C_{s}\, \big\{k^{-\theta_{s}} U + k^{-2 s} B_{k} \big\},
	\]
	which gives the pointwise estimate of~\equ{lowremainder}.
	
	\medskip\noindent\textit{The energy.}
	For \( c = 0 \) we have \( (-\Delta)^{s} \vp = p \gamma \widehat{\chi} \lvert \mathcal{W} \rvert^{p - 1} \vp + \mathfrak{f}[\vp] \), with right-hand side supported in \( B_{C_{1} R} \)
	and bounded by \( C_{s} h^{2 - 2 s}(1 + \lvert Y \rvert)^{-4 s} \).
	We integrate the weight to the dual critical exponent \( q' = 2/(1 + s) \). The bound obtained from~\equ{sobolevdual} is
	\[
	\norm{\vp}_{\dot{H}^{s}} \leq C_{s}\, h^{2 - 2 s}
	\begin{cases}
		R^{1 - 3 s}, & s < 1/3, \\
		(1 + \log R)^{1/q'}, & s = 1/3, \\
		1, & s > 1/3,
	\end{cases}
	\]
	Indeed, \( \int_{B_{R}} (1 + \lvert Y \rvert)^{-4 sq'} \dd Y \) has order \( R^{2 - 4 sq'} \),
	\( \log R \) or \( 1 \) according to the sign of \( 2 - 4 sq' \) and \( (2 - 4 sq')/q' = 1 - 3 s \). Recall from \equ{innerenergy} that the energy is invariant under the transport. Summing the \( k \) norms and using
	\( kh^{2 - 2 s} = h^{1 - 2 s} \) and \( kh^{2 - 2 s} R^{1 - 3 s} = h^{s} \) gives
	\[
	\norm{\Phi}_{H^{s}(P)} \, \leq\, C_{s}\, h^{\min \{s, 1 - 2 s\}}(1 + \lvert \log h \rvert) \, =\, o(h^{\theta_{s}}) \ass k \to \infty.
	\]
	Concerning \( P \psi = (1 - \chi)S \), we have already estimated the norm of the right-hand side
	in \( L^{q} \) by \( O_{s}(h^{\theta_{s}}) \), where \( q > 2 \). The same holds in \( L^{2} \)
	and the estimate for \( P^{-1} \) in~\equ{outerenergy} gives \( \norm{\psi}_{H^{s}(P)} \leq
	C_{s} h^{\theta_{s}} \). Recalling the identity \( \norm{Tf}_{\dot{H}^{s}(\R^{2})} = \norm{f}_{H^{s}(P)} \), we obtain the energy estimate of~\equ{lowremainder}, in particular the
	finiteness of the energy of \( u_{k} \).
	
	\medskip\noindent\textit{Signs, symmetry and limits.}
	On compact subsets of \( \Sph \setminus E \), \( S_{k} = O_{s}(h^{1 - 2 s}) \)
	by~\equ{losumouter}. From \( \lvert \Phi \rvert \leq
	C_{s} h^{2 s} S_{k} \) and \( \psi = O_{s}(h^{\theta_{s}}) \) we deduce \( \UU_{k} \to 1 \)
	uniformly, or equivalently \( u_{k} \to U \) locally uniformly off \( \Gamma \) as \( k \to \infty \). We also claim that at each vertex \( \mu_{k}^{1 - s} u_{k}(\xi_{j, k} + \mu_{k} Y) \to - U(Y) \) uniformly on bounded sets as \( k \to \infty \). Indeed near this vertex all terms
	other than its own bubble are bounded before rescaling, except for \( T \Phi \) which, divided
	by this bubble, is \( O_{s}(h^{2 s}) \). Thus \( u_{k} \) changes sign and its restriction to \( \Gamma \) is negative of order \( \mu_{k}^{s - 1} \) at the vertices and bounded midway between
	consecutive vertices.
	Thus it is nonradial. The charts and spaces give the symmetries as in
	Subsection~\ref{secconclusion}. Taking disjoint balls of fixed inner radius, using critical
	scaling and testing against \( u_{k} \), we obtain \( \norm{u_{k}}_{\dot{H}^{s}}^{2} = \gamma \int \lvert u_{k} \rvert^{p + 1} \geq C_{s}^{-1} k \). Keeping \( k \) fixed we have a bound on every term of \( \UU_{k} \) and hence on the solution.
	
	\medskip\noindent\textit{The nonlinear terms.}
	We turn to convergence of the nonlinear term. For one bubble \( \int_{\Sph} B_{j} \dd A \leq C_{s} \mu^{1 - s} \) by \equ{chartbubble}, hence
	\[
	\norm{S_{k}}_{L^{1}(\Sph)} \, \leq\, C_{s}\, k\, \mu_{k}^{1 - s} \, =\, O_{s}(h^{1 - 2 s}) \longrightarrow 0 \ass k \to \infty.
	\]
	The terms \( \Phi \) and \( \psi \) satisfy the same conclusion by the global estimates. We get
	\( \UU_{k} \to 1 \) in \( L^{1}(\Sph) \) as \( k \to \infty \). For boundedness in total
	variation of the nonlinear terms we need only look inside the cores, since the solution stays
	bounded outside. On the \( j \)th core \( \lvert \UU_{k} \rvert \leq C_{s} + 2 B_{j} \) for
	large \( k \), while \( \int_{\Sph} B_{j}^{p} \dd A \leq C_{s} \mu_{k}^{1 - s} \) as in
	\equ{nonlinearityvariation}. For any smooth \( f \) on \( \Sph \), self-adjointness and the
	equation give
	\[
	\gamma \int_{\Sph} F(\UU_{k})\, f \dd A = \int_{\Sph} \UU_{k}\, Pf \dd A
	\longrightarrow \int_{\Sph} Pf \dd A = \gamma \int_{\Sph} f \dd A \ass k \to \infty.
	\]
	The total variation bound permits continuous tests as well. As in
	Subsection~\ref{secconclusion}, we return to the plane to find on compact sets
	\[
	\gamma \lvert u_{k} \rvert^{p - 1} u_{k} \dd x \, \rightharpoonup\, \gamma U^{p} \dd x \ass k \to \infty
	\]
	as signed measures. In particular the limiting measure does not charge the circle. This concludes the proof of
	Theorem~\ref{mainlow}.
	
	\section{The half-order construction}
	\label{sechalf}
	
	We give a proof of Theorem~\ref{mainhalf} which yields both bounds in~\equ{halfremainder} for
	the solutions of~\cite{CFG}. Two features of Section~\ref{seclow} change at half order. A
	logarithm enters the equation for \( \mu \) through the interaction at a vertex. There is also a
	logarithm in the decay of the inner potential. We start with the latter, since the choice of the
	cutoff depends on it.
	
	Throughout this section
	\[
	s = \frac{1}{2}, \qquad p = 3, \qquad
	\gamma = \frac{1}{2}, \qquad
	U(Y) = \left(\frac{2}{1 + \lvert Y \rvert^{2}} \right)^{1/2}.
	\]
	In what follows \( C \) is independent of \( k \) and uniform for \( d \) in the interval
	specified below in \eqref{halfparameters}.
	
	The norm in~\equ{commonsourcenorm} becomes \( \norm{f}_{**} = \operatorname*{ess\,sup}_{Y \in \R^{2}}(1 + \lvert Y \rvert)^{2} \lvert f(Y) \rvert \). When \( \norm{f}_{**} \leq 1 \), the
	integral of \( \lvert f \rvert \) on \( B_{R} \) may grow like \( \log R \). Accordingly, for functions even in both variables we set
	\be \label{halflognorm}
	\norm{v}_{\log} \, =\, \sup_{Y} \frac{(1 + \lvert Y \rvert)\, \lvert v(Y) \rvert}{\log (2 +
		\lvert Y \rvert)}.
	\ee
	Let \( X_{\log} \) consist of the continuous functions with these symmetries and finite
	norm~\equ{halflognorm}. In the notation of~\equ{inneroperator} and~\equ{Z0formula},
	\( L_{0} = (-\Delta)^{1/2} - 3 \gamma U^{2} \) and \( Z = Y \cdot \nabla U + U/2 \).
	
	\begin{lemma}\label{halfinnerinverse}
		For every even \( f \) with \( \norm{f}_{**} < \infty \) there is a unique pair
		\( (v, c) \in X_{\log} \times \R \) such that
		\be \label{halfprojectedinverse}
		L_{0} v = f + cU^{2} Z, \qquad \int_{\R^{2}} U^{2} Zv = 0,
		\qquad \norm{v}_{\log} + \lvert c \rvert \leq C\, \norm{f}_{**}.
		\ee
		The same conclusion holds for \( L_{0} + q \) if \( q \) is even and sufficiently small
		as a multiplication operator from \( X_{\log} \) to the source space.
		
		For \( R \geq 2 \), define
		\be \label{halfhybrid}
		\omega_{R}(Y) = \frac{\log (2 + \min \{\lvert Y \rvert, R\})}{1 + \lvert Y \rvert},
		\qquad \norm{v}_{R} = \sup_{Y} \frac{\lvert v(Y) \rvert}{\omega_{R}(Y)}.
		\ee
		Suppose that \( L_{0} + q = (-\Delta)^{1/2} - b_{R} \), where \( b_{R} \) and \( f \) are
		supported in \( B_{CR} \) and \( \lvert b_{R} \rvert \leq CU^{2} \), with fixed
		constants. Then
		\be \label{halfhybridinverse}
		\norm{v}_{R} + \lvert c \rvert + \norm{v}_{\dot{H}^{1/2}}
		\, \leq\, C\, \norm{f}_{**}.
		\ee
		Also \( v/U \) has a limit at infinity, and the constant in \equ{halfhybridinverse} is uniform
		in \( R \) for all such \( q \).
	\end{lemma}
	
	\begin{proof}
		For \( I_{1} = (-\Delta)^{-1/2} \) the estimate corresponding to~\equ{lorieszdecay} reads
		\[
		\int_{\R^{2}} \frac{(1 + \lvert Y \rvert)^{-2}}{\lvert X - Y \rvert} \dd Y
		\leq C\, \frac{\log (2 + \lvert X \rvert)}{1 + \lvert X \rvert}.
		\]
		Take \( r = \lvert X \rvert \geq2 \). It is the integration over \( \lvert Y \rvert < r/2 \)
		alone that gives rise to a logarithm. This part of the integral is bounded by \( Cr^{-1} \log (2 + r) \). In \( \lvert X - Y \rvert < r/2 \) we integrate \( Cr^{-2} \lvert X - Y \rvert^{-1} \),
		which gives \( C/r \). The same bound follows by scaling on the rest of \( \lvert Y \rvert \leq2 r \) and by integrating \( C \lvert Y \rvert^{-3} \) outside this ball. For bounded \( X \) the
		integral stays bounded.
		
		Consider \( Kv = I_{1}(3 \gamma U^{2} v) \) and argue by truncation as in
		Lemma~\ref{loinnerinverse}. If \( \norm{v}_{\log} \leq1 \), then
		\[
		\lvert 3 \gamma U^{2} v \rvert \, \leq\,
		C \frac{\log (2 + \lvert Y \rvert)}{(1 + \lvert Y \rvert)^{3}}.
		\]
		The contribution from \( \lvert Y \rvert > L \), with \( L \geq2 \), is at most \( C/L \) in
		operator norm. To see this, for \( r \leq L/2 \) bound the potential over this region by \( C \log L/L^{2} \). For \( r > L/2 \) the mass in \( L < \lvert Y \rvert < r/2 \) is at most \( C \log L/L \), and for the remaining potential we get \( C \log (2 + r)/(1 + r)^{2} \). In both
		cases use the weight in~\equ{halflognorm}. With the truncation fixed the potentials are
		locally equicontinuous and decay like \( 1/r \), so their tails after weighting go uniformly to
		zero. Having established compactness, we proceed as in the proof of Lemma~\ref{loinnerinverse}. By~\cite{DDS} the function \( Z \) spans the even
		kernel. The identity \( I_{1}(U^{2} Z) = Z/(3 \gamma) \) gives the condition \( \int fZ = 0 \),
		since \( I_{1}(U^{2} \lvert Z \rvert) \leq CU \) and \( \lvert fZ \rvert \leq C \norm{f}_{**}(1 + \lvert Y \rvert)^{-3} \) justify the interchange of integrals. Put
		\[
		c \, =\, -\frac{\int fZ}{\int U^{2} Z^{2}}
		\]
		and fix the multiple of \( Z \) using the orthogonality condition. The bounded inverse theorem gives~\equ{halfprojectedinverse}; we treat \( L_{0} + q \) with a Neumann series after moving \( qv \) to the right.
		
		For~\equ{halfhybridinverse}, put \( A = \norm{f}_{**} \). Since \( \norm{v}_{\log} + \lvert c \rvert \leq CA \) we can use the representation
		\[
		v \, =\, I_{1}(b_{R} v + f) + \frac{c}{3\, \gamma} Z.
		\]
		Here \( b_{R} v + f \) vanishes off \( B_{CR} \), and integrating the bound \( CA(1 + \lvert Y \rvert)^{-2} \) gives an absolute integral no larger than \( CA \log (2 + R) \). Its
		potential is thus at most \( CA \log (2 + R)/ \lvert Y \rvert \) on \( \lvert Y \rvert > 2 CR \). On \( \lvert Y \rvert \leq 2 CR \) we already have the estimate in \( X_{\log} \). Together these estimates give \( \norm{v}_{R} \leq CA \), while the expansion at infinity of the potential of the compactly supported source gives the limit of \( v/U \). We now use \( \norm{b_{R} v + f + cU^{2} Z}_{4/3} \leq CA \) uniformly in \( R \) and apply
		\equ{sobolevdual}.
	\end{proof}
	
	For each \( R \) we work again in the Banach space of normalized even functions with finite norm
	\( \norm{\cdot}_{R} \) for which \( v/U \) extends continuously to infinity.
	By~\equ{halfhybrid},
	\be \label{halfrelativetail}
	\lvert v \rvert \, \leq\, C\, \norm{v}_{R}\, \log (2 + R)\, U
	\ee
	on the whole plane.
	
	\medskip
	Let \( \ell = \log k \). The choice corresponding to~\equ{loparameters} is now
	\be \label{halfparameters}
	\mu = \frac{d}{(k \ell)^{2}}, \quad
	d \in [\pi^{2}/4, \pi^{2}], \quad
	R = k \ell.
	\ee
	We keep the definitions of \( B_{j} \), \( S_{k} = \sum_{j} B_{j} \) and \( \epsilon = \mu/(1 + r_{\mu}) \) from Subsection~\ref{seclowinner}. Shrink the cutoff radii in~\equ{cutoffs}, taking \( \chi_{j} = 1 \) within \( \eta_{0}/(k \ell) \) of \( e_{j} \) and \( \chi_{j} = 0 \) beyond \( 2 \eta_{0}/(k \ell) \), with \( \eta_{0} > 0 \) fixed small. These balls do not intersect, and their radii in the inner variables are comparable to \( R \) uniformly in
	\( d \). We have
	\be \label{halfsmallfactors}
	\epsilon^{1/2} \, \approx\, (k \ell)^{-1}, \qquad R^{-1} \, =\, (k \ell)^{-1},
	\qquad (k \ell)^{-1}\, \log (2 + R) \leq C\, k^{-1} = o(\ell^{-1}) \ass k \to \infty.
	\ee
	The cutoff radius is thus much larger than \( \mu \) and smaller than the distance between
	neighbours. Moreover \( U \geq c(k \ell)^{-1} \) on the support of \( \widehat{\chi} \).
	
	Denote the error by \( \EE \) and put
	\[
	W_{k} \, =\, 1 - S_{k}, \qquad
	\EE \, =\, \gamma\{W_{k}^{3} - 1 + \sum_{j} B_{j}^{3}\}.
	\]
	The first radius is \( o(k^{-1}) \) as \( k \to \infty \). In this ball the sum excluding \( B_{1} \) and its gradient are bounded respectively by \( C \) and \( Ck/\ell \) since
	\[
	\sqrt{\mu} \sum_{j \neq 1}\, \lvert e_{j} - e_{1} \rvert^{-1} \leq C,
	\qquad
	\sqrt{\mu} \sum_{j \neq 1}\, \lvert e_{j} - e_{1} \rvert^{-2} \leq C\, k/\ell.
	\]
	
	Let \( t \) be the distance to the equator \( E \) and \( \rho \) that to the nearest vertex. Summation in angular order over the remaining vertices gives
	\be \label{halfoutersum}
	S_{k} \leq C\, \left\{\frac{1}{k \ell \rho}
	+ \frac{1}{\ell}\, \log \left(2 + \frac{1}{t + k^{-1}} \right) \right\}
	\onn \operatorname{supp}(1 - \chi).
	\ee
	The first term is due to the closest vertex. The others contribute at most \( C \sqrt{\mu} \sum_{l = 1}^{k} (t + l/k)^{-1} \), yielding the second by comparison with an integral. As \( \rho \geq c(k \ell)^{-1} \) here, \( S_{k} \) is bounded. Integrating the fourth power of the first
	term gives at most
	\[
	C\, k (k \ell)^{-4} \int_{c(k \ell)^{-1}}^{2} r^{-3} \dd r
	\, \leq\, C\, k (k \ell)^{-2} \, =\, \frac{C}{k \ell^{2}}.
	\]
	The logarithm in~\equ{halfoutersum} is bounded in \( L^{4} \) on the sphere, as is seen by
	integrating its fourth power with respect to the normal variable \( t \). Hence
	\be \label{halfouterestimates}
	\norm{(1 - \chi)S_{k}}_{4} \leq C\, \ell^{-1}, \qquad
	\norm{(1 - \chi) \EE}_{4} \leq C\, \ell^{-1}, \qquad
	\norm{A_{k}}_{4} \leq C\, \ell^{-1},
	\quad A_{k} = 3\, \gamma[(1 - \chi)W_{k}^{2} - 1].
	\ee
	Indeed
	\( \sum_{j} B_{j}^{3} + \lvert W_{k}^{3} - 1 \rvert + \lvert W_{k}^{2} - 1 \rvert \leq CS_{k} \)
	on the support of \( 1 - \chi \). For \( A_{k} \) we also use the fact that the area of
	the cutoff balls is \( O(k(k \ell)^{-2}) \) and \( (k(k \ell)^{-2})^{1/4} = o(\ell^{-1}) \) as \( k \to \infty \).
	
	In the first inner chart write
	\[
	\mathcal{W}(Y) \, =\, \epsilon^{1/2} U(\epsilon Y)
	W_{k}(\sigma_{1}(\epsilon Y)) \, =\, -U(Y) + V_{1}(Y).
	\]
	On \( \operatorname{supp}\widehat{\chi} \), the bounds for \( \sum_{j \neq 1} B_{j} \)
	and \equ{halfsmallfactors} give
	\be \label{halfcoreestimates}
	\lvert V_{1} \rvert \leq C\, (k \ell)^{-1}, \qquad U \geq c(k \ell)^{-1}, \qquad
	\lvert \mathcal{W} \rvert \leq C\, U, \qquad
	\norm{\widehat{\chi} \wt{\EE}}_{**} \leq C\, (k \ell)^{-1}.
	\ee
	There the difference of the cubes is at most \( C(k \ell)^{-1} U^{2} \) in absolute value. The
	rescaled central and remote powers are at most \( C(k \ell)^{-3} \). On \( B_{CR} \) this gives
	a source norm at most \( C(k \ell)^{-3} R^{2} = C(k \ell)^{-1} \). For the multiplier in the
	inner problem put
	\[
	q_{k} \, =\, 3\, \gamma[U^{2} - \widehat{\chi} \mathcal{W}^{2}].
	\]
	On the core we have the bound \( \lvert \mathcal{W}^{2} - U^{2} \rvert \leq C((k \ell)^{-1} U + (k \ell)^{-2}) \).
	Together with the estimate on the cutoff tail this gives
	\be \label{halfqbound}
	\norm{q_{k} v}_{**}
	\leq C\{(k \ell)^{-1}\, \log (2 + R) + R^{-1}\, \log (2 + R)\}\, \norm{v}_{\log}
	\leq C\, k^{-1}\, \norm{v}_{\log}.
	\ee
	Lemma~\ref{halfinnerinverse} applies to \( L_{0} + q_{k} \) since \( 3 \gamma \widehat{\chi} \mathcal{W}^{2} \) vanishes outside \( B_{CR} \) and is at most \( CU^{2} \) in absolute value.
	
	\medskip
	In~\equ{loexactsplit} we change the cutoffs and substitute \( \EE \) for \( E \). We keep \( \Phi = \sum_{j} \mathcal{H}_{j} \vp \) and take \( J_{j} \) as in~\equ{Jacobisource}. We have
	\[
	N_{w}(z) \, =\, 3 wz^{2} + z^{3}.
	\]
	For \( A = \norm{\vp}_{R} \leq M(k \ell)^{-1} \) we apply \equ{halfrelativetail} term by term and
	use~\equ{halfoutersum} off the balls, dropping \( B_{1} \) on the first ball. This gives
	\be \label{halfcorrectiontail}
	\lvert \Phi \rvert \leq C\, A \log (2 + R) \onn \operatorname{supp}(1 - \chi), \qquad
	\left\lvert \sum_{j \neq 1} \mathcal{H}_{j} \vp \right\rvert
	\leq C\, A \log (2 + R) \onn \operatorname{supp}\chi_{1}.
	\ee
	By linearity this holds for differences. Apply Lemma~\ref{loreferenceinverse} with \( q = 4 \)
	to \( P - 3 \gamma \) in~\equ{loouterequation}. Setting \( z = A \log (2 + R) + \norm{\psi}_{\infty} \), by~\equ{halfouterestimates} and~\equ{halfcorrectiontail} we bound
	the right-hand side in \( L^{4} \) by
	\[
	C\{\ell^{-1} + A \log (2 + R) + \ell^{-1} \norm{\psi}_{\infty} + z^{2} + z^{3}\}.
	\]
	In \( \psi \) the Lipschitz constant is at most \( C(\ell^{-1} + z + z^{2}) \). As \( (k \ell)^{-1} \log (2 + R) = o(\ell^{-1}) \) when \( k \to \infty \), the contraction of
	Subsection~\ref{seclowcorrection} gives
	\be \label{halfoutersolution}
	\norm{\psi(\vp)}_{\infty} \leq C\, \ell^{-1}, \qquad
	\norm{\psi(\vp_{1}) - \psi(\vp_{2})}_{\infty}
	\leq C\, \log (2 + R)\, \norm{\vp_{1} - \vp_{2}}_{R}.
	\ee
	
	We substitute \( \psi(\vp) \) into~\equ{loinnerexact}. For the function \( V_{2} \)
	defined just before that equation we obtain
	\be \label{halfBbound}
	\lvert V_{2} \rvert \leq C\, (k \ell)^{-1}(\ell^{-1} + k^{-1}), \qquad
	\lvert \Delta V_{2} \rvert \leq C\, k^{-1}\, \norm{\Delta \vp}_{R}.
	\ee
	Here \( \Delta \) denotes the difference for two choices of \( \vp \). The factor
	\( \log (2 + R) \) in~\equ{halfoutersolution} is multiplied upon rescaling by
	\( (k \ell)^{-1} \). Since \( (k \ell)^{-1} \log (2 + R) = O(k^{-1}) \) by~\equ{halfsmallfactors}, this
	gives the second estimate in~\equ{halfBbound}. Since on \( \lvert Y \rvert \leq CR \) we have \( \omega_{R} \geq ck^{-1} \), it follows that
	\[
	\lvert \vp + V_{2} \rvert \leq C\, (k \ell)^{-1}\{\omega_{R} + \ell^{-1}\}, \qquad
	\lvert \Delta(\vp + V_{2}) \rvert \leq C\, \norm{\Delta \vp}_{R} \omega_{R}.
	\]
	From \( \lvert \mathcal{W} \rvert \leq CU \) and the formula for the cubic remainder, we find
	\be \label{halfnonlinear}
	\norm{\widehat{\chi} N_{\mathcal{W}}(\vp + V_{2})}_{**}
	\, \leq\, C((k \ell)^{-2} + k^{-1} \ell^{-3}).
	\ee
	The terms quadratic in \( \vp \) contribute at most \( C(k \ell)^{-2} \sup_{r \geq0} \log^{2}(2 + r)/(1 + r) \), whereas the cubic term is smaller. The
	terms quadratic and cubic in \( V_{2} \) have respective bounds
	\[
	Ck^{-2} \ell^{-4} R \, =\, Ck^{-1} \ell^{-3}, \qquad Ck^{-3} \ell^{-6} R^{2} \, =\, Ck^{-1} \ell^{-4}.
	\]
	The same bounds control the mixed terms. For differences we use
	\[
	\lvert N_{\mathcal{W}}(z_{1}) - N_{\mathcal{W}}(z_{2}) \rvert
	\leq C\{U( \lvert z_{1} \rvert + \lvert z_{2} \rvert) + \lvert z_{1} \rvert^{2} +
	\lvert z_{2} \rvert^{2}\}\, \lvert z_{1} - z_{2} \rvert.
	\]
	For the quadratic terms we use \( \sup (1 + r) \omega_{R}^{2} \leq C \) and
	\( k^{-1} \ell^{-2} \sup_{r \leq CR} (1 + r) \omega_{R} \leq Ck^{-1} \ell^{-1} \). The cubic terms obey
	the same bounds since \( (k \ell)^{-1} R = 1 \). Thus
	\[
	\norm{\widehat{\chi} \Delta N_{\mathcal{W}}}_{**}
	\, \leq\, C((k \ell)^{-1} + k^{-1} \ell^{-1})\, \norm{\Delta \vp}_{R}.
	\]
	The linear term in \( V_{2} \) has source norm at most \( Ck^{-1} \ell^{-2} \) and Lipschitz
	bound \( Ck^{-1} \). With~\equ{halfcoreestimates}, \equ{halfqbound} and~\equ{halfnonlinear},
	Lemma~\ref{halfinnerinverse} gives a contraction in \( \norm{\vp}_{R} \leq M(k \ell)^{-1} \)
	upon choosing first \( M \) and then \( k \) large. We obtain
	\be \label{halfprojectedsolution}
	\norm{\vp_{k, d}}_{R} + \lvert c_{k}(d) \rvert \, \leq\, C\, (k \ell)^{-1},
	\qquad \norm{\psi_{k, d}}_{\infty} \, \leq\, C\, \ell^{-1}.
	\ee
	As in Proposition~\ref{loprojectedsolution} apply~\equ{fixedpointcontinuity} for fixed \( k \), thus with \( R = k \log k \) independent of \( d \). The multipliers and perturbed inverses
	vary continuously with \( d \). Continuity of \( \vp/U \) at infinity gives, for fixed \( \vp \), continuity of its transport in \( d \), hence continuity of \( c_{k}(d) \).
	
	\medskip
	In order to find \( d \) such that \( c_{k}(d) = 0 \) we need the following analogue of the sum
	in~\equ{lovertexsum}
	\be \label{halfchordsum}
	\sum_{j \neq 1}\, \lvert e_{j} - e_{1} \rvert^{-1}
	\, =\, \frac{k}{\pi}\, \log k + O(k) \ass k \to \infty.
	\ee
	Indeed, since \( \lvert e_{j} - e_{1} \rvert = 2 \sin (\pi(j - 1)/k) \), we subtract from
	\( (2 \sin \pi t)^{-1} \) its singularities \( (2 \pi t)^{-1} \) and \( (2 \pi(1 - t))^{-1} \).
	The function left after subtraction is bounded in \( [0, 1] \) and yields a term \( O(k) \), while the two
	harmonic sums together give \( (k/\pi) \log k + O(k) \).
	
	From the explicit bubbles and~\equ{halfchordsum} we obtain
	\be \label{halfcenter}
	J_{k}(d) := 1 - \sum_{j \neq 1} B_{j}(e_{1})
	\, =\, 1 - \frac{\sqrt{2 d}}{\pi} + O(\ell^{-1}) \ass k \to \infty.
	\ee
	Uniformity for \( d \) in~\equ{halfparameters} follows since the tails approximate the bubbles
	at \( e_{1} \) with error at most \( C \mu^{5/2} k^{3} = o(\ell^{-1}) \), the distances being at
	least \( c/k \).
	
	For \( A_{1/2} \) and \( D_{1/2} \) defined in~\equ{projectionconstants} we shall prove
	\be \label{halfscaleequation}
	D_{1/2} c_{k}(d) \, =\, A_{1/2}(2\, \epsilon)^{1/2}
	\left[1 - \frac{\sqrt{2 d}}{\pi} + O(\ell^{-1}) \right] \ass k \to \infty.
	\ee
	In view of \equ{halfhybridinverse} we can test against \( Z \) at each \( d \), before
	imposing \( c_{k}(d) = 0 \). This gives~\equ{loprojectionidentity} for \( s = 1/2 \).
	
	The leading term of the error is \( 3 \gamma U^{2} V_{1} \). In \( V_{1} \) we replace \( 1 - \sum_{j \neq 1} B_{j} \) by \( J_{k}(d) \), its value at \( e_{1} \), and \( U(\epsilon Y) \) by
	\( U(0) \). The gradient estimate \( Ck/\ell \) above and the
	variation of \( U(\epsilon Y) \) give an error in the pairing of at most
	\[
	C\, (k \ell)^{-1} \frac{\epsilon k}{\ell}\, \log (2 + R)
	+ C\, (k \ell)^{-1} \epsilon \log (2 + R)
	\, =\, o(k^{-1} \ell^{-2}) \ass k \to \infty.
	\]
	The cutoff contributes at most \( C/(k \ell R) \). Since \( U(0) = \sqrt{2} \), the
	projection of the error is therefore \( -A_{1/2}(2 \epsilon)^{1/2} J_{k}(d) \) up to
	\( O(k^{-1} \ell^{-2}) \).
	
	Indeed the quadratic term contributes at most \( C(k \ell)^{-2} \log (2 + R) \). The cubic
	term and the rescaled powers of the central function and the other bubbles give at most
	\( C(k \ell)^{-3} R = C(k \ell)^{-2} \). Both bounds are \( o(k^{-1} \ell^{-2}) \) as \( k \to \infty \).
	By~\equ{halfprojectedsolution}, \equ{halfqbound}, \equ{halfBbound}
	and~\equ{halfnonlinear} the source norms of the multiplier term, the term linear in
	\( V_{2} \) and the nonlinear correction are bounded respectively by \( Ck^{-1} (k \ell)^{-1} \),
	\( Ck^{-1} \ell^{-2} \) and \( C((k \ell)^{-2} + k^{-1} \ell^{-3}) \). These bounds carry over to the
	pairings since \( \int (1 + \lvert Y \rvert)^{-2} \lvert Z \rvert < \infty \). The minus
	sign in front of the error in~\equ{loprojectionidentity} and~\equ{halfcenter}
	give~\equ{halfscaleequation}.
	
	The leading function \( 1 - \sqrt{2 d}/\pi \) has opposite signs at \( d = \pi^{2}/4 \)
	and \( d = \pi^{2} \). Continuity gives a root \( d_{k} \) of \( c_{k} \), and the
	uniform remainder in \equ{halfscaleequation} gives
	\[
	d_{k} \, =\, \frac{\pi^{2}}{2} + O(( \log k)^{-1}) \ass k \to \infty.
	\]
	At this root we sum~\equ{loexactsplit}. By~\equ{loresidual} we obtain a solution, and
	\( \mu = d_{k}/(k \ell)^{2} \) gives~\equ{halfsolution}.
	
	For~\equ{halfremainder} use~\equ{halfrelativetail} and~\equ{halfprojectedsolution} to get
	\[
	\lvert \Phi \rvert \, \leq\, Ck^{-1} S_{k}, \qquad
	\norm{\psi}_{\infty} \, \leq\, \frac{C}{\log k}.
	\]
	Apply \( T \) for the pointwise bound. By~\equ{halfhybridinverse} the energy norms of the \( k \) inner corrections sum to at most \( Ck(k \ell)^{-1} = C/ \log k \). For the outer correction
	apply the estimate for \( P^{-1} \), the source having \( L^{4} \) norm at most \( C\ell^{-1} \)
	by~\equ{halfouterestimates} and~\equ{halfoutersolution}.
	
	As in Subsection~\ref{seclowscale}, \( k \sqrt{\mu} = O(1/ \log k) \) implies \( u_{k} \to U \) locally uniformly off \( \Gamma \) as \( k \to \infty \). Rescaling about a vertex gives \( -U \). At the same radius, halfway between successive vertices, the solution is bounded. This proves nonradiality, while the two limits imply the change of sign. Disjoint balls of fixed inner radius yield
	\( \int \lvert u_{k} \rvert^{4} \geq ck \), hence \( \norm{u_{k}}_{\dot{H}^{1/2}}^{2} \geq ck \)
	on testing with \( u_{k} \). For fixed \( k \) boundedness of the solution implies smoothness by elliptic regularity for the cubic equation.
	
	By \( \norm{S_{k}}_{1} \leq Ck \sqrt{\mu} \) and vanishing of the corrections in \( L^{1} \) we
	have \( \UU_{k} \to1 \) in \( L^{1}(\Sph) \) as \( k \to \infty \). Off the balls \( \UU_{k} \)
	stays bounded and on the \( j \)th ball \( \lvert \UU_{k} \rvert \leq C + 2 B_{j} \). Hence \( \sum_{j} \int B_{j}^{3} \leq Ck \sqrt{\mu} \) gives bounded total variation for the cubic terms.
	Testing first with smooth functions and then approximating uniformly yields $\gamma \UU_{k}^{3} \dd A \, \rightharpoonup\, \gamma \dd A$ as $k \to \infty.$ We return to the plane as in
	Subsection~\ref{secconclusion} to conclude the measure convergence of Theorem~\ref{mainhalf}.
	
	\section{Polygonal solutions in higher dimensions}\label{secdimensions}
	
	We extend the construction in Section~\ref{seclow} to \( n \geq 3 \) and \( 0 < s \leq \frac{1}{2} \). We still place the polygon on a circle. In the outer estimates this leaves \( n - 1 \) normal directions of integration. Since \( n - 2 s \) exceeds one for every \( 0 < s < 1 \), the interaction sum converges. We choose \( U \) for the regular profile and \( k^{-2} \) as the order of the width, just as in the planar case below half order. Garrido and Musso~\cite[pp.~88--89]{GM} had conjectured
	that \( \mu_{k} \) would be of order \( k^{-2} \) also in this range.
	At the end of the section we check that for \( (n, s) = (3, \frac{1}{2}) \) the logarithm in the outer inverse estimate does not affect the scale equation.
	
	\subsection{The statement and the conformal setting}\label{sechdsetting}
	
	Throughout let \( n \geq 3 \), \( 0 < s \leq \frac{1}{2} \) and put
	\[
	p = \frac{n + 2 s}{n - 2 s}, \qquad
	\gamma = \frac{\Gamma \big(\frac{n + 2 s}{2} \big)}{\Gamma \big(\frac{n - 2 s}{2} \big)}, \qquad
	U(x) = \Big(\frac{2}{1 + \lvert x \rvert^{2}} \Big)^{\frac{n - 2 s}{2}} \quad (x \in \R^{n}),
	\]
	so \( U \) solves \( (-\Delta)^{s} U = \gamma U^{p} \) in \( \R^{n} \). Translation and dilation
	give \( U_{\mu, \xi}(x) = \mu^{-\frac{n - 2 s}{2}} U((x - \xi)/\mu) \). In this range
	\be \label{hdrange}
	n - 2 s \, >\, 1, \qquad 2 s \, <\, 4 s < n, \qquad n - 2 s > 2 s, \qquad 1 < p \leq 2, \qquad (n - 2 s)(p - 1)
	= 4 s.
	\ee
	Indeed \( p \leq 2 \) is equivalent to \( 6 s \leq n \), with equality only at
	\( (n, s) = (3, \frac{1}{2}) \). The constants \( C_{n, s} \) may depend on \( (n, s) \)
	and on \( \eta_{0} \). We do not claim uniformity as \( s \downarrow 0 \). Let
	\[
	\Gamma \, =\, \{(\cos t, \sin t, 0, \dots, 0):0 \, \leq\, t < 2 \pi\} \subset \R^{n}.
	\]
	
	\begin{theorem}\label{mainhigher}
		Let \( n \geq 3 \) and \( 0 < s \leq \frac{1}{2} \), and define
		\[
		\Lam_{n, s} = 2^{1 - \frac{n - 2 s}{2}} \pi^{2 s - n} \zeta(n - 2 s), \qquad
		d_{n, s} = \Lam_{n, s}^{-\frac{2}{n - 2 s}},
		\]
		where \( \zeta(n - 2 s) = \sum_{l \geq 1} l^{2 s - n} \). For every sufficiently large
		integer \( k \) there is a scale
		\[
		\mu_{k} \, =\, d_{n, s}\, k^{-2} \big(1 + o_{n, s}(1) \big) \ass k \to \infty
		\]
		with the following property. Place the centres at
		\[
		\xi_{j, k} = \sqrt{1 - \mu_{k}^{2}}\, \Big(\cos \frac{2 \pi(j - 1)}{k}, \sin \frac{2 \pi(j
			- 1)}{k}, 0, \dots, 0 \Big), \qquad
		B_{k} = \sum_{j = 1}^{k} U_{\mu_{k}, \xi_{j, k}}.
		\]
		Then \( (-\Delta)^{s} u = \gamma \lvert u \rvert^{p - 1} u \) in \( \R^{n} \) has a
		bounded, finite-energy, nonradial, sign-changing solution
		\[
		u_{k} \, =\, U - B_{k} + \phi_{k},
		\]
		whose remainder satisfies
		\be \label{hdremainder}
		\lvert \phi_{k} \rvert \leq C_{n, s}\, \big\{k^{-s/4} U + k^{-2 s} B_{k} \big\}, \qquad
		\norm{\phi_{k}}_{\dot{H}^{s}(\R^{n})} \leq C_{n, s}\, k^{-s/4}.
		\ee
		The solution is invariant under the rotation by \( 2 \pi/k \) in the first two
		coordinates, under the reflections in \( x_{2}, \dots, x_{n} \), and under the Kelvin
		inversion \( u(x) \mapsto \lvert x \rvert^{2 s - n} u(x/ \lvert x \rvert^{2}) \). It
		converges to \( U \) locally uniformly off \( \Gamma \) as \( k \to \infty \), and
		\( \norm{u_{k}}_{\dot{H}^{s}}^{2} \geq C_{n, s}^{-1} k \).
	\end{theorem}
	
	\medskip\noindent\textit{The sphere and the conformal operator.}
	We use the sphere \( S^{n} \subset \R^{n + 1} \), its area measure \( dA \), and the
	stereographic projection
	\[
	\Pi_{n}(x) = \Big(\frac{2 x}{1 + \lvert x \rvert^{2}}, \frac{1 - \lvert x \rvert^{2}}{1 +
		\lvert x \rvert^{2}} \Big) \in S^{n},
	\qquad dA(\Pi_{n}(x)) = \Big(\frac{2}{1 + \lvert x \rvert^{2}} \Big)^{n} dx = U(x)^{p + 1} \dd x,
	\]
	where the last identity uses \( \frac{n - 2 s}{2}(p + 1) = n \). We write
	\( T_{n} f = U(f \circ \Pi_{n}) \). The conformal operator \( P = P_{n, s} \) on
	\( S^{n} \) is characterized by the covariance
	\be \label{hdcovariance}
	(-\Delta)^{s} \big[U\, (f \circ \Pi_{n}) \big] \, =\, U^{p} \big[(Pf) \circ \Pi_{n} \big].
	\ee
	Its eigenvalue on spherical harmonics of degree \( l \) is
	\( \nu_{l} = \Gamma(l + \frac{n}{2} + s)/\Gamma(l + \frac{n}{2} - s) \). In particular
	\( \nu_{0} = \gamma \) and \( \nu_{1} = p \gamma \), and \( \nu_{l} \) is strictly
	increasing in \( l \). The inverse has the positive kernel
	\[
	P^{-1} f(z) = c_{n, s} \int_{S^{n}}\, \lvert z - y \rvert^{2 s - n} f(y) \dd A(y), \qquad
	c_{n, s} = \frac{\Gamma(\frac{n}{2} - s)}{2^{2 s} \pi^{n/2} \Gamma(s)}.
	\]
	Integrating~\equ{hdcovariance} against \( T_{n} f \) gives the identity \( \norm{T_{n} f}_{\dot{H}^{s}(\R^{n})}^{2} = \int_{S^{n}} fPf \dd A \) for the energy. Also \( \int fPf \dd A \geq \gamma \int f^{2} \dd A \), by the same argument as in Section~\ref{secpreliminaries}. The
	image of the circle \( \Gamma \) under the map \( \Pi_{n} \) is the great circle
	\[
	\Gamma_{S} \, =\, \{(\cos t, \sin t, 0, \dots, 0)\} \subset S^{n},
	\]
	in the equator \( \{z_{n + 1} = 0\} \). Kelvin inversion of weight \( \lvert x \rvert^{2 s - n} \) becomes reflection \( z_{n + 1} \mapsto - z_{n + 1} \).
	
	\medskip\noindent\textit{Symmetry and the reference inverse.}
	For \( k \geq 2 \) we write \( f \in X_{k}^{n} \) when \( f \) is a function on
	\( S^{n} \) which is invariant under the rotation by \( 2 \pi/k \) in the
	\( (z_{1}, z_{2}) \)-plane and under the reflections \( z_{i} \mapsto - z_{i} \),
	\( 2 \leq i \leq n + 1 \). Through \( T_{n} \), these are exactly the symmetries in
	Theorem~\ref{mainhigher}. Recall that the \( n + 1 \) first spherical harmonics are orthogonal to this space, the
	projections on \( z_{1} \) and \( z_{2} \) being zero by the rotational symmetry and those on \( z_{3}, \dots, z_{n + 1} \) by the remaining symmetries.
	
	\begin{lemma}\label{hdreferenceinverse}
		Assume \( q > \frac{n}{2 s} \) and let \( f \in L^{q}(S^{n}) \) have the symmetries defining \( X_{k}^{n} \). There exists a unique continuous function \( \psi = \TT f \) in the class \( X_{k}^{n} \) such that \( (P - p \gamma) \psi = f \), and we have
		\be \label{hdTbound}
		\norm{\TT f}_{\infty} \, \leq\, C_{n, s, q}\, \norm{f}_{q},
		\ee
		for some constant independent of \( k \).
	\end{lemma}
	
	\begin{proof}
		The kernel \( \lvert z - y \rvert^{2 s - n} \) belongs to \( L^{q'}(S^{n}) \), uniformly
		in \( z \), precisely when \( (n - 2 s)q' < n \), that is, when \( q > \frac{n}{2 s} \).
		Thus \( P^{-1} \) maps \( L^{q} \) into \( C(S^{n}) \) and is compact on \( C(S^{n}) \).
		The first harmonics span the kernel of \( P - p \gamma \). On the closed subspace of
		continuous functions orthogonal to these harmonics we can therefore repeat the proof of
		Lemma~\ref{loreferenceinverse}.
	\end{proof}
	
	\medskip\noindent\textit{The polygon and the charts.}
	The spherical vertices are
	\[
	Q_{j} = \Big(\cos \frac{2 \pi(j - 1)}{k}, \sin \frac{2 \pi(j
		- 1)}{k}, 0, \dots, 0 \Big) \in \Gamma_{S}, \qquad 1 \leq j \leq k.
	\]
	For \( 0 < \mu < 1 \) let \( r_{\mu} = \sqrt{1 - \mu^{2}} \), and define
	\[
	B_{j}(z) = \Big(\frac{\mu}{1 - r_{\mu}\, z \cdot Q_{j}} \Big)^{\frac{n - 2 s}{2}}, \qquad S_{k}
	= \sum_{j = 1}^{k} B_{j}.
	\]
	As at the beginning of Subsection~\ref{seccharts}, we obtain
	\( T_{n} B_{j} = U_{\mu, r_{\mu} \hat{Q}_{j}} \), where \( \hat{Q}_{j} \in \R^{n} \)
	consists of the first \( n \) coordinates of \( Q_{j} \). This gives the centres \( \xi_{j, k} \) of Theorem~\ref{mainhigher}, with \( T_{n} S_{k} = B_{k} \) and \( PB_{j} = \gamma B_{j}^{p} \).
	
	Let \( T_{j} \) be a unit tangent to \( \Gamma_{S} \) at \( Q_{j} \). Choose as \( N_{2}, \dots, N_{n} \) the coordinate vectors \( e_{3}, \dots, e_{n + 1} \) of \( \R^{n + 1} \) perpendicular
	to the plane containing \( \Gamma_{S} \). Our chart about \( Q_{j} \) is
	\[
	\sigma_{j}(y) = \frac{1 - \lvert y \rvert^{2}}{1 + \lvert y \rvert^{2}}\, Q_{j} + \frac{2}{1 +
		\lvert y \rvert^{2}} \Big(y_{1} T_{j} + \sum_{i = 2}^{n} y_{i} N_{i} \Big),
	\qquad y \in \R^{n}.
	\]
	This amounts to composing \( \Pi_{n} \) with an orthogonal map of \( \R^{n + 1} \).
	Thus~\equ{hdcovariance} applies in each chart. For \( \epsilon = \mu/(1 + r_{\mu}) \) we find,
	just as in~\equ{chartbubble},
	\[
	U(y)\, B_{j}(\sigma_{j}(y)) \, =\, \epsilon^{-\frac{n - 2 s}{2}}\, U \Big(\frac{y}{\epsilon} \Big).
	\]
	Accordingly, the transport, the rescalings of sources and of functions, and the dilation
	field are
	\[
	(\mathcal{H}_{j} \vp)(\sigma_{j}(y)) = U(y)^{-1} \epsilon^{-\frac{n
			- 2 s}{2}} \vp \Big(\frac{y}{\epsilon} \Big), \qquad
	\wt{f}(Y) = \epsilon^{\frac{n + 2 s}{2}} U(\epsilon Y)^{p} f(\sigma_{1}(\epsilon Y)),
	\]
	\[
	\widehat{g}(Y) = \epsilon^{\frac{n - 2 s}{2}} U(\epsilon Y)\, g(\sigma_{1}(\epsilon Y)), \qquad
	Z = Y \cdot \nabla U + \frac{n - 2 s}{2}\, U = \frac{n - 2 s}{2}\, U\, \frac{1 - \lvert Y \rvert^{2}}{1
		+ \lvert Y \rvert^{2}}.
	\]
	As in Subsection~\ref{seccharts}, \( P(\mathcal{H}_{1} \vp) = f \) is equivalent to
	\( (-\Delta)^{s} \vp = \wt{f} \), the rescalings commute with \( F \) since
	\( \frac{n - 2 s}{2} p = \frac{n + 2 s}{2} \), and \( \lvert \vp \rvert \leq AU \)
	implies \( \lvert \mathcal{H}_{j} \vp \rvert \leq AB_{j} \). Define \( J_{j} \) at \( Q_{j} \) by \( \wt{J_{j}} = U^{p - 1} Z \) in chart number \( j \).
	Choose \( \chi_{j} \) and \( \chi \) from a radial \( \chi_{0} \) as in
	Subsection~\ref{seccorrection}, with \( y \in \R^{n} \).
	
	Reflection \( z_{2} \mapsto - z_{2} \) sends \( Q_{j} \) to \( Q_{k + 2 - j} \) and reverses the
	sign of \( y_{1} \). For \( 2 \leq i \leq n \), reflection across \( z_{i + 1} = 0 \) reverses
	\( y_{i} \). The last reflection is Kelvin inversion. Evenness in each \( Y_{i} \) thus rules
	out the translations \( \pp_{Y_{i}} U \). By~\cite{DDS} the even
	bounded kernel is therefore spanned by \( Z \) for the operator \( L_{0} = (-\Delta)^{s} - p \gamma U^{p - 1} \).
	
	\subsection{The inner inverse}\label{sechdinner}
	
	For functions defined in \( \R^{n} \) we take the norms
	\[
	\norm{v}_{X} = \sup_{Y} (1 + \lvert Y \rvert)^{2 s}\, \lvert v(Y) \rvert, \qquad \norm{f}_{**}
	= \operatorname*{ess\,sup}_{Y}(1 + \lvert Y \rvert)^{4 s}\, \lvert f(Y) \rvert,
	\]
	and, for \( R \geq 1 \), the weight
	\[
	\omega_{R}(Y) =
	\begin{cases}
		(1 + \lvert Y \rvert)^{-2 s}, & \lvert Y \rvert \leq R, \\
		(1 + R)^{n - 4 s}(1 + \lvert Y \rvert)^{2 s - n}, & \lvert Y \rvert > R,
	\end{cases}
	\qquad \norm{v}_{R} = \sup_{Y} \frac{\lvert v(Y) \rvert}{\omega_{R}(Y)}.
	\]
	Since \( n - 4 s > 0 \), the same argument as for~\equ{lohybridU} gives
	\be \label{hdhybridU}
	\norm{v}_{X} \, \leq\, \norm{v}_{R}, \qquad \lvert v \rvert \, \leq\, C_{n, s}\, R^{n - 4 s}\,
	\norm{v}_{R}\, U \inn \R^{n}.
	\ee
	By~\equ{hdrange}, the weight rules~\equ{innerweightrules} hold in the form
	\[
	(1 + \lvert Y \rvert)^{4 s} U^{p - 1} \approx _{n, s} 1, \qquad
	(1 + \lvert Y \rvert)^{4 s} U^{p} \approx _{n, s}(1 + \lvert Y \rvert)^{2 s - n}.
	\]
	
	\begin{lemma}\label{hdinnerinverse}
		Lemma~\ref{loinnerinverse} holds in \( \R^{n} \) for sources even in each coordinate, with \( Z \) in place of \( Z_{0} \) and with the norms and weight defined above. In particular, suppose
		\( L_{0} + q = (-\Delta)^{s} - b_{R} \), with \( b_{R} \) supported in \( B_{CR} \) and \( \lvert b_{R} \rvert \leq CU^{p - 1} \). For \( f \) supported in \( B_{CR} \) the projected solution satisfies
		\[
		\norm{v}_{R} + \lvert c \rvert \, \leq\, C_{n, s}\, \norm{f}_{**},
		\]
		uniformly in \( R \), with \( v/U \) converging to a finite limit at infinity.
	\end{lemma}
	
	\begin{proof}
		We describe only the modifications to the proof of Lemma~\ref{loinnerinverse}. Let \( I_{2 s} = (-\Delta)^{-s} \) be the Riesz potential in dimension \( n \), whose kernel is a constant
		multiple of \( \lvert X - Y \rvert^{2 s - n} \). If \( r = \lvert X \rvert \geq 2 \), the
		integral of \( \lvert X - Y \rvert^{2 s - n}(1 + \lvert Y \rvert)^{-4 s} \) in the region \( \lvert Y \rvert < r/2 \) is bounded by \( C_{n, s} r^{2 s - n} r^{n - 4 s} = C_{n, s} r^{-2 s} \) since \( 4 s < n \), while in \( \lvert X - Y \rvert < r/2 \) we get a bound \( C_{n, s} r^{-4 s} r^{2 s} \). Elsewhere we obtain the same by scaling. Hence
		\[
		\int_{\R^{n}}\, \lvert X - Y \rvert^{2 s - n}(1 + \lvert Y \rvert)^{-4 s} \dd Y \leq C_{n, s}(1 +
		\lvert X \rvert)^{-2 s},
		\]
		namely \( \norm{I_{2 s} f}_{X} \leq C_{n, s} \norm{f}_{**} \), in view of \( 2 s < 4 s < n \)
		in~\equ{hdrange}.
		
		For the compactness of \( v \mapsto I_{2 s}(p \gamma U^{p - 1} v) \) in the norm \( \norm{\cdot}_{X} \) we recall that the right-hand side is bounded by \( C_{n, s} \norm{v}_{X}(1 + \lvert Y \rvert)^{-6 s} \). Since for data supported in a fixed ball the potentials are
		locally equicontinuous and have uniformly small tails in \( X \) by \( n - 2 s > 2 s \), it
		suffices to check that the contribution from outside \( B_{L} \) is of order \( O_{n, s}(L^{-2 s}) \) in operator norm. Repeat the preceding argument with \( 6 s \leq n \). For \( 6 s < n \) the integral
		in \( L < \lvert Y \rvert < r/2 \) is bounded by \( C_{n, s} r^{2 s - n} r^{n - 6 s} = C_{n, s} r^{-4 s} \) and thus, after multiplication by the weight, by \( C_{n, s} L^{-2 s} \) if \( r > 2 L \). For \( 6 s = n \), which occurs only if \( (n, s) = (3, \frac{1}{2}) \), we have the bound
		\( C_{n, s} r^{-4 s} \log (r/L) \). Let \( r = L \rho \) and observe that \( \sup_{\rho \geq 2} \rho^{-2 s} \log \rho < \infty \). With the weight we get \( C_{n, s} L^{-2 s} \), thus avoiding
		for \( 6 s = n \) an extra factor \( \log L \). The two remaining integrals are estimated as in
		dimension two.
		
		We apply~\cite{DDS}, according to which \( Z \) spans the even kernel, with corresponding
		orthogonality \( \int fZ = 0 \). For absolute convergence use \( \lvert fZ \rvert \leq C_{n, s} \norm{f}_{**}(1 + \lvert Y \rvert)^{-4 s - (n - 2 s)} = C_{n, s} \norm{f}_{**}(1 + \lvert Y \rvert)^{-n - 2 s} \) and the bound on the potential of \( U^{p - 1} \lvert Z \rvert \) by \( C_{n, s} U \), owing to the decay \( (1 + \lvert Y \rvert)^{-n - 2 s} \) of the source. We find
		\( c \), normalize, derive the bound and treat the perturbation as in
		Lemma~\ref{loinnerinverse}.
		
		Let \( A = \norm{f}_{**} \). In \( v = I_{2 s}(b_{R} v + f) + c\, Z/(p \gamma) \), the term \( b_{R} v + f \) vanishes off \( B_{CR} \), is bounded by \( C_{n, s} A(1 + \lvert Y \rvert)^{-4 s} \) in absolute value and has absolute integral at most \( C_{n, s} AR^{n - 4 s} \). If \( \lvert Y \rvert > 2 CR \), its potential is bounded by \( C_{n, s} AR^{n - 4 s} \lvert Y \rvert^{2 s - n} \leq C_{n, s} A\, \omega_{R} \). If \( R < \lvert Y \rvert \leq 2 CR \), we
		already have \( \lvert v \rvert \leq C_{n, s} A(1 + \lvert Y \rvert)^{-2 s} \), comparable with
		\( A\, \omega_{R} \) by \( n - 4 s = (n - 2 s) - 2 s \). Besides \( \lvert cZ \rvert \leq C_{n, s} AU \leq
		C_{n, s} A\, \omega_{R} \). Compact support allows expansion of the potential at infinity,
		giving the relative limit.
	\end{proof}
	
	As in Section~\ref{seclow}, \( \mathcal{X}_{R} \) consists of continuous functions even in each
	variable with finite norm \( \norm{\cdot}_{R} \), satisfying \( \int U^{p - 1} Zv = 0 \), with
	\( v/U \) continuous at infinity. For given \( R \) we have a closed subspace of a Banach space.
	
	\subsection{The error, the correction equations and the scale}
	\label{sechdconstruction}
	
	The two contractions of Section~\ref{seclow} apply with the above weights for dimension \( n \). Outside we integrate in \( n - 1 \) normal directions, while inside we have compactly
	supported cutoff terms and an explicit dilation term, hence the decay of the bubble. Let \( h = k^{-1} \) and
	\[
	\mu = d\, h^{2}, \qquad d \in I_{n, s} := \big[\tfrac{1}{2} d_{n, s},\, 2 d_{n, s} \big], \qquad
	R = k.
	\]
	The following relations hold uniformly for \( d \in I_{n, s} \):
	\[
	\epsilon^{\frac{n - 2 s}{2}} \approx _{n, s} h^{n - 2 s}, \qquad R^{2 s - n} = h^{n - 2 s}, \qquad
	h^{n - 2 s} R^{n - 4 s} = h^{2 s} = o(h^{s/4}) \ass k \to \infty,
	\]
	For the cutoff \( \widehat{\chi}(Y) = \chi_{0}(\epsilon Y) \), choose \( C_{1} > 1 \) so that \( \operatorname{supp}\widehat{\chi} \subset B_{C_{1} R} \) and
	\( \widehat{\chi} = 1 \) in \( B_{R/C_{1}} \). In particular
	\( U \geq C_{n, s}^{-1} h^{n - 2 s} \) on \( \operatorname{supp}\widehat{\chi} \), and
	\( U \leq C_{n, s} h^{n - 2 s} \) on \( \operatorname{supp}(1 - \widehat{\chi}) \).
	
	\begin{lemma}\label{hdpolygon}
		Let \( t = \operatorname{dist}(z, \Gamma_{S}) \). On the support of \( 1 - \chi \),
		\be \label{hdsumouter}
		S_{k} \leq C_{n, s}\, \Big(\frac{h}{t + h} \Big)^{n - 2 s - 1}, \qquad
		\sum_{j} B_{j}^{p} \leq C_{n, s}\, \Big(\frac{h}{t + h} \Big)^{n + 2 s - 1}.
		\ee
		On the support of \( \chi_{j} \), \( \sum_{l \neq j} B_{l} \leq C_{n, s} \) and
		\( \lvert \nabla_{S^{n}} \sum_{l \neq j} B_{l} \rvert \leq C_{n, s} h^{-1} \). Finally,
		\be \label{hdvertexsum}
		\sum_{j \neq 1}\, \lvert Q_{j} - Q_{1} \rvert^{2 s - n} = \Sigma_{n, s}\, k^{n - 2 s} \big(1
		+ o(1) \big) \ass k \to \infty, \qquad
		\Sigma_{n, s} = 2(2 \pi)^{2 s - n} \zeta(n - 2 s).
		\ee
	\end{lemma}
	
	\begin{proof}
		Write \( z = (\varrho \cos \theta_{z}, \varrho \sin \theta_{z}, z') \) with
		\( z' \in \R^{n - 1} \) and \( \varrho^{2} + \lvert z' \rvert^{2} = 1 \). We get \( \lvert z - Q(\theta) \rvert^{2} = t^{2} + 4 \varrho \sin^{2} \frac{\theta - \theta_{z}}{2} \), where \( t^{2} = 2(1 - \varrho) \). Since \equ{angulardistanceformula} is all we used to prove~\equ{positivesum}, the same bound
		holds on \( S^{n} \) with \( t \) replacing \( d \). By~\equ{denominator} whenever \( \lvert z - Q_{j} \rvert \geq \eta_{0} h \) we have \( 1 - r_{\mu} z \cdot Q_{j} \geq \frac{1}{4} \lvert z - Q_{j} \rvert^{2} \), and hence
		\[
		B_{j} \leq C_{n, s}\, h^{n - 2 s}\, \lvert z - Q_{j} \rvert^{2 s - n}, \qquad B_{j}^{p}
		\leq C_{n, s}\, h^{n + 2 s}\, \lvert z - Q_{j} \rvert^{-n - 2 s},
		\]
		since \( \mu^{\frac{n - 2 s}{2}} \approx h^{n - 2 s} \) and \( \mu^{\frac{n + 2 s}{2}} \approx
		h^{n + 2 s} \). The positive sum estimate with the exponents \( n - 2 s > 1 \) and
		\( n + 2 s \) gives~\equ{hdsumouter}. On a core,
		\( \sum_{l \neq j} B_{l} \leq C_{n, s} h^{n - 2 s} \sum_{m \geq 1} (hm)^{2 s - n} \leq C_{n, s} \) and
		\( \sum_{l \neq j} \lvert \nabla B_{l} \rvert \leq C_{n, s} h^{n - 2 s} \sum_{m \geq 1} (hm)^{2 s - n - 1} \leq
		C_{n, s} h^{-1} \), because \( n - 2 s > 1 \). The proof of the vertex sum is the same as for
		\equ{lovertexsum}. Since \( n - 2 s > 1 \), the series is dominated by the
		nearest vertices, and dominated convergence in \( l \) gives
		\( k^{2 s - n} \sum_{1 \leq l \leq k/2} (2 \sin \frac{\pi l}{k})^{2 s - n} \to (2 \pi)^{2 s - n} \zeta(n - 2 s) \ass k \to \infty \).
	\end{proof}
	
	\medskip\noindent\textit{The outer error.}
	Let \( W_{k} = 1 - S_{k} \) and \( E = \gamma\{F(W_{k}) - 1 + \sum_{j} B_{j}^{p}\} \), so
	that \( PW_{k} = \gamma F(W_{k}) - E \). On the support of \( 1 - \chi \), \( W_{k} \) is
	bounded and \( \lvert E \rvert \leq C_{n, s}(S_{k} + \sum_{j} B_{j}^{p}) \). Take
	\[
	q \, =\, \frac{n}{s} \, >\, \frac{n}{2 s}.
	\]
	The tube \( \{t < r\} \) about \( \Gamma_{S} \) has measure of order \( r^{n - 1} \). For nonincreasing \( G \) we have \( \int_{S^{n}} G(t) \dd A \leq C_{n} \int_{0}^{2} G(t)\, t^{n - 2} \dd t \). For \( b > 0 \),
	\[
	\int_{0}^{2} \Big(\frac{h}{t + h} \Big)^{bq} t^{n - 2} \dd t \leq C_{n, s, q}
	\begin{cases}
		h^{bq}, & bq < n - 1, \\
		h^{n - 1}(1 + \lvert \log h \rvert), & bq = n - 1, \\
		h^{n - 1}, & bq > n - 1.
	\end{cases}
	\]
	Split the integral at \( t = h \). The \( L^{q} \) norm of \( (h/(t + h))^{b} \)
	is at most \( C_{n, s} h^{\min \{b, (n - 1)/q\}}(1 + \lvert \log h \rvert)^{1/q} \). In~\equ{hdsumouter} we have \( b \geq n - 2 s - 1 \geq 1 \) and \( (n - 1)/q = s(n - 1)/n \geq 2 s/3 \). Both exponents exceed \( s/4 \), so we absorb the logarithm to get
	\be \label{hdoutererror}
	\norm{(1 - \chi)E}_{q} \, \leq\, C_{n, s}\, h^{s/4}.
	\ee
	For the coefficient \( A_{k} = p \gamma[(1 - \chi) \lvert W_{k} \rvert^{p - 1} - 1] \) of the
	outer linearized equation we obtain \( \norm{A_{k}}_{q} = o(1) \) as \( k \to \infty \). Indeed,
	the part of the reference term that we omit has support of measure \( O(kh^{n}) = O(h^{n - 1}) \). On the outer support we can use dominated convergence in \( \big||1 - S_{k}|^{p - 1} - 1 \big| \leq C_{n, s}(S_{k} + S_{k}^{p - 1}) \). It is the integration in the \( n - 1 \)
	directions normal to the circle that gives smallness of the outer error for \( q > \frac{n}{2 s} \) as required in Lemma~\ref{hdreferenceinverse}. We can therefore use the outer inverse
	throughout the low-order range under consideration.
	
	\medskip\noindent\textit{The inner approximation.}
	In the inner variables let \( \widehat{W_{k}} = \mathcal{W} = -U + V_{1} \) with \( V_{1} = \epsilon^{\frac{n - 2 s}{2}} U(\epsilon Y)[1 - \sum_{j \neq 1} B_{j}](\sigma_{1}(\epsilon Y)) \). Lemma~\ref{hdpolygon} gives on the support of \( \widehat{\chi} \)
	\be \label{hdV1}
	\lvert V_{1} \rvert \leq C_{n, s}\, h^{n - 2 s}, \qquad U \geq C_{n, s}^{-1} h^{n - 2 s}, \qquad
	\lvert \mathcal{W} \rvert \leq C_{n, s}\, U, \qquad
	\norm{\widehat{\chi}\, \wt{E}}_{**} \leq C_{n, s}\, h^{n - 2 s}.
	\ee
	As in the derivation of~\equ{loinnererrorbound}, the leading term \( F(-U + V_{1}) + U^{p} \)
	is \( O_{n, s}(h^{n - 2 s} U^{p - 1}) \). The rescaled powers of the central bubble and the
	other bubbles are \( O_{n, s}(h^{(n - 2 s)p}) \), giving in the weighted norm \( h^{(n - 2 s)p} R^{4 s} = h^{n - 2 s} \) because \( (n - 2 s)(p - 1) = 4 s \). As \( p \leq 2 \), the coefficient perturbation satisfies
	\be \label{hdqk}
	q_{k} = p\, \gamma \big[U^{p - 1} - \widehat{\chi}\, \lvert \mathcal{W} \rvert^{p - 1} \big], \qquad
	\norm{q_{k} v}_{**} \leq C_{n, s}\, h^{2 s}\, \norm{v}_{X}.
	\ee
	On the core~\equ{lotaylor6} gives \( \lvert U^{p - 1} - \rvert \mathcal{W}|^{p - 1}| \leq
	C \lvert V_{1} \rvert^{p - 1} \leq Ch^{(n - 2 s)(p - 1)} = Ch^{4 s} \) and after weighting \( h^{4 s} R^{2 s} = h^{2 s} \). Outside, the cutoff tail gives \( C_{n, s} R^{-2 s} = C_{n, s} h^{2 s} \). Since \( L_{0} + q_{k} = (-\Delta)^{s} - p \gamma \widehat{\chi} \lvert \mathcal{W} \rvert^{p - 1} \), the
	potential vanishes outside \( B_{C_{1} R} \) and is bounded by \( C_{n, s} U^{p - 1} \).
	We may therefore apply Lemma~\ref{hdinnerinverse}, uniformly in \( k \) and \( d \).
	
	\medskip\noindent\textit{The two contractions.}
	Fix \( d \in I_{n, s} \). The corrections we seek are \( \Phi = \sum_{j} \mathcal{H}_{j} \vp \), with \( \vp \) even and independent of the vertex, and \( \psi \) continuous in \( X_{k}^{n} \).
	Setting \( S = E + p \gamma \lvert W_{k} \rvert^{p - 1}(\Phi + \psi) + \gamma N_{W_{k}}(\Phi + \psi) \) the system for the corrections is
	\[
	P \psi \, =\, (1 - \chi)S, \qquad P(\mathcal{H}_{j} \vp) \, =\, \chi_{j} S + c\, J_{j} \quad (1 \leq j \leq k).
	\]
	Thus, adding these equations we get the error \( c \sum_{j} J_{j} \) of \( W_{k} + \Phi + \psi \) in \( P \UU = \gamma F(\UU) \).
	
	For \( A = \norm{\vp}_{R} \leq Mh^{n - 2 s} \) we deduce from~\equ{hdhybridU} that the tails,
	both outside and on the first core with its bubble omitted, are bounded by \( C_{n, s}\allowbreak AR^{n - 4 s} \leq
	C_{n, s} Mh^{2 s} \). Transfer the reference linearization to the left as in
	\equ{loouterequation}. Using~\equ{hdTbound}, \equ{hdoutererror} and \( \norm{A_{k}}_{q} = o(1) \) as in Subsection~\ref{seclowcorrection} gives an outer solution satisfying
	\be \label{hdpsi}
	\norm{\psi(\vp)}_{\infty} \leq C_{n, s}\, h^{s/4}, \qquad
	\norm{\psi(\vp_{1}) - \psi(\vp_{2})}_{\infty} \leq C_{n, s}\, R^{n - 4 s}\, \norm{\vp_{1}
		- \vp_{2}}_{R}.
	\ee
	As \( p \leq 2 \), \equ{lotaylor4} bounds the remainder by a constant times the \( p \)-th
	power of the correction, smaller than the radius of the ball. By~\equ{lotaylor5} the Lipschitz
	constant tends to zero. The linear
	contribution fits in the ball since \( h^{n - 2 s} R^{n - 4 s} = h^{2 s} = o(h^{s/4}) \) as \( k \to \infty \).
	
	After inserting the outer solution, define \( V_{2} \) by
	\( V_{2} = \widehat{\psi + \sum_{j \neq 1} \mathcal{H}_{j} \vp} \) in the first chart.
	Since \( \epsilon^{\frac{n - 2 s}{2}} U(\epsilon Y) \leq C_{n, s} h^{n - 2 s} \), \equ{hdpsi}
	gives
	\[
	\lvert V_{2} \rvert \leq C_{n, s}\, h^{n - 2 s} \big(h^{s/4} + Mh^{2 s} \big), \qquad
	\lvert V_{2, 1} - V_{2, 2} \rvert \leq C_{n, s}\, h^{2 s}\, \norm{\vp_{1} - \vp_{2}}_{R}.
	\]
	The inner equation is
	\[
	(L_{0} + q_{k}) \vp = \widehat{\chi}\, \wt{E} + p\, \gamma\, \widehat{\chi}\,
	\lvert \mathcal{W} \rvert^{p - 1} V_{2}
	+ \gamma\, \widehat{\chi}\, N_{\mathcal{W}}(\vp + V_{2}) + c\, U^{p - 1} Z \qquad \text{in }\R^{n}.
	\]
	On \( \lvert Y \rvert \leq C_{1} R \) we have
	\( \lvert \vp + V_{2} \rvert \leq C_{n, s} Mh^{n - 2 s}\{(1 + \lvert Y \rvert)^{-2 s} + h^{s/4}\} \).
	By~\equ{lotaylor4},
	\[
	\norm{\widehat{\chi}\, N_{\mathcal{W}}(\vp + V_{2})}_{**} \leq C_{n, s}\, M^{p}\, h^{n - 2 s} \big(h^{2 sp}
	+ h^{sp/4} \big) = o(h^{n - 2 s}) \ass k \to \infty.
	\]
	Here we used \( p \leq2 \) and \( h^{(n - 2 s)p} R^{4 s} = h^{n - 2 s} \). The two
	contributions to the weighted norm are bounded, up to a constant, by
	\[
	h^{(n - 2 s)p} R^{4 s - 2 sp} \, =\, h^{n - 2 s + 2 sp}, \qquad
	h^{(n - 2 s)p + sp/4} R^{4 s} \, =\, h^{n - 2 s + sp/4},
	\]
	respectively. Since \( h^{(n - 2 s)(p - 1)} = h^{4 s} \), \equ{lotaylor5} gives the following
	estimate for the Lipschitz constant
	\[
	O_{n, s} \big(h^{(n - 2 s)(p - 1)} R^{2 s}\{R^{-2 s(p - 1)} + h^{s(p - 1)/4}\} \big)
	= O_{n, s} \big(h^{2 sp} + h^{2 s + s(p - 1)/4} \big) = o(1) \ass k \to \infty.
	\]
	The term linear in \( V_{2} \) has source norm \( O_{n, s}(h^{n - 2 s + s/4}) \) and Lipschitz
	constant \( O_{n, s}(h^{2 s}) \). By the projected estimate and~\equ{hdV1} we have a contraction on \( \norm{\vp}_{R} \leq Mh^{n - 2 s} \) for \( M \) large and then \( k \) sufficiently large.
	
	We get \( \lvert c_{k}(d) \rvert \leq C_{n, s} h^{n - 2 s} \). With \( k \) fixed, the spaces do not depend on \( d \) and for any given input \( \mathcal{M}_{d} \) varies continuously. As in Proposition~\ref{loprojectedsolution} we deduce from~\equ{fixedpointcontinuity}
	continuity of \( \vp_{d} \) and hence of \( c_{k}(d) \).
	
	\medskip\noindent\textit{The scale equation.}
	For each \( k \), in the equation for \( (-\Delta)^{s} \vp \) we have bounded compactly
	supported data plus \( cU^{p - 1} Z \), both in \( L^{2 n/(n + 2 s)} \). By dual Sobolev \( \vp \in \dot{H}^{s} \), allowing us to test against \( Z \) even before fixing the scale. The
	uniform energy estimate follows afterwards.
	
	Replacing bubbles by tails at \( Q_{1} \) gives an error \( O_{n, s}((\mu/h)^{2}) \).
	By~\equ{hdvertexsum}
	\[
	J_{k}(d) \, =\, 1 - \sum_{j \neq 1} B_{j}(Q_{1}) \, =\, 1 - \Lam_{n, s}\, d^{\frac{n - 2 s}{2}} + o(1) \ass k \to \infty,
	\]
	uniformly for \( d \in I_{n, s} \), observing that \( B_{j}(Q_{1}) = (2 \mu)^{\frac{n - 2 s}{2}} \lvert Q_{j} - Q_{1} \rvert^{2 s - n}(1 + O(\mu^{2}/h^{2})) \) and
	\[
	(2\, \mu)^{\frac{n - 2 s}{2}}\, \Sigma_{n, s}\, k^{n - 2 s} = 2^{\frac{n
			- 2 s}{2}}\, \Sigma_{n, s}\, d^{\frac{n - 2 s}{2}}
	= \Lam_{n, s}\, d^{\frac{n - 2 s}{2}}.
	\]
	We also have in the core that \( J = 1 - \sum_{j \neq 1} B_{j} \) is bounded, with gradient \( O_{n, s}(h^{-1}) \). Hence \( \lvert V_{1} - (2 \epsilon)^{\frac{n - 2 s}{2}} J_{k}(d) \rvert \leq C_{n, s} h^{n - 2 s} \min \{1, (\epsilon/h) \lvert Y \rvert \} \) on the support of \( \widehat{\chi} \). Recalling that \( U^{p - 1} \lvert Z \rvert \leq
	C_{n, s}(1 + \lvert Y \rvert)^{-n - 2 s} \),
	\[
	\int_{\R^{n}} U^{p - 1}\, \lvert Z \rvert \min \Big\{1, \frac{\epsilon}{h}\,
	\lvert Y \rvert \Big\} \dd Y
	\leq C_{n, s}\, \Big(\frac{\epsilon}{h} \Big)^{2 s} \Big(1 + \Big| \log \frac{\epsilon}{h} \Big|\Big)
	= o(1) \ass k \to \infty,
	\]
	where the logarithm occurs only at \( s = \frac{1}{2} \). We lose at most \( O_{n, s}(R^{-2 s}) \) in cutting off. The leading projection of the error is therefore \( -A_{n, s}(2 \epsilon)^{\frac{n - 2 s}{2}} J_{k}(d) + o(h^{n - 2 s}) \) as \( k \to \infty \), with positive constants
	\[
	A_{n, s} = -p\, \gamma \int_{\R^{n}} U^{p - 1} Z = \frac{(n - 2 s) \gamma}{2} \int_{\R^{n}} U^{p} > 0,
	\qquad
	D_{n, s} = \int_{\R^{n}} U^{p - 1} Z^{2} > 0.
	\]
	The formula for \( A_{n, s} \) follows on integrating by parts, since \( \int U^{p - 1} Z = (-\frac{n}{p} + \frac{n - 2 s}{2}) \int U^{p} \) and \( p \cdot \frac{n - 2 s}{2} = \frac{n + 2 s}{2} \).
	
	Let us bound the remaining terms in the projection. The estimate \( C_{n, s} h^{(n - 2 s)p} \)
	for the nonlinear error in \( F(-U + V_{1}) \) follows from \equ{lotaylor4}. Thus the integral
	against \( Z \) is bounded by
	\[
	C_{n, s}\, h^{(n - 2 s)p} \int_{B_{C_{1} R}}\, \lvert Z \rvert \leq C_{n, s}\, h^{(n - 2 s)p} R^{2 s}
	= C_{n, s}\, h^{n} = o(h^{n - 2 s}) \ass k \to \infty.
	\]
	The powers of the central and remote terms, after rescaling, are bounded in the same way. The pairing of the potential perturbation with the inner correction is \( O_{n, s}(h^{2 s} h^{n - 2 s}) \) by~\equ{hdqk}
	and~\equ{hdhybridU}. The linear term in \( V_{2} \) and the nonlinear correction have source
	norm \( o(h^{n - 2 s}) \) as \( k \to \infty \). The corresponding pairings have that bound as well, because \( \int (1 + \lvert Y \rvert)^{-4 s} \lvert Z \rvert < \infty \). The scale equation thus becomes
	\[
	D_{n, s}\, c_{k}(d) = A_{n, s}\, (2\, \epsilon)^{\frac{n - 2 s}{2}} \Big[1 - \Lam_{n, s}\, d^{\frac{n
			- 2 s}{2}} + o(1) \Big] \ass k \to \infty,
	\]
	uniformly on \( I_{n, s} \). The function
	\( d \mapsto 1 - \Lam_{n, s} d^{\frac{n - 2 s}{2}} \) is decreasing, has the simple zero
	\( d_{n, s} \), and takes the values \( 1 - 2^{-\frac{n - 2 s}{2}} > 0 \) and
	\( 1 - 2^{\frac{n - 2 s}{2}} < 0 \) at the endpoints of \( I_{n, s} \). The intermediate
	value theorem gives \( c_{k}(d_{k}) = 0 \) with \( d_{k} \to d_{n, s} \) as \( k \to \infty \). This proves the
	asymptotic formula for the scale, and the exact equation for
	\( \UU_{k} = W_{k} + \Phi + \psi \) on \( S^{n} \).
	
	\subsection{Remainder, energy and the three-dimensional borderline}
	\label{sechdconclusion}
	
	Under the transformation \( T_{n} \) we obtain a solution in \( \R^{n} \),
	\[
	u_{k} \, =\, T_{n} \UU_{k} \, =\, U - B_{k} + \phi_{k}, \qquad \phi_{k} = T_{n}(\Phi + \psi).
	\]
	Indeed, by the global estimate for the transports and~\equ{hdpsi},
	\[
	\lvert \Phi \rvert \leq C_{n, s} h^{n - 2 s} R^{n - 4 s} S_{k} = C_{n, s} h^{2 s} S_{k},
	\qquad \norm{\psi}_{\infty} \leq C_{n, s} h^{s/4}.
	\]
	This is the pointwise bound~\equ{hdremainder}.
	
	For \( d = d_{k} \) the inner source has support in \( B_{C_{1} R} \) and absolute value bounded
	by \( C_{n, s} h^{n - 2 s}(1 + \lvert Y \rvert)^{-4 s} \). With the dual critical exponent \( q' = 2 n/(n + 2 s) \) we find
	\[
	4 sq' \, <\, n \quad \Longleftrightarrow \quad n \, >\, 6 s, \qquad
	\frac{n - 4 sq'}{q'} = \frac{n}{2} - 3 s.
	\]
	Integrating \( (1 + \lvert Y \rvert)^{-4 sq'} \) over the ball gives the following bound on the \( L^{q'} \)
	norm of the source:
	\[
	C_{n, s}\, h^{n - 2 s}
	\begin{cases}
		R^{\frac{n}{2} - 3 s}, & n > 6 s, \\
		(1 + \log R)^{1/q'}, & n = 6 s.
	\end{cases}
	\]
	Here \( n = 6 s \) only for \( (n, s) = (3, \frac{1}{2}) \). The dual Sobolev estimate, summed over the \( k \) transported corrections, bounds their total energy by
	\[
	C_{n, s}\, k\, h^{n - 2 s} R^{\frac{n}{2} - 3 s}(1 + \lvert \log h \rvert) = C_{n, s}\, h^{\frac{n}{2} + s
		- 1}(1 + \lvert \log h \rvert) = o(h^{s/4}) \ass k \to \infty.
	\]
	In the outer equation we have an \( L^{q} \) bound of order \( O_{n, s}(h^{s/4}) \) for \( q = n/s > 2 \) on the right-hand side. Hence the outer correction contributes \( O_{n, s}(h^{s/4}) \) to the energy by the spectral bound on \( P^{-1} \). This and the energy identity prove
	\equ{hdremainder}.
	
	Since \( k \mu_{k}^{\frac{n - 2 s}{2}} = O_{n, s}(k^{1 - n + 2 s}) \to0 \) as \( k \to \infty \), the bubble sum tends locally uniformly to zero off \( \Gamma \), where \( u_{k} \to U \). Rescaling at
	a vertex gives \( -U \). Thus \( u_{k} \) changes sign. There the value is negative of order \( \mu_{k}^{-\frac{n - 2 s}{2}} \), while halfway to the next vertex at the same radius it stays
	bounded. Hence \( u_{k} \) is nonradial. The charts and spaces give the remaining symmetries.
	Disjoint balls of fixed inner radius yield
	\[
	\int \lvert u_{k} \rvert^{p + 1} \, \geq\, C_{n, s}^{-1} k.
	\]
	Testing against \( u_{k} \) proves divergence of the energy. This ends the
	proof of Theorem~\ref{mainhigher}.
	
	\begin{remark}\label{hdborderline}
		In dimension three, the logarithmic factor appears when we apply the outer inverse to the
		error. Write
		\[
		\B \, =\, n - 4 s \, \geq\, 1.
		\]
		In taking the potential of order \( 2 s \) of a bubble tail we convolve two kernels with
		exponent \( n - 2 s \). The resulting exponent is \( n - 4 s \). At a given vertex the
		interaction still has exponent \( n - 2 s \).
		
		Recall that we have the pointwise estimate \( C_{n, s}(1 - \chi)(S_{k} + \sum_{j} B_{j}^{p}) \)
		for the outer error. On its support we can bound the bubble and its power respectively by \( C_{n, s} h^{n - 2 s} \lvert y - Q_{j} \rvert^{2 s - n} \) and \( C_{n, s} h^{n + 2 s} \lvert y - Q_{j} \rvert^{-n - 2 s} \). In a local chart we split the integral into two balls, one about each
		singularity of the integrand, and the region left over. We find
		\[
		\int_{S^{n}}\, \lvert z - y \rvert^{2 s - n}\, \lvert y - Q_{j} \rvert^{2 s - n} \dd A(y)
		\leq C_{n, s}\, \lvert z - Q_{j} \rvert^{-\B}.
		\]
		After scaling by \( \lvert z - Q_{j} \rvert \) the integral over the last region is bounded
		because \( 2(n - 2 s) > n \), that is, \( n > 4 s \). Leaving out the ball \( \lvert y - Q_{j} \rvert < ch \) gives the estimate \( C_{n, s}(h + \lvert z - Q_{j} \rvert)^{-\B} \). In the case
		of the power \( n + 2 s \) we use in the same computation the truncated mass \( O_{n, s}(h^{n + 2 s} h^{-2 s}) = O_{n, s}(h^{n}) \) and get \( C_{n, s} h^{n}(h + \lvert z - Q_{j} \rvert)^{2 s - n} \). These bounds
		hold also for the smooth parts of the spherical kernel. The positivity of \( P^{-1} \) gives
		\[
		P^{-1} \big( \lvert (1 - \chi)E \rvert \big)(z) \leq C_{n, s}\, \Big[h^{n - 2 s} \sum_{j} (h + \lvert z
		- Q_{j} \rvert)^{-\B}
		+ h^{n} \sum_{j} (h + \lvert z - Q_{j} \rvert)^{2 s - n} \Big].
		\]
		Summing in angular order bounds the first sum by \( C_{n, s} h^{-\B} \) for \( \B > 1 \) and \( C_{n} h^{-1}(1 + \lvert \log h \rvert) \) for \( \B = 1 \). For the second sum \( n - 2 s > 1 \) gives the bound \( C_{n, s} h^{2 s - n} \). In \( \TT = (I - p \gamma P^{-1})^{-1} P^{-1} \) the first
		factor is bounded on continuous functions orthogonal to the first harmonics. Positivity gives \( \lvert P^{-1} f \rvert \leq P^{-1} \lvert f \rvert \), whence \( \norm{\TT f}_{\infty} \leq C_{n, s} \norm{P^{-1} \lvert f \rvert}_{\infty} \).
		Hence
		\[
		\norm{\TT((1 - \chi)E)}_{\infty} \leq C_{n, s}
		\begin{cases}
			h^{2 s}, & n > 4 s + 1, \\
			h\, (1 + \lvert \log h \rvert), & (n, s) = (3, \tfrac{1}{2}).
		\end{cases}
		\]
		These two cases exhaust our range. Indeed, \( \B = 1 \) implies \( n = 4 s + 1 \), hence
		\( n = 3 \) and \( s = \frac{1}{2} \). The weaker bound \( h^{s/4} \) used in the
		construction covers both cases. Since the power in the scale equation is
		\( n - 2 s > 1 \), the width is still of order \( k^{-2} \) when
		\( (n, s) = (3, \frac{1}{2}) \).
	\end{remark}
	
	\begin{corollary}\label{hdallorders}
		For each fixed \( n \geq 3 \) and \( 0 < s < 1 \), there are finite-energy, nonradial,
		sign-changing solutions of \( (-\Delta)^{s} u = \gamma \lvert u \rvert^{p - 1} u \) in
		\( \R^{n} \), consisting of one positive bubble and an arbitrarily large polygon of
		negative bubbles of width \( \mu_{k} \approx _{n, s} k^{-2} \) as \( k \to \infty \).
	\end{corollary}
	
	\begin{proof}
		For \( 0 < s \leq \frac{1}{2} \) this is Theorem~\ref{mainhigher}. For
		\( \frac{1}{2} < s < 1 \) we use the construction of Garrido and Musso~\cite{GM}. The
		symmetries and the polygonal geometry agree with those used here.
	\end{proof}
	
	\appendix
	\section{The projected inverse at a single bubble}\label{appe1}
	
	\begin{proof}[Proof of Lemma~\ref{innerinverse}]
		Consider first the Euclidean Riesz potential. Since
		\[
		\int_{\R^{2}}\, \lvert X - Y \rvert^{2 s - 2}(1 + \lvert Y \rvert)^{-4 s} \dd Y
		\leq C_{s}(1 + \lvert X \rvert)^{2 s - 2},
		\]
		denoting the Euclidean Riesz potential by \( I_{2 s} = (-\Delta)^{-s} \) we have \( \norm{I_{2 s} f}_{*} \leq C_{s} \norm{f}_{**} \).
		
		We need in addition continuity of \( I_{2s}f/U \) at infinity, since the norm
		is relative to \( U \). Truncate the right-hand side $f$ first to \( |Y|\leq R \).
		As \( |X|\to\infty \), the quotient of its potential by \( U(X) \)
		converges: \( |X|^{2-2s}|X-Y|^{2s-2}\to1 \) uniformly on
		this ball. For the omitted tail, splitting into \( |Y|<|X|/2 \),
		\( |X-Y|<|X|/2 \), and the remaining region gives, for \( R\geq1 \),
		\[
		\sup_X(1+|X|)^{2-2s}
		\int_{|Y|>R}|X-Y|^{2s-2}(1+|Y|)^{-4s}\dd Y
		\leq C_s R^{2-4s}.
		\]
		The bound tends to zero since \( s>1/2 \). Letting \( R\to\infty \)
		gives the asserted limit for the quotient. At finite points continuity follows from local integrability of the kernel.
		
		It is convenient to write the equation in potential form
		\[
		(I-K)\vp=I_{2s}f,\qquad
		K\vp=I_{2s}(p\gamma U^{p-1}\vp).
		\]
		For compactness of \( K \) in the relative norm, take the unit ball:
		\( |U^{p-1}\vp|\leq U^p\leq C_s(1+|Y|)^{-2-2s} \).
		Restricting $f$ to \( |Y|\leq R \) introduces an error in the potential of at most
		\( C_sR^{-2s} \) in relative norm, using the preceding splitting of the integral.
		For fixed \( R \), the truncated potentials are equicontinuous on bounded
		sets. The quotients by \( U \) have bounded limits at infinity, with a uniformly vanishing error by the kernel expansion on \( |Y|\leq R \).
		Apply Arzel\`a--Ascoli to the one-point compactification of the plane to obtain compactness of each truncated operator. Passing to the limit in operator norm gives compactness of \( K \) in the required norm.
		
		Assume \( L_{0} \vp = 0 \), with \( \vp/U \) bounded. For \( \vp = U(f \circ \Pi) \) we have, by
		conformal covariance, \( (P - p \gamma)f = 0 \). By continuity \( f \) belongs to \( L^{2}(\Sph) \), hence by~\equ{spectrum} contains only first harmonics. These correspond to
		\[
		\pp_{Y_{i}} U \, =\, -(1 - s)U\, (\Pi(Y))_{i} \quad (i \, =\, 1, 2),
		\qquad Z = (1 - s)U\, (\Pi(Y))_{3}.
		\]
		This proves in our class the nondegeneracy of the bubble (see~\cite{DDS}). On even functions the
		translations drop out and only multiples of \( Z \) remain.
		
		To determine the range of \( I - K \) consider the nonzero continuous functional $g \longmapsto \int U^{p - 1} Zg.$ It vanishes on \( (I - K) \vp \) since \( I_{2 s}(U^{p - 1} Z) = Z/(p \gamma) \) and the Riesz kernel is symmetric. By the Fredholm alternative there is no further
		condition as the kernel of \( I - K \) is one-dimensional. For \( g = I_{2 s} f \) the condition
		reads \( \int fZ = 0 \). Alternatively the pairings make sense by~\equ{sobolevdual}, the
		sources being in \( L^{2/(1 + s)} \) and their potentials and \( Z \) of finite energy.
		
		We therefore choose
		\be \label{innercformula}
		c \, =\, -\frac{\int fZ}{\int U^{p - 1} Z^{2}}.
		\ee
		Thus its absolute value is at most \( C_{s} \norm{f}_{**} \). The multiple of \( Z \) left free
		by the Fredholm equation is determined by the orthogonality in~\equ{projectedinverse}.
		
		If the a priori estimate fails there are solutions such that \( \norm{\vp_{n}}_{*} + \lvert c_{n} \rvert = 1 \) and \( \norm{f_{n}}_{**} \to 0 \). Then by~\equ{innercformula} we have \( c_{n} \to 0 \). From the potential equation and compactness of \( K \) we deduce convergence in
		relative norm up to a subsequence. By evenness and orthogonality the limit in the kernel must
		vanish, contradicting the normalization. This proves the weighted estimate
		in~\equ{innerinversebound}.
		
		To estimate the energy we return to
		\[
		(-\Delta)^{s} \vp
		\, =\, p\, \gamma U^{p - 1} \vp + f + cU^{p - 1} Z.
		\]
		The right-hand side is in \( L^{2/(1 + s)} \). Indeed, for \( f \) this follows from \( 4 s\, 2/(1 + s) > 2 \), and for the remaining terms we have \( \lvert \vp \rvert + \lvert Z \rvert \leq C_{s} U \) and \( (2 - 2 s)p = 2 + 2 s \). Their norms are at most \( C_{s} \norm{f}_{**} \) by the weighted bound. Applying~\equ{sobolevdual} we obtain the energy estimate in~\equ{innerinversebound}. In particular, the later test against \( Z \) is legitimate
		before the scale has been selected.
		Finally, for an even multiplier \( q \), move \( q \vp \) to the right-hand side and
		apply the projected inverse. This map is a contraction provided
		\( C_{s} \norm{q}_{* \to **} < 1 \). The coefficient satisfies the same bound. Since we
		also control the source norm of \( q \vp \), the energy estimate follows as before.
		
	\end{proof}
	
	\medskip
	
	\section*{Acknowledgements}
	
	We used ChatGPT (OpenAI, November 2026) to explore the limiting problem above
	half order, develop and check candidate arguments and estimates, and assist
	with drafting and revising the manuscript. The construction for \( s<1/2 \)
	was already understood before this use, on the basis of the work of Garrido
	and Musso~\cite{GM}. The authors are responsible for the mathematical content
	and the final text.
	
	The research of M. del Pino has been supported by the Royal Society Research
	Professorship grant RP-R1-180114 and by the ERC/UKRI Horizon Europe grant
	ASYMEVOL, EP/Z000394/1.

\end{document}